\documentclass[11pt,letterpaper,reqno]{article}

\usepackage{amsmath,amssymb,amsfonts,amsthm}
\usepackage[letterpaper,margin=1in]{geometry}
\usepackage[colorlinks=true,linkcolor=blue,citecolor=blue,urlcolor=blue]{hyperref}

\allowdisplaybreaks[4]
\numberwithin{equation}{section}
\newtheorem{theorem}{Theorem}[section]
\newtheorem{lemma}[theorem]{Lemma}
\newtheorem{proposition}{Proposition}
\theoremstyle{remark}
\newtheorem{remark}{Remark}[section]

\title{Global existence and uniqueness of strong solutions for two-dimensional radial compressible nematic liquid crystal flows with large data and far-field vacuum}
\author{Jieqiong Liu\\[4pt]
\small School of Mathematical Sciences, Beijing Normal University,\\
\small Beijing 100875, China\\
\small Email: \href{mailto:ljieqiong0422@163.com}{ljieqiong0422@163.com}}
\date{}

\hypersetup{
  pdftitle={Global existence and uniqueness of strong solutions for two-dimensional radial compressible nematic liquid crystal flows with large data and far-field vacuum},
  pdfauthor={Jieqiong Liu},
  pdfsubject={Mathematical analysis of compressible nematic liquid crystal flows}
}

\begin{document}
\maketitle

\begin{abstract}
\setlength{\emergencystretch}{1em}
We prove the global existence and uniqueness of radially symmetric
strong solutions to the two-dimensional compressible nematic liquid crystal equations
on $\mathbb{R}^2$ with vacuum at infinity. The shear viscosity is a
positive constant, the bulk viscosity is $\lambda(\rho)=\rho^\beta$
with $\beta\ge1$, and the pressure is $P(\rho)=\rho^\gamma$ with
$\gamma>1$. The initial data may be arbitrarily large, the density
may vanish, and the initial director is subject to no geometric
angle condition. Estimates uniform in the radius of the approximating
balls yield a local strong solution without an initial momentum
compatibility condition. Radial estimates for the director and a
characteristic argument bound the density on each finite time
interval, including the endpoint $\beta=1$. Higher-order estimates
then provide the strong traces and momentum compatibility needed
for global continuation. Uniqueness follows from a radial primitive
estimate for the density difference combined with the time-weighted
acceleration bounds.
\end{abstract}

\noindent\textbf{Keywords.} Compressible nematic liquid crystals,
global strong solutions, radial symmetry, \mbox{vacuum}, density-dependent
bulk viscosity.

\smallskip
\noindent\textbf{2020 Mathematics Subject Classification.} 35Q35, 76N10, 76A15.

\section{Introduction}\label{sec:introduction}

We study the Cauchy problem for two-dimensional compressible nematic
liquid crystal flow with vacuum at infinity. The simplified
Ericksen--Leslie model \cite{ref1,ref2} couples the barotropic
Navier--Stokes equations to the transported harmonic map heat flow
for the director. The governing equations are
\begin{equation}\label{s1_1}
\left\{
\begin{aligned}
&\rho_t+\operatorname{div}(\rho\boldsymbol{u})=0,\\
&(\rho\boldsymbol{u})_t
  +\operatorname{div}(\rho\boldsymbol{u}\otimes\boldsymbol{u})
  +\nabla P\\
&\qquad=\mu\Delta\boldsymbol{u}
  +\nabla\bigl((\mu+\lambda)\operatorname{div}\boldsymbol{u}\bigr)
  -\operatorname{div}\left(
    \nabla\boldsymbol{d}\odot\nabla\boldsymbol{d}
    -\tfrac12|\nabla\boldsymbol{d}|^2 I_2\right),\\
&\boldsymbol{d}_t+\boldsymbol{u}\cdot\nabla\boldsymbol{d}
  =\Delta\boldsymbol{d}+|\nabla\boldsymbol{d}|^2\boldsymbol{d}.
\end{aligned}
\right.
\end{equation}
Here $\rho$ is the density, $\boldsymbol{u}$ is the velocity, and
$\boldsymbol{d}$ is the director, taking values in $\mathbb{S}^2$.
The shear viscosity $\mu$ is a positive constant, the bulk viscosity
is $\lambda(\rho)=\rho^\beta$, and the pressure is $P(\rho)=\rho^\gamma$.
The tensor in the director stress is defined by
$(\nabla\boldsymbol{d}\odot\nabla\boldsymbol{d})_{ij}
=\partial_i\boldsymbol{d}\cdot\partial_j\boldsymbol{d}$.

We prescribe the initial density, momentum, and director by
\[
(\rho,\rho\boldsymbol{u},\boldsymbol{d})(x,0)
=(\rho_0,\rho_0\boldsymbol{u}_0,\boldsymbol{d}_0)(x),
\qquad x\in\mathbb{R}^2,
\]
with the far-field conditions
\[
\rho(x,t)\to0,\qquad \boldsymbol{u}(x,t)\to0,\qquad
\boldsymbol{d}(x,t)\to\boldsymbol{d}_\infty\in\mathbb{S}^2
\quad\text{as }|x|\to\infty.
\]
We consider radially symmetric solutions of the form
\[
\rho(x,t)=\rho(r,t),\qquad
\boldsymbol{u}(x,t)=u(r,t)\frac{x}{r},\qquad
\boldsymbol{d}(x,t)=\boldsymbol{d}(r,t),\qquad r=|x|.
\]
Here $u$ is the scalar radial velocity and $\boldsymbol{d}(r,t)$ is a
sphere-valued profile independent of the polar angle.

For compressible nematic liquid crystal flows, Huang, Wang, and Wen
\cite{ref10} established local strong solvability in the presence
of vacuum under a compatibility condition. In two dimensions,
Liu, Zheng, Li, and Liu \cite{ref12} developed a local strong
solution theory for the Cauchy problem by means of spatially
weighted estimates. Concerning global solutions, Jiang, Jiang,
and Wang \cite{jiang-jiang-wang-2d} obtained large-data weak solutions
to the two-dimensional Cauchy problem under a geometric angle
condition on the initial director, while Wang \cite{wang-small-energy}
proved global existence and large-time behavior of strong solutions
in the whole plane with vacuum at infinity and sufficiently small
initial energy. A useful approach to controlling the nonlinear
director terms is the rigidity estimate established by Lei, Li,
and Zhang \cite{lei-li-zhang-rigidity} under a geometric angle
condition for harmonic map heat flow and incompressible liquid
crystal flow in two dimensions.

For the Vaigant--Kazhikhov type liquid crystal model with
density-dependent bulk viscosity $\lambda=\rho^\beta$,
Zhong and Zhou \cite{ref13} established global existence and
uniqueness of strong solutions to the two-dimensional Cauchy
problem with large initial data and vacuum for $\beta>4/3$,
provided that the initial director satisfies a geometric angle
condition. They subsequently extended their result to bounded
domains with Navier-slip boundary conditions for the velocity
and homogeneous Neumann conditions for the director \cite{ref14}.
More recently, Lei and Wang \cite{lei-wang-cauchy} treated the
whole-space and half-space problems for $\beta>4/3$ without the
geometric angle condition, using an angular representation of
the planar director field. These results motivate the search
for geometric structures that allow the control of the director
nonlinearity for sphere-valued profiles without angle restrictions.

When the director is constant, the coupled system reduces to
the barotropic Navier--Stokes equations. Vaigant and Kazhikhov
\cite{ref5} established global strong solvability for large data
with positive density when $\beta>3$. In the same range,
Jiu, Wang, and Xin allowed initial vacuum in the periodic problem
and in the whole-space problem with spatially weighted initial
data \cite{jiu-wang-xin-periodic,jiu-wang-xin-cauchy}.
Huang and Li improved the range to $\beta>4/3$ for both the
periodic and Cauchy problems
\cite{huang-li-periodic,huang-li-cauchy}. For bounded simply
connected planar domains, Fan, Li, and Li \cite{fan-li-li-slip}
obtained global strong solutions for $\beta>4/3$ under the
Navier-slip boundary condition. For the small-energy Cauchy
problem, Fang and Guo \cite{fang-guo} treated $0\le\beta\le1$
with vacuum.

Radial symmetry allows further improvement of the viscosity
exponent. Choe and Kim \cite{ref4} proved global strong existence
with vacuum in annular domains. For radial free-boundary problems,
Li and Zhang \cite{ref6} obtained global strong solutions for
$\beta>1$, and Huang, Meng, and Ni \cite{ref8} treated the
endpoint $\beta=1$. In a disk, Huang, Su, Yan, and Yu \cite{ref7}
established global strong solvability for $\beta>1$ and obtained
a time-independent upper density bound when
$\max\{1,(\gamma+2)/4\}<\beta\le\gamma$. Huang and Meng
\cite{huang-meng-swirl} further considered radial flows with
swirl for $\beta\ge1$ and treated $0<\beta<1$ under an additional
upper bound on the initial density. In the radial Cauchy problem
with vacuum at infinity, Jiu and Zhang \cite{ref9} established
global existence for $\beta\ge1$ in unweighted Sobolev spaces
and uniqueness in a weighted solution class. For radial flows
without swirl, the velocity is curl-free, and the radial momentum
potential can be related to the effective viscous flux, providing
an effective tool for deriving the upper bound on the density
\cite{ref7,ref9}. In the coupled system, however, the elastic
stress arising from the director requires additional estimates.

For radially symmetric compressible liquid crystal flows,
Huang and Ding \cite{ref11} proved global strong existence
with nonnegative initial density in bounded and unbounded
annular domains in dimensions $N\ge2$, for $\gamma>1$.
Wang and Huang \cite{wang-huang-center} established a localized
regularity criterion near the center of symmetry in three
dimensions. Recently, Mei and Yang \cite{ref15} exploited the
rigidity of the radial sphere-valued director to establish
global strong existence in a two-dimensional disk for $\beta>1$
with large data and vacuum, without imposing a geometric
angle condition on the initial director. They also obtained
a time-independent upper bound on the density. Their work
illustrates the role of radial symmetry in controlling the
director gradients, in addition to its advantages in the
fluid estimates.

Motivated by the radial fluid theory in \cite{ref9} and
the director rigidity in \cite{ref15}, we investigate global
strong well-posedness for the coupled Cauchy problem with
vacuum at infinity. Our aim is to include the endpoint
$\beta=1$ and allow arbitrarily large initial data without
additional spatial weights or a geometric angle condition
on the initial director. Unlike the disk problem, the Cauchy
problem requires estimates that also accommodate the behavior
at infinity. Our main result is stated as follows.

\begin{theorem}\label{thm:1.1}
Assume that
\begin{equation}
\beta\ge1,\qquad \gamma>1.
\label{th1_1}
\end{equation}
Let $q>2$, and suppose that the radially symmetric initial data
$(\rho_0,\boldsymbol{u}_0,\boldsymbol{d}_0)$ satisfy
\begin{align*}
&\rho_0\ge0,\qquad
 \rho_0\in L^1(\mathbb{R}^2)\cap H^1(\mathbb{R}^2)
                     \cap W^{1,q}(\mathbb{R}^2),\\
&\nabla\boldsymbol{u}_0\in L^2(\mathbb{R}^2),\qquad
 \sqrt{\rho_0}\,\boldsymbol{u}_0\in L^2(\mathbb{R}^2),
\end{align*}
and
\[
|\boldsymbol{d}_0|=1,\qquad
\nabla\boldsymbol{d}_0\in H^1(\mathbb{R}^2),\qquad
\boldsymbol{d}_0(x)\to\boldsymbol{d}_\infty\in\mathbb{S}^2
\quad\text{as }|x|\to\infty.
\]
Then, for any $0<T<\infty$, the Cauchy problem admits a unique global
radially symmetric strong solution
$(\rho,\boldsymbol{u},\boldsymbol{d})$ on
$\mathbb{R}^2\times(0,T]$, with the initial density and director
traces and the initial momentum $\rho_0\boldsymbol{u}_0$ as
specified above, satisfying
\begin{equation}
\left\{
\begin{aligned}
&\rho\in C\bigl([0,T];L^1\cap H^1\cap W^{1,q}\bigr),\\
&\sqrt{\rho}\,\boldsymbol{u},\ \nabla\boldsymbol{u}
 \in L^\infty(0,T;L^2),\qquad
 \boldsymbol{u}\in L^\infty(0,T;L^\infty),\\
&\nabla\boldsymbol{d}\in L^\infty(0,T;H^1),\\
&\nabla\boldsymbol{u}\in L^2(0,T;H^1)
 \cap L^{(q+1)/q}(0,T;W^{1,q}),\\
&\nabla\boldsymbol{d}\in L^{(q+1)/q}(0,T;W^{2,q}),\\
&\sqrt{t}\,\nabla\boldsymbol{u}\in L^2(0,T;W^{1,q}),
 \qquad
 \sqrt{t}\,\nabla^2\boldsymbol{u}\in L^\infty(0,T;L^2),\\
&\sqrt{t}\,\nabla^2\boldsymbol{d}\in L^2(0,T;W^{1,q}),
 \qquad
 \sqrt{t}\,\nabla^3\boldsymbol{d}\in L^\infty(0,T;L^2),\\
&\sqrt{\rho}\,\boldsymbol{u}_t
 \in L^2(\mathbb{R}^2\times(0,T)),\qquad
 \sqrt{t}\,\nabla\boldsymbol{u}_t
 \in L^2(\mathbb{R}^2\times(0,T)),\\
&\sqrt{t}\,\nabla\boldsymbol{d}_t
 \in L^\infty(0,T;L^2)\cap L^2(0,T;H^1).
\end{aligned}
\right.
\label{th1_2}
\end{equation}
Moreover, for every $T>0$,
\begin{equation}
\sup_{0\le t\le T}\|\rho(t)\|_{L^\infty(\mathbb{R}^2)}\le C,
\label{th1_3}
\end{equation}
where $C$ depends on $T,\mu,\beta,\gamma,q$, and the corresponding
norms of the initial data, and is independent of the approximate
radius used in constructing the Cauchy solution. Uniqueness holds
among radial strong solutions satisfying \eqref{th1_2} and the
initial traces of Proposition~\ref{prop:2}.
\end{theorem}

\begin{remark}\label{rem:main-global}
Theorem~\ref{thm:1.1} extends the radial global existence theory of
Mei and Yang \cite{ref15} from a disk to the whole plane with vacuum
at infinity and includes the endpoint $\beta=1$. In comparison with
the whole-plane large-data theory in \cite{ref13}, the radial
structure allows us to treat the range $1\le\beta\le4/3$ without a
geometric angle condition on the initial director. Unlike the angular
representation of planar directors used in \cite{lei-wang-cauchy},
our result allows general radially symmetric $\mathbb{S}^2$-valued
director profiles. The bound in \eqref{th1_3} holds on every finite
time interval and is not asserted to be uniform as $T\to\infty$.
\end{remark}

\begin{remark}\label{rem:main-unweighted}
No additional spatial decay weights are imposed on the initial
data, and uniqueness is established within the radial strong
solution class \eqref{th1_2} without spatial weights. This extends
the unweighted global existence theory of Jiu and Zhang
\cite{ref9} for the radial barotropic Navier--Stokes equations
to the coupled liquid crystal system, and avoids the additional
spatial weights used in their uniqueness result. In particular, taking
$\boldsymbol{d}_0\equiv\boldsymbol{d}_\infty$ reduces our result
to global existence and uniqueness for the radial barotropic
Navier--Stokes equations in the corresponding unweighted
solution class.
\end{remark}

\begin{remark}\label{rem:main-compatibility}
The initial density is allowed to vanish and no initial momentum
compatibility condition is required. The time-weighted regularity
in \eqref{th1_2} permits the construction of a strong solution
with the prescribed initial density, director, and momentum
$\rho_0\boldsymbol{u}_0$ attained in the trace sense specified in
Proposition~\ref{prop:2}, without requiring a strong initial
trace of $\nabla\boldsymbol{u}$ in $L^2$.
\end{remark}

The proof of local existence starts with the positive-density theory on
fixed disks. Lemmas~\ref{lem:3.1}--\ref{lem:3.4} yield closed estimates
for $\Psi$ on the existing solution interval, with constants independent
of the disk radius, the initial density lower bound, and the higher-order
initial norms. A bootstrap selects a common time $T_0$, up to which
$\Psi$ remains bounded as long as the solution exists. If the maximal
existence time $T_R$ on a fixed disk were at most $T_0$, the higher-order
estimates in Lemma~\ref{lem:3.5} and the positive density lower bound
would allow a restart by Lemma~\ref{lem:2.1}, contradicting maximality.
Thus $T_R>T_0$ for every $R\ge1$. The resulting uniform estimates and
time-weighted compactness yield a whole-space local solution as
$R\to\infty$.

The main difficulty in global continuation is the density bound: the radial
momentum potential and the director dissipation \eqref{kk6} yield
$R_T\le C(T)(1+R_T^{15/16})$ at $\beta=1$, where
$R_T=1+\sup_{0\le t\le T}\|\rho(t)\|_\infty$.
Higher-order estimates recover the terminal compatibility condition
\eqref{pr2_1}, allowing continuation by Proposition~\ref{prop:2}.

Section~\ref{sec:preliminaries} collects the preliminary results.
Section~\ref{sec:local-existence} constructs the local strong solution
on $\mathbb{R}^2$ by approximation on balls.
Section~\ref{sec:global-continuation} establishes the density and
higher-order bounds and completes the global continuation argument.
Section~\ref{sec:uniqueness} proves uniqueness in the stated radial
strong solution class.

\section{Preliminaries}\label{sec:preliminaries}

\begin{lemma}[Local existence on a fixed disk]\label{lem:2.1}
Fix $R\ge1$, $\mu>0$, $\beta\ge1$, and $\gamma>1$. For every
$M,m>0$, there exists a time
$T_{\mathrm{loc}}=T_{\mathrm{loc}}(R,\mu,\beta,\gamma,M,m)>0$
with the following property. Suppose that the radially symmetric initial data
$(\rho_0,\boldsymbol{u}_0,\boldsymbol{d}_0)$ satisfy
\[
\|\rho_0\|_{H^2(B_R)}
+\|\boldsymbol{u}_0\|_{H^2(B_R)}
+\|\boldsymbol{d}_0\|_{H^3(B_R)}\le M,
\qquad
\rho_0\ge m,\qquad |\boldsymbol{d}_0|=1
\quad\text{in }B_R,
\]
and
\[
\boldsymbol{u}_0=0,\qquad
\partial_\nu\boldsymbol{d}_0=0
\quad\text{on }\partial B_R.
\]
Then system \eqref{s1_1} admits a unique radially symmetric strong
solution on $B_R\times[0,T_{\mathrm{loc}}]$ with the prescribed initial
data. With all spatial spaces taken over $B_R$, the solution satisfies
\[
\begin{aligned}
\rho,\boldsymbol{u}
&\in C([0,T_{\mathrm{loc}}];H^1)
 \cap L^\infty([0,T_{\mathrm{loc}}];H^2),\\
\boldsymbol{d}
&\in C([0,T_{\mathrm{loc}}];H^2)
 \cap L^\infty([0,T_{\mathrm{loc}}];H^3),\\
\boldsymbol{u}_t&\in L^2([0,T_{\mathrm{loc}}];H^1_0),\qquad
\boldsymbol{d}_t\in L^2([0,T_{\mathrm{loc}}];H^2).
\end{aligned}
\]
Moreover,
\[
\inf_{B_R\times[0,T_{\mathrm{loc}}]}\rho>0,
\qquad |\boldsymbol{d}|=1,
\]
and $\boldsymbol{u}=0$ and $\partial_\nu\boldsymbol{d}=0$
on $\partial B_R\times[0,T_{\mathrm{loc}}]$.
\end{lemma}

\begin{proof}
Qualitative local existence and uniqueness follow from
\cite[Lemma~2.1]{ref15}. Radial symmetry follows from uniqueness and
orthogonal invariance. The quantitative lifespan and the unweighted
regularity are justified in Remark~\ref{rem:fixed-disk-lifespan} below.
\end{proof}

\begin{remark}\label{rem:fixed-disk-lifespan}
The lifespan in Lemma~\ref{lem:2.1} can be chosen uniformly over data
with the prescribed bounds $M$ and $m$. To see this, fix $q=4$ and
use the estimates of Section~3 only on the existing interval of the
qualitative positive-density solution. Throughout this argument,
constants may depend on $R,\mu,\beta,\gamma,M,m$.
The initial Sobolev bounds control $E_0$ in \eqref{p3}, and the initial
equations give
\[
\|\sqrt{\rho_0}\,\boldsymbol{u}_t(0)\|_2
 +\|\nabla\boldsymbol{d}_t(0)\|_2\le C,
\]
where the initial derivatives are evaluated by the equations.
The energy calculations are justified by regularization on the
existing positive-density solution interval.

Let $T_{\max}$ be the maximal existence time on the fixed disk.
The bootstrap calculation \eqref{jj8}--\eqref{jj11} gives a time
$S=S(R,\mu,\beta,\gamma,M,m)>0$ such that $\Psi\le C$ on
$I=[0,\min\{S,T_{\max}\})$. Gronwall's inequality in \eqref{hh19},
the director equation, and the density lower bound from \eqref{ii4}
yield
\[
\begin{aligned}
&\sup_{t\in I}\left(\|\sqrt\rho\,\boldsymbol{u}_t\|_2^2
 +\|\nabla\boldsymbol{d}_t\|_2^2\right)
 +\int_I\left(\|\boldsymbol{u}_t\|_{H^1}^2
 +\|\boldsymbol{d}_t\|_{H^2}^2\right)\,dt\le C,\\
&\inf_{B_R\times I}\rho\ge me^{-C}>0.
\end{aligned}
\]
Using \eqref{ii5}, \eqref{ii8}, and integrating \eqref{jj6} from
$t=0$ gives
\[
\sup_{t\in I}\left(\|\rho\|_{H^2}
 +\|\boldsymbol{u}\|_{H^2}+\|\boldsymbol{d}\|_{H^3}\right)\le C.
\]
Only the a priori calculations are used here, not the lifespan
conclusion of Proposition~\ref{prop}.

If $T_{\max}\le S$, the time-derivative bounds, together with
$\rho_t\in L^\infty(I;L^2)$ and interpolation, give strong terminal
traces in $H^1\times H^1\times H^2$. By weak compactness the terminal
data belong to $H^2\times H^2\times H^3$ and retain the positive
density bound, radial symmetry, boundary conditions, and unit-length
constraint. Applying the qualitative result of \cite[Lemma~2.1]{ref15}
and the same unweighted estimates from the new initial time gives
an extension in the stated solution class, contradicting maximality.
Hence $T_{\max}>S$, and we may take $T_{\mathrm{loc}}=S$.
\end{remark}

\begin{lemma}[Gagliardo--Nirenberg inequalities, \cite{ref18,ref20}]
\label{lem:2.2}
Let $2<p<\infty$. There exists a positive constant $C$, independent
of $p$, such that
\begin{equation}\label{bb2}
\|f\|_{L^p}\le Cp^{1/2}\|\nabla f\|_{L^{\frac{2p}{p+2}}},
\end{equation}
for $f\in L^p(\mathbb R^2)\cap D^{1,\frac{2p}{p+2}}(\mathbb R^2)$, and
\begin{equation}\label{bb3}
\|f\|_{L^p}\le Cp^{1/2}\|f\|_{L^2}^{2/p}
\|\nabla f\|_{L^2}^{1-2/p},
\end{equation}
for $f\in H^1(\mathbb R^2)$.
Moreover, for $R\ge1$, $2\le p<\infty$, and $q>2$, the following
inequalities hold on $B_R$:
\begin{equation}\label{GN-disk-Lp}
\|f\|_{L^p}\le C_p\|f\|_{L^2}^{2/p}
\|\nabla f\|_{L^2}^{1-2/p}+C_p\|f\|_{L^2},
\end{equation}
\begin{equation}\label{GN-disk-Linf}
\|f\|_{L^\infty}\le C_q\|f\|_{L^2}^{\frac{q-2}{2(q-1)}}
\|\nabla f\|_{L^q}^{\frac{q}{2(q-1)}}+C_q\|f\|_{L^2},
\end{equation}
and
\begin{equation}\label{GN-disk-W1q}
\|f\|_{L^\infty}\le C_q\|f\|_{L^q}^{1-2/q}
\|\nabla f\|_{L^q}^{2/q}+C_q\|f\|_{L^q},
\end{equation}
provided that the norms on the right-hand sides are finite.
The constants $C_p$ and $C_q$ are independent of $R$.
\end{lemma}

\begin{proof}
The inequalities on $\mathbb R^2$ are standard. The inequalities on
$B_R$ follow from the corresponding Gagliardo--Nirenberg inequalities
on $B_1$ by rescaling $x=Ry$ and using $R\ge1$.
\end{proof}

\begin{lemma}[Radial estimates, \cite{ref4,ref7}]
\label{lem:2.3}
Let $\boldsymbol{u}(x)=u(r)x/r$, where $r=|x|$, be a radially symmetric
vector field with $\nabla\boldsymbol{u}\in L^2(\mathbb{R}^2)$. Then
\begin{equation}\label{cc1}
\|\boldsymbol{u}\|_{L^\infty}
\le \frac{1}{\sqrt{2\pi}}\|\nabla\boldsymbol{u}\|_{L^2}.
\end{equation}
In addition,
\begin{equation}\label{cc2}
\left\|\frac{u}{r}\right\|_{L^2}
\le \|\nabla\boldsymbol{u}\|_{L^2}.
\end{equation}
Moreover, for a radially symmetric director $\boldsymbol{d}=\boldsymbol{d}(r)$
with $\nabla^2\boldsymbol{d}\in L^2(\mathbb R^2)$, one has
\begin{equation}\label{radial-d}
\|\nabla\boldsymbol{d}\|_{L^\infty}
\le C\|\nabla^2\boldsymbol{d}\|_{L^2}.
\end{equation}
The above inequalities also hold on $B_R$ under the respective boundary
conditions $\boldsymbol{u}=0$ and $\partial_\nu\boldsymbol{d}=0$ on
$\partial B_R$, with constants independent of $R$.
\end{lemma}

\begin{proof}
The estimates \eqref{cc1} and \eqref{cc2} follow from \cite{ref4,ref7},
and the disk case follows by zero extension. Since each $\nabla d_j$
is a radial vector field and has zero boundary trace in the disk case,
\eqref{radial-d} follows directly from \eqref{cc1}.
\end{proof}

\medskip
\noindent\textit{Uniform estimates on expanding disks.}
For $R\ge1$ and $1<p<\infty$, the following estimates hold with
constants independent of $R$:
\[
\begin{aligned}
\|\nabla^2 v\|_{L^p(B_R)}&\le C_p\|\Delta v\|_{L^p(B_R)}
&& (v|_{\partial B_R}=0),\\
\|\nabla^2 f\|_{L^p(B_R)}&\le C_p\|\Delta f\|_{L^p(B_R)},\\
\|\nabla^3 f\|_{L^p(B_R)}&\le C_p\|\nabla\Delta f\|_{L^p(B_R)}
&& (\partial_\nu f=0).
\end{aligned}
\]
The Neumann condition applies to both estimates for $f$. On $B_1$,
subtract the mean of $f$ and use $\int_{B_1}\Delta f=0$ and
Poincar\'e's inequality in the standard elliptic estimates.
Rescaling $x=Ry$ proves the assertions.

\begin{lemma}[Aubin--Lions compactness lemma, \cite{ref19}]
\label{lem:2.4}
Let $X_0$, $X$, and $X_1$ be Banach spaces such that
\begin{equation}\label{dd1}
X_0\Subset X\hookrightarrow X_1.
\end{equation}
If a family $G$ is bounded in $L^p(0,T;X_0)$ for $1\le p<\infty$ and
$\partial_t G$ is bounded in $L^1(0,T;X_1)$, then $G$ is relatively
compact in $L^p(0,T;X)$. If a family $F$ is bounded in
$L^\infty(0,T;X_0)$ and $\partial_t F$ is bounded in $L^r(0,T;X_1)$
for some $r>1$, then $F$ is relatively compact in $C([0,T];X)$.
\end{lemma}

\section{Local existence}\label{sec:local-existence}

\begin{proposition}\label{prop}
Fix $\mu > 0$, $\beta \ge 1$, $\gamma > 1$, $2 < q < \infty$,
and $M_0 > 0$. Let $R \ge 1$, and assume that the initial data
$(\rho_0, \boldsymbol{u}_0, \boldsymbol{d}_0)$ satisfy the hypotheses
of Lemma~\ref{lem:2.1} and $E_0 \le M_0$, where $E_0$ is defined in
\eqref{p3}.
Then the corresponding radially symmetric strong solution
$(\rho, \boldsymbol{u}, \boldsymbol{d})$ on $B_R$ exists on $[0,T_0]$
and satisfies
\begin{align}
\sup_{0 \le t \le T_0} \Psi(t) + \int_0^{T_0} \Bigl(
    &\lVert \nabla^2 \boldsymbol{u} \rVert_{L^q}^{(q+1)/q}
     + \lVert \nabla^3 \boldsymbol{d} \rVert_{L^q}^{(q+1)/q}
     + t\lVert \nabla^2 \boldsymbol{u} \rVert_{L^q}^2
     + t\lVert \nabla^3 \boldsymbol{d} \rVert_{L^q}^2\notag\\
    &+ \lVert \nabla^2 \boldsymbol{u} \rVert_{L^2}^2
     + \lVert \nabla^3 \boldsymbol{d} \rVert_{L^2}^2
     \Bigr)\,dt \le C,\label{p1}
\end{align}
where $T_0 \in (0,1]$ and $C > 0$ depend only on
$\mu$, $\beta$, $\gamma$, $q$, and $M_0$.

All spatial norms are taken over $B_R$, and
\begin{align}
\Psi(t)
&= 1 + \lVert \sqrt{\rho}\,\boldsymbol{u} \rVert_{L^2}
     + \lVert \nabla \boldsymbol{u} \rVert_{L^2}
     + \lVert \rho \rVert_{L^1 \cap H^1 \cap W^{1,q}}
     + \lVert \nabla \boldsymbol{d} \rVert_{H^1},\label{p2}
\end{align}
\begin{align}
    E_0
&= \lVert \sqrt{\rho_0}\,\boldsymbol{u}_0 \rVert_{L^2}
     + \lVert \nabla \boldsymbol{u}_0 \rVert_{L^2}
     + \lVert \rho_0 \rVert_{L^1 \cap H^1 \cap W^{1,q}}
     + \lVert \nabla \boldsymbol{d}_0 \rVert_{H^1}.\label{p3}
\end{align}
\end{proposition}

\begin{lemma}\label{lem:3.1}
Let $(\rho, \boldsymbol{u}, \boldsymbol{d})$ be the local radially
symmetric strong solution on $B_R$ with initial data satisfying the
hypotheses of Proposition~\ref{prop}. Then, for every $t > 0$ in the interval
of existence,
\begin{align}
\begin{aligned}
&\sup_{0 \le s \le t} \int_{B_R}
    \left(
        \frac{1}{2}\rho|\boldsymbol{u}|^2
        + \frac{\rho^\gamma}{\gamma - 1}
        + \frac{1}{2}|\nabla\boldsymbol{d}|^2
    \right)(x,s)\,dx \\
&\quad + \int_0^t \int_{B_R}
    \left[
        \mu|\nabla\boldsymbol{u}|^2
        + (\mu + \lambda(\rho))(\operatorname{div}\boldsymbol{u})^2
        + \left|\Delta\boldsymbol{d}
            + |\nabla\boldsymbol{d}|^2\boldsymbol{d}\right|^2
    \right]\,dx\,ds \le C, \label{z1}
\end{aligned}
\end{align}
where $C$ depends only on $\mu$, $\beta$, $\gamma$, $q$, and $M_0$.
\end{lemma}

\begin{proof}
Testing the momentum equation with $\boldsymbol{u}$ and the director
equation with
$-(\Delta\boldsymbol{d} + |\nabla\boldsymbol{d}|^2\boldsymbol{d})$,
we use the continuity equation, $|\boldsymbol{d}| = 1$, and the
boundary conditions $\boldsymbol{u} = 0$ and
$\partial_\nu\boldsymbol{d} = 0$. The coupling terms cancel, giving
\begin{align}
\begin{aligned}
&\quad \frac{d}{dt} \int_{B_R}
\left(
\frac{1}{2}\rho|\boldsymbol{u}|^2
+ \frac{\rho^\gamma}{\gamma - 1}
+ \frac{1}{2}|\nabla\boldsymbol{d}|^2
\right)\,dx \\
&+ \int_{B_R}\left[
\mu|\nabla\boldsymbol{u}|^2
+ (\mu + \lambda(\rho))(\operatorname{div}\boldsymbol{u})^2
+ \left|\Delta\boldsymbol{d}
+ |\nabla\boldsymbol{d}|^2\boldsymbol{d}\right|^2
\right]\,dx = 0. \label{z2}
\end{aligned}
\end{align}

The initial energy is bounded uniformly in $R$ by $E_0 \le M_0$
and the uniform embedding $W^{1,q}(B_R) \hookrightarrow L^\infty(B_R)$
for $R \ge 1$. Integrating \eqref{z2} gives \eqref{z1}.

Since $\operatorname{curl}\boldsymbol{u} = 0$ and
$\boldsymbol{u} = 0$ on $\partial B_R$, the divergence--curl identity
yields
\begin{align}
\lVert \nabla\boldsymbol{u} \rVert_{L^2}^2
&= \lVert \operatorname{div}\boldsymbol{u} \rVert_{L^2}^2.
\end{align}

Thus the viscous dissipation can be written as
\begin{align}
\mu \lVert \nabla\boldsymbol{u} \rVert_{L^2}^2
+ \int_{B_R} (\mu + \lambda(\rho))
    (\operatorname{div}\boldsymbol{u})^2\,dx
&= \int_{B_R} (2\mu + \lambda(\rho))
    (\operatorname{div}\boldsymbol{u})^2\,dx.
\end{align}

Finally, \eqref{z1} implies
\begin{align}
\begin{aligned}
&\sup_{0 \le s \le t}
    \left(
        \lVert \sqrt{\rho}\,\boldsymbol{u} \rVert_{L^2}^2
        + \lVert \rho \rVert_{L^\gamma}^\gamma
        + \lVert \nabla\boldsymbol{d} \rVert_{L^2}^2
    \right)+ \int_0^t
    \left(
        \lVert \nabla\boldsymbol{u} \rVert_{L^2}^2
        + \left\lVert \Delta\boldsymbol{d}
            + |\nabla\boldsymbol{d}|^2\boldsymbol{d}
          \right\rVert_{L^2}^2
    \right)\,ds \le C.
\end{aligned}
\end{align}
which completed the proof of Lemma \ref{lem:3.1}.
\end{proof}

\begin{lemma}\label{lem:3.2}
Let $(\rho,\boldsymbol{u},\boldsymbol{d})$ be the local radially symmetric
strong solution on $B_R$ with initial data satisfying the hypotheses
of Proposition~\ref{prop}. Set
\begin{equation}
\alpha=\max\left\{
7,\;2\beta+5,\;2\gamma+3,\;
1+\frac{2q\beta}{q-2}
\right\}.
\label{gg1}
\end{equation}
Then, for every $t>0$ in the interval of existence,
\begin{align}
\sup_{0\le s\le t}
 \left(\|\nabla\boldsymbol{u}\|_2^2
+\|\nabla^2\boldsymbol{d}\|_2^2\right)(s)
&+\int_0^t
 \left(\|\sqrt{\rho}\,\boldsymbol{u}_t\|_2^2
       +\|\nabla\boldsymbol{d}_t\|_2^2\right)\,ds\notag\\
 &\le C+C\int_0^t\Psi^\alpha\,ds,
\label{gg2}
\end{align}
all spatial norms are taken over $B_R$, and $C$ depends only on
$\mu,\beta,\gamma,q$, and $M_0$.
\end{lemma}

\begin{proof}
Testing the momentum equation with $2\boldsymbol{u}_t$ and applying
Young's inequality to the convection term, we obtain
\begin{align}
&\quad\frac{d}{dt}\int_{B_R}
  \left[\mu|\nabla\boldsymbol{u}|^2
  +(\mu+\lambda)(\operatorname{div}\boldsymbol{u})^2\right]\,dx
  +\int_{B_R}\rho|\boldsymbol{u}_t|^2\,dx
  \notag\\
&\le
  C\int_{B_R}\rho|\boldsymbol{u}|^2|\nabla\boldsymbol{u}|^2\,dx
  +C\int_{B_R}\lambda_t(\operatorname{div}\boldsymbol{u})^2\,dx
  \notag\\
&\quad +2\int_{B_R}P\operatorname{div}\boldsymbol{u}_t\,dx
  +C\int_{B_R}D(\boldsymbol{d}):\nabla\boldsymbol{u}_t\,dx
  =\sum_{i=1}^4 I_i,
 \label{gg4}
\end{align}
where $D(\boldsymbol{d})=\nabla\boldsymbol{d}\odot\nabla\boldsymbol{d}
-\tfrac12|\nabla\boldsymbol{d}|^2I_2$.

\medskip
By the uniform Sobolev embedding and the radial velocity estimate,
\[
I_1
\le C\|\rho\|_\infty\|\boldsymbol{u}\|_\infty^2
       \|\nabla\boldsymbol{u}\|_2^2
\le C\Psi^{1+2+2}
=C\Psi^5.
\]

\medskip
The continuity equation gives
\begin{equation}
\lambda_t+\operatorname{div}(\lambda\boldsymbol{u})
+(\beta-1)\lambda\operatorname{div}\boldsymbol{u}=0.
\label{gg5}
\end{equation}
Integrating by parts and using $\boldsymbol{u}=0$ on $\partial B_R$, we have
\begin{align*}
|I_2|
&\le C\int_{B_R}\lambda|\boldsymbol{u}|
             |\nabla\boldsymbol{u}||\nabla^2\boldsymbol{u}|\,dx
   +C\int_{B_R}\lambda|\nabla\boldsymbol{u}|^3\,dx\\
&\le C\Psi^{\beta+2}\|\nabla^2\boldsymbol{u}\|_2
   +C\Psi^\beta\|\nabla\boldsymbol{u}\|_3^3\\
&\le C\Psi^{\beta+2}\|\nabla^2\boldsymbol{u}\|_2
   +C\Psi^{\beta+3}\\
&\le \varepsilon_1\Psi^{-1}\|\nabla^2\boldsymbol{u}\|_2^2
   +C_{\varepsilon_1}\Psi^{2\beta+5}.
\end{align*}
Here we used
$\|\nabla\boldsymbol{u}\|_3^3
\le C\|\nabla\boldsymbol{u}\|_2^2\|\nabla^2\boldsymbol{u}\|_2
+C\|\nabla\boldsymbol{u}\|_2^3$.

\medskip
Since
\begin{equation}
P_t+\operatorname{div}(P\boldsymbol{u})
+(\gamma-1)P\operatorname{div}\boldsymbol{u}=0,
\label{gg6}
\end{equation}
integration by parts gives
\begin{align}
I_3
&=2\frac{d}{dt}\int_{B_R}P\operatorname{div}\boldsymbol{u}\,dx
  -2\int_{B_R}P\boldsymbol{u}\cdot
       \nabla\operatorname{div}\boldsymbol{u}\,dx
  \notag\\
&\quad+2(\gamma-1)\int_{B_R}
           P(\operatorname{div}\boldsymbol{u})^2\,dx
  \notag\\
&\le 2\frac{d}{dt}\int_{B_R}P\operatorname{div}\boldsymbol{u}\,dx
  +C\Psi^{\gamma+1}\|\nabla^2\boldsymbol{u}\|_2
  +C\Psi^{\gamma+2}
  \notag\\
&\le 2\frac{d}{dt}\int_{B_R}P\operatorname{div}\boldsymbol{u}\,dx
  +\varepsilon_1\Psi^{-1}\|\nabla^2\boldsymbol{u}\|_2^2
  +C_{\varepsilon_1}\Psi^{2\gamma+3}.
\label{gg7}
\end{align}
We used $\|P\|_2\le\|\rho\|_\infty^{\gamma-1}\|\rho\|_2
\le C\Psi^\gamma$. 

\medskip
Integrating by parts in time and using the interpolation inequalities
\eqref{gg9}--\eqref{gg10} below, we obtain
\begin{align}
&I_4-2\frac{d}{dt}\int_{B_R}
        D(\boldsymbol{d}):\nabla\boldsymbol{u}\,dx
  \notag\\
&\quad\le C\|\nabla\boldsymbol{d}\|_4\|\nabla\boldsymbol{u}\|_4
             \|\nabla\boldsymbol{d}_t\|_2
  \notag\\
&\quad\le C\left(\Psi^{3/2}\|\nabla^2\boldsymbol{u}\|_2^{1/2}
                 +\Psi^2\right)\|\nabla\boldsymbol{d}_t\|_2
  \notag\\
&\quad\le \varepsilon_2\|\nabla\boldsymbol{d}_t\|_2^2
  +C_{\varepsilon_2}\left(\Psi^3\|\nabla^2\boldsymbol{u}\|_2+\Psi^4\right)
  \notag\\
&\quad\le \varepsilon_2\|\nabla\boldsymbol{d}_t\|_2^2
  +\varepsilon_1\Psi^{-1}\|\nabla^2\boldsymbol{u}\|_2^2
  +C_{\varepsilon_1,\varepsilon_2}\Psi^7.
 \label{gg8}
\end{align}
The interpolation inequalities used here are
\begin{equation}
\|\nabla\boldsymbol{d}\|_4
\le C\|\nabla\boldsymbol{d}\|_2^{1/2}
       \|\nabla^2\boldsymbol{d}\|_2^{1/2}
   +C\|\nabla\boldsymbol{d}\|_2
\le C\Psi
\label{gg9}
\end{equation}
and
\begin{equation}
\|\nabla\boldsymbol{u}\|_4
\le C\|\nabla\boldsymbol{u}\|_2^{1/2}
       \|\nabla^2\boldsymbol{u}\|_2^{1/2}
   +C\|\nabla\boldsymbol{u}\|_2.
\label{gg10}
\end{equation}

\medskip
Testing the director equation with $-\Delta\boldsymbol{d}_t$ gives
\begin{align}
\frac12\frac{d}{dt}\|\Delta\boldsymbol{d}\|_2^2
+\|\nabla\boldsymbol{d}_t\|_2^2
&=-\int_{B_R}\nabla(\boldsymbol{u}\cdot\nabla\boldsymbol{d})
                    :\nabla\boldsymbol{d}_t\,dx
  \notag\\
&\quad+\int_{B_R}\nabla(|\nabla\boldsymbol{d}|^2\boldsymbol{d})
                    :\nabla\boldsymbol{d}_t\,dx
  =J_1+J_2.
  \label{gg11}
\end{align}
For $J_1$, the product estimate and Young's inequality give
\begin{align}
|J_1|
&\le C\left(\Psi^{3/2}\|\nabla^2\boldsymbol{u}\|_2^{1/2}
            +\Psi^2\right)\|\nabla\boldsymbol{d}_t\|_2
  \notag\\
&\le \varepsilon_2\|\nabla\boldsymbol{d}_t\|_2^2
  +\varepsilon_1\Psi^{-1}\|\nabla^2\boldsymbol{u}\|_2^2
  +C_{\varepsilon_1,\varepsilon_2}\Psi^7.
  \label{gg12}
\end{align}

For $J_2$, the homogeneous Neumann elliptic estimate and the director
equation give
\begin{align*}
\|\nabla^3\boldsymbol{d}\|_2
&\le C\|\nabla\Delta\boldsymbol{d}\|_2\\
&\le C\|\nabla\boldsymbol{d}_t\|_2
 +C\Psi^{3/2}\left(\|\nabla^2\boldsymbol{u}\|_2^{1/2}
                   +\|\nabla^3\boldsymbol{d}\|_2^{1/2}\right)
 +C\Psi^3.
\end{align*}
Absorbing the term containing $\|\nabla^3\boldsymbol{d}\|_2^{1/2}$
and then squaring, we obtain
\begin{align}
\|\nabla^3\boldsymbol{d}\|_2
&\le C\|\nabla\boldsymbol{d}_t\|_2
  +C\Psi^{3/2}\|\nabla^2\boldsymbol{u}\|_2^{1/2}+C\Psi^3,
  \notag\\
\|\nabla^3\boldsymbol{d}\|_2^2
&\le C\|\nabla\boldsymbol{d}_t\|_2^2
  +\varepsilon_1\Psi^{-1}\|\nabla^2\boldsymbol{u}\|_2^2
  +C_{\varepsilon_1}\Psi^7.
\label{gg13}
\end{align}
Applying Young's inequality to the nonlinear term, we have
\begin{align}
|J_2|
&\le C\left(\Psi^{3/2}\|\nabla^3\boldsymbol{d}\|_2^{1/2}
             +\Psi^3\right)\|\nabla\boldsymbol{d}_t\|_2
  \notag\\
&\le \tfrac12\varepsilon_2\|\nabla\boldsymbol{d}_t\|_2^2
  +\delta\|\nabla^3\boldsymbol{d}\|_2^2
  +C_{\varepsilon_2,\delta}\Psi^6
  \notag\\
&\le \varepsilon_2\|\nabla\boldsymbol{d}_t\|_2^2
  +\varepsilon_1\Psi^{-1}\|\nabla^2\boldsymbol{u}\|_2^2
  +C_{\varepsilon_1,\varepsilon_2}\Psi^7,
 \label{gg14}
\end{align}
where the last step follows from \eqref{gg13} by choosing $\delta$
sufficiently small.

\medskip
Since $\Delta\boldsymbol{u}=\nabla\operatorname{div}\boldsymbol{u}$,
the momentum equation gives
\[
\nabla\big((2\mu+\lambda)\operatorname{div}\boldsymbol{u}\big)
=\rho(\boldsymbol{u}_t+\boldsymbol{u}\cdot\nabla\boldsymbol{u})
+\nabla P+\operatorname{div}D(\boldsymbol{d}).
\]
The Dirichlet elliptic estimate, together with $2\mu+\lambda\ge2\mu$,
therefore yields
\begin{align*}
\|\nabla^2\boldsymbol{u}\|_2
&\le C\Psi^{1/2}\|\sqrt{\rho}\,\boldsymbol{u}_t\|_2
 +C(\Psi^3+\Psi^\gamma)\\
&\quad+C\|\nabla\lambda\|_q\|\nabla\boldsymbol{u}\|_{2q/(q-2)}
 +C\|\operatorname{div}D(\boldsymbol{d})\|_2.
\end{align*}
The identity $\operatorname{div}D(\boldsymbol{d})
=\Delta\boldsymbol{d}\cdot\nabla\boldsymbol{d}$ and the radial
estimate in Section~2 imply
\[
\|\operatorname{div}D(\boldsymbol{d})\|_2
\le C\|\nabla\boldsymbol{d}\|_\infty\|\Delta\boldsymbol{d}\|_2
\le C\Psi^2.
\]
Using \eqref{gg16} below, we obtain
\begin{equation}
\begin{aligned}
\|\nabla^2\boldsymbol{u}\|_2
&\le C\Psi^{1/2}\|\sqrt{\rho}\,\boldsymbol{u}_t\|_2
  +C\|\nabla\boldsymbol{d}_t\|_2+C\left(\Psi^3+\Psi^\gamma+\Psi^{\,1+q\beta/(q-2)}\right).
\end{aligned}
\label{gg15}
\end{equation}
Indeed, $\|\nabla\lambda\|_q\le C\Psi^\beta$ and \eqref{gg17} give
\begin{align}
C\|\nabla\lambda\|_q\|\nabla\boldsymbol{u}\|_{2q/(q-2)}
&\le C\Psi^{\beta+1}
  +C\Psi^{\beta+1-2/q}\|\nabla^2\boldsymbol{u}\|_2^{2/q}
  \notag\\
&\le \tfrac14\|\nabla^2\boldsymbol{u}\|_2
  +C\Psi^{\,1+q\beta/(q-2)}.
\label{gg16}
\end{align}
Here we used
\begin{equation}
\|\nabla\boldsymbol{u}\|_{2q/(q-2)}
\le C\|\nabla\boldsymbol{u}\|_2
 +C\|\nabla\boldsymbol{u}\|_2^{1-2/q}
    \|\nabla^2\boldsymbol{u}\|_2^{2/q}.
\label{gg17}
\end{equation}

\medskip
\noindent\textit{Closing the energy estimate.}
For $K$ sufficiently large, define
\begin{align}
\mathcal E
&=\int_{B_R}\left[
  \mu|\nabla\boldsymbol{u}|^2
  +(\mu+\lambda)(\operatorname{div}\boldsymbol{u})^2
  -2P\operatorname{div}\boldsymbol{u}
  -2D(\boldsymbol{d}):\nabla\boldsymbol{u}
  \right]\,dx
  \notag\\
&\quad+K\|\Delta\boldsymbol{d}\|_2^2.
\label{gg18}
\end{align}
Adding \eqref{gg4} and $2K$ times \eqref{gg11}, and using the
estimates of $I_1,\ldots,I_4,J_1,J_2$, we find
\begin{align}
\frac{d}{dt}\mathcal E
+\frac32\|\sqrt{\rho}\,\boldsymbol{u}_t\|_2^2
+K\|\nabla\boldsymbol{d}_t\|_2^2
&\le C\varepsilon_1\Psi^{-1}\|\nabla^2\boldsymbol{u}\|_2^2
  \notag\\
&\quad+C_{\varepsilon_1,\varepsilon_2}
  \left(\Psi^7+\Psi^{2\beta+5}+\Psi^{2\gamma+3}\right),
\label{gg19}
\end{align}
where $\varepsilon_2$ is chosen sufficiently small after fixing $K$.
Squaring \eqref{gg15} and multiplying by $\Psi^{-1}$ gives
\begin{align*}
\Psi^{-1}\|\nabla^2\boldsymbol{u}\|_2^2
&\le C\left(\|\sqrt{\rho}\,\boldsymbol{u}_t\|_2^2
            +\|\nabla\boldsymbol{d}_t\|_2^2\right)\\
&\quad+C\left(\Psi^5+\Psi^{2\gamma-1}
              +\Psi^{\,1+2q\beta/(q-2)}\right).
\end{align*}
Choosing $\varepsilon_1$
sufficiently small and using the definition of $\alpha$ in \eqref{gg1}, we get
\begin{equation}
\frac{d}{dt}\mathcal E
+\|\sqrt{\rho}\,\boldsymbol{u}_t\|_2^2
+\|\nabla\boldsymbol{d}_t\|_2^2
\le C\Psi^\alpha.
\label{gg20}
\end{equation}

It follows from \eqref{gg6} that
\begin{equation}
\frac{d}{dt}\|P\|_2^2
=-(2\gamma-1)\int_{B_R}P^2\operatorname{div}\boldsymbol{u}\,dx
\le C\|\nabla\boldsymbol{u}\|_2\|P\|_4^2.
\label{gg21}
\end{equation}
Since $\|P\|_4^2\le\|P\|_1^{1/2}\|P\|_\infty^{3/2}$
and $\|P\|_1$ is bounded by Lemma~\ref{lem:3.1}, we have
\begin{equation}
\|P(t)\|_2^2
\le C+C\int_0^t\Psi^{\,1+3\gamma/2}\,ds
\le C+C\int_0^t\Psi^\alpha\,ds,
\label{gg22}
\end{equation}
where
\begin{equation}
1+\frac32\gamma\le 2\gamma+3\le\alpha.
\label{gg23}
\end{equation}

To bound $\mathcal E$ from below, we use
\begin{equation}
2\left|\int_{B_R}P\operatorname{div}\boldsymbol{u}\,dx\right|
\le \frac{\mu}{4}\|\nabla\boldsymbol{u}\|_2^2+C\|P\|_2^2
\label{gg24}
\end{equation}
and
\begin{align}
2\left|\int_{B_R}D(\boldsymbol{d}):\nabla\boldsymbol{u}\,dx\right|
&\le C\|\nabla\boldsymbol{d}\|_2
       \|\nabla^2\boldsymbol{d}\|_2\|\nabla\boldsymbol{u}\|_2
  \notag\\
&\le \frac{\mu}{4}\|\nabla\boldsymbol{u}\|_2^2
    +C\|\nabla^2\boldsymbol{d}\|_2^2.
  \label{gg25}
\end{align}
Here $\nabla\boldsymbol{d}$ has zero trace on $\partial B_R$ by radial
symmetry and the Neumann boundary condition, and
$\|\nabla\boldsymbol{d}\|_2$ is bounded by Lemma~\ref{lem:3.1}.
Using $\|\nabla^2\boldsymbol{d}\|_2\le C\|\Delta\boldsymbol{d}\|_2$,
we choose
\begin{equation}
K>\max\{2,K_0\},
\label{gg26}
\end{equation}
with $K_0$ sufficiently large, so that
\begin{equation}
\mathcal E\ge
c\left(\|\nabla\boldsymbol{u}\|_2^2+\|\nabla^2\boldsymbol{d}\|_2^2\right)
-C\|P\|_2^2.
\label{gg27}
\end{equation}
Since $E_0\le M_0$ bounds $\mathcal E(0)$ from above, integrating
\eqref{gg20} and using \eqref{gg22} and \eqref{gg27} yields
\begin{align}
&\sup_{0\le s\le t}
  \left(\|\nabla\boldsymbol{u}\|_2^2
       +\|\nabla^2\boldsymbol{d}\|_2^2\right)(s)
  \notag\\
&\qquad+\int_0^t
  \left(\|\sqrt{\rho}\,\boldsymbol{u}_t\|_2^2
       +\|\nabla\boldsymbol{d}_t\|_2^2\right)\,ds
  \le C+C\int_0^t\Psi^\alpha\,ds.
\label{gg28}
\end{align}
\end{proof}

\begin{lemma}\label{lem:3.3}
Let $(\rho,\boldsymbol{u},\boldsymbol{d})$ be the local radially
symmetric strong solution in Lemma~\ref{lem:3.2}. There exists
$\alpha>1$, depending only on $\beta,\gamma$, and $q$, such that,
for every $0<t\le1$ in the interval of existence,
\begin{align}
&\sup_{0<s\le t}s
 \left(\|\sqrt{\rho}\,\boldsymbol{u}_t\|_2^2
       +\|\nabla\boldsymbol{d}_t\|_2^2\right)(s)
 \notag\\
&\qquad+\int_0^t s
 \left(\|\nabla\boldsymbol{u}_t\|_2^2
       +\|\nabla^2\boldsymbol{d}_t\|_2^2\right)\,ds
 \le C\exp\left(C\int_0^t\Psi^\alpha\,ds\right).
 \label{hh1}
\end{align}
Here $\Psi$ is defined in \eqref{p2}, all spatial norms are
taken over $B_R$, and $C$ depends only on $\mu,\beta,\gamma,q$,
and $M_0$.
\end{lemma}

\begin{proof}
Differentiating the momentum equation in time, testing with
$\boldsymbol{u}_t$, and using the continuity equation, we obtain
\begin{align*}
&\quad\frac12\frac{d}{dt}\|\sqrt{\rho}\,\boldsymbol{u}_t\|_2^2
+\int_{B_R}\left[
  \mu|\nabla\boldsymbol{u}_t|^2
  +(\mu+\lambda)|\operatorname{div}\boldsymbol{u}_t|^2
 \right]\,dx\\
&=-\int_{B_R}\rho_t
  (\boldsymbol{u}_t+\boldsymbol{u}\cdot\nabla\boldsymbol{u})
  \cdot\boldsymbol{u}_t\,dx
 -\int_{B_R}\rho(\boldsymbol{u}_t\cdot\nabla\boldsymbol{u})
  \cdot\boldsymbol{u}_t\,dx\\
&\quad -\int_{B_R}\lambda_t\operatorname{div}\boldsymbol{u}\,
\operatorname{div}\boldsymbol{u}_t\,dx
 +\int_{B_R}P_t\operatorname{div}\boldsymbol{u}_t\,dx
 +\int_{B_R}D_t(\boldsymbol{d}):\nabla\boldsymbol{u}_t\,dx .
\end{align*}
Differentiating the director equation in time, testing with
$-\Delta\boldsymbol{d}_t$, and using the Neumann boundary condition,
we obtain
\begin{align*}
&\quad \frac12\frac{d}{dt}\|\nabla\boldsymbol{d}_t\|_2^2
 +\|\Delta\boldsymbol{d}_t\|_2^2\\
&=\int_{B_R}(\boldsymbol{u}_t\cdot\nabla\boldsymbol{d})
\cdot\Delta\boldsymbol{d}_t\,dx
 +\int_{B_R}(\boldsymbol{u}\cdot\nabla\boldsymbol{d}_t)
\cdot\Delta\boldsymbol{d}_t\,dx\\
&\quad -2\int_{B_R}(\nabla\boldsymbol{d}:\nabla\boldsymbol{d}_t)
\boldsymbol{d}\cdot\Delta\boldsymbol{d}_t\,dx
-\int_{B_R}|\nabla\boldsymbol{d}|^2\boldsymbol{d}_t
\cdot\Delta\boldsymbol{d}_t\,dx .
\end{align*}
By the divergence identity for $D(\boldsymbol{d})$ and the zero
boundary trace of $\boldsymbol{u}_t$,
\begin{align*}
\int_{B_R}D_t(\boldsymbol{d}):\nabla\boldsymbol{u}_t\,dx
={}&-\int_{B_R}(\boldsymbol{u}_t\cdot\nabla\boldsymbol{d}_t)
                  \cdot\Delta\boldsymbol{d}\,dx\\
&-\int_{B_R}(\boldsymbol{u}_t\cdot\nabla\boldsymbol{d})
                  \cdot\Delta\boldsymbol{d}_t\,dx .
\end{align*}
The last term cancels the first term on the right-hand side of the
director identity. Adding the two identities and integrating the
terms containing $\rho_t=-\operatorname{div}(\rho\boldsymbol{u})$
by parts, we obtain
\begin{align}
&\quad \frac12\frac{d}{dt}\left(
 \|\sqrt{\rho}\,\boldsymbol{u}_t\|_2^2
 +\|\nabla\boldsymbol{d}_t\|_2^2\right)
 +\|\Delta\boldsymbol{d}_t\|_2^2
 \notag\\
&\quad+\int_{B_R}\left[
 \mu|\nabla\boldsymbol{u}_t|^2
 +(\mu+\lambda)|\operatorname{div}\boldsymbol{u}_t|^2
 \right]\,dx
 \notag\\
&=-2\int_{B_R}\rho(\boldsymbol{u}\cdot\nabla\boldsymbol{u}_t)
\cdot\boldsymbol{u}_t\,dx
 -\int_{B_R}\rho\big[(\boldsymbol{u}\cdot\nabla)
(\boldsymbol{u}\cdot\nabla\boldsymbol{u})\big]
\cdot\boldsymbol{u}_t\,dx
 \notag\\
&\quad-\int_{B_R}\rho(\boldsymbol{u}\cdot\nabla\boldsymbol{u})
\cdot(\boldsymbol{u}\cdot\nabla\boldsymbol{u}_t)\,dx
 -\int_{B_R}\rho(\boldsymbol{u}_t\cdot\nabla\boldsymbol{u})
\cdot\boldsymbol{u}_t\,dx
 \notag\\
&\quad-\int_{B_R}\lambda_t\operatorname{div}\boldsymbol{u}\,
\operatorname{div}\boldsymbol{u}_t\,dx
 +\int_{B_R}P_t\operatorname{div}\boldsymbol{u}_t\,dx
 \notag\\
&\quad-\int_{B_R}(\boldsymbol{u}_t\cdot\nabla\boldsymbol{d}_t)
\cdot\Delta\boldsymbol{d}\,dx
 +\int_{B_R}(\boldsymbol{u}\cdot\nabla\boldsymbol{d}_t)
\cdot\Delta\boldsymbol{d}_t\,dx
 \notag\\
&\quad-2\int_{B_R}(\nabla\boldsymbol{d}:\nabla\boldsymbol{d}_t)
\boldsymbol{d}\cdot\Delta\boldsymbol{d}_t\,dx
 -\int_{B_R}|\nabla\boldsymbol{d}|^2\boldsymbol{d}_t
\cdot\Delta\boldsymbol{d}_t\,dx
 \notag\\
&=\sum_{i=1}^{5}K_i+\sum_{i=1}^{4}M_i.
 \label{hh3}
\end{align}
Here $K_1$ comprises the first two integrals; the remaining terms
are indexed in order.

By the radial estimate, interpolation, and \eqref{gg15},
\begin{align}
|K_1|
&\le C\|\sqrt{\rho}\|_\infty\|\boldsymbol{u}\|_\infty
       \|\sqrt{\rho}\,\boldsymbol{u}_t\|_2\|\nabla\boldsymbol{u}_t\|_2
 \notag\\
&\quad+C\|\sqrt{\rho}\|_\infty\|\boldsymbol{u}\|_\infty
       \|\sqrt{\rho}\,\boldsymbol{u}_t\|_2\|\nabla\boldsymbol{u}\|_4^2
 \notag\\
&\quad+C\|\sqrt{\rho}\|_\infty\|\boldsymbol{u}\|_\infty^2
       \|\sqrt{\rho}\,\boldsymbol{u}_t\|_2\|\nabla^2\boldsymbol{u}\|_2
 \notag\\
&\le C\Psi^{3/2}\|\sqrt{\rho}\,\boldsymbol{u}_t\|_2
                 \|\nabla\boldsymbol{u}_t\|_2
   +C\Psi^{7/2}\|\sqrt{\rho}\,\boldsymbol{u}_t\|_2
 \notag\\
&\quad+C\Psi^{5/2}\|\sqrt{\rho}\,\boldsymbol{u}_t\|_2
                   \|\nabla^2\boldsymbol{u}\|_2
 \notag\\
&\le \varepsilon\left(\|\nabla\boldsymbol{u}_t\|_2^2
                      +\|\nabla\boldsymbol{d}_t\|_2^2\right)
 \notag\\
&\quad+C_\varepsilon
 \left(\Psi^{11/2}+\Psi^{\gamma+5/2}
       +\Psi^{\,7/2+q\beta/(q-2)}\right)
 \left(1+\|\sqrt{\rho}\,\boldsymbol{u}_t\|_2^2\right).
 \label{hh4}
\end{align}

For $K_2$ and $K_3$, H\"older's inequality and the radial estimate
$\|\boldsymbol{u}_t\|_\infty\le C\|\nabla\boldsymbol{u}_t\|_2$ give
\begin{align}
|K_2|
&\le C\|\rho\|_\infty\|\boldsymbol{u}\|_\infty^2
       \|\nabla\boldsymbol{u}\|_2\|\nabla\boldsymbol{u}_t\|_2
 \notag\\
&\le C\Psi^4\|\nabla\boldsymbol{u}_t\|_2
\le \varepsilon\|\nabla\boldsymbol{u}_t\|_2^2+C_\varepsilon\Psi^8
 \label{hh5}
\end{align}
and
\begin{align}
|K_3|
&\le C\|\sqrt{\rho}\|_\infty\|\boldsymbol{u}_t\|_\infty
       \|\sqrt{\rho}\,\boldsymbol{u}_t\|_2\|\nabla\boldsymbol{u}\|_2
 \notag\\
&\le C\Psi^{3/2}\|\sqrt{\rho}\,\boldsymbol{u}_t\|_2
                 \|\nabla\boldsymbol{u}_t\|_2
 \notag\\
&\le \varepsilon\|\nabla\boldsymbol{u}_t\|_2^2
   +C_\varepsilon\Psi^3\|\sqrt{\rho}\,\boldsymbol{u}_t\|_2^2.
 \label{hh6}
\end{align}

By \eqref{gg5},
$\lambda_t=-\boldsymbol{u}\cdot\nabla\lambda
-\beta\lambda\operatorname{div}\boldsymbol{u}$.
Interpolation, \eqref{gg16}, and \eqref{gg15} give
\begin{align}
|K_4|
&\le C\|\sqrt{\lambda}\,\operatorname{div}\boldsymbol{u}_t\|_2
       \|\sqrt{\lambda}\,(\operatorname{div}\boldsymbol{u})^2\|_2
 \notag\\
&\quad+C\|\boldsymbol{u}\|_\infty\|\nabla\lambda\|_q
       \|\nabla\boldsymbol{u}\|_{2q/(q-2)}
       \|\nabla\boldsymbol{u}_t\|_2
 \notag\\
&\le \tfrac12\|\sqrt{\lambda}\,\operatorname{div}\boldsymbol{u}_t\|_2^2
   +C\Psi^\beta\|\nabla\boldsymbol{u}\|_4^4
 \notag\\
&\quad+C\Psi\left(\|\nabla^2\boldsymbol{u}\|_2
             +\Psi^{\,1+q\beta/(q-2)}\right)
             \|\nabla\boldsymbol{u}_t\|_2
 \notag\\
&\le \tfrac12\|\sqrt{\lambda}\,\operatorname{div}\boldsymbol{u}_t\|_2^2
   +\varepsilon\|\nabla\boldsymbol{u}_t\|_2^2
   +C_\varepsilon\Psi^{\beta+2}\|\nabla^2\boldsymbol{u}\|_2^2
 \notag\\
&\quad+C_\varepsilon\left(\Psi^{\beta+4}
                         +\Psi^{\,4+2q\beta/(q-2)}\right)
 \notag\\
&\le \tfrac12\|\sqrt{\lambda}\,\operatorname{div}\boldsymbol{u}_t\|_2^2
   +\varepsilon\|\nabla\boldsymbol{u}_t\|_2^2
 \notag\\
&\quad+C_\varepsilon\left(
 \Psi^{\beta+3}\|\sqrt{\rho}\,\boldsymbol{u}_t\|_2^2
 +\Psi^{\beta+2}\|\nabla\boldsymbol{d}_t\|_2^2\right)
 \notag\\
&\quad+C_\varepsilon\left(
 \Psi^{\beta+8}+\Psi^{\beta+2+2\gamma}
 +\Psi^{\,\beta+4+2q\beta/(q-2)}\right).
 \label{hh7}
\end{align}

Since $P_t=-\boldsymbol{u}\cdot\nabla P
-\gamma P\operatorname{div}\boldsymbol{u}$, H\"older's inequality
with exponents $\infty,2,2$ gives
\begin{align}
|K_5|
&\le C\|P\|_\infty\|\nabla\boldsymbol{u}\|_2
                  \|\nabla\boldsymbol{u}_t\|_2
   +C\|\boldsymbol{u}\|_\infty\|\nabla P\|_2
                  \|\nabla\boldsymbol{u}_t\|_2
 \notag\\
&\le C\Psi^{\gamma+1}\|\nabla\boldsymbol{u}_t\|_2
\le \varepsilon\|\nabla\boldsymbol{u}_t\|_2^2
   +C_\varepsilon\Psi^{2\gamma+2}.
 \label{hh8}
\end{align}

For $M_1$ and $M_2$, we have
\begin{align}
|M_1|
&\le \|\boldsymbol{u}_t\|_\infty\|\nabla\boldsymbol{d}_t\|_2
                              \|\Delta\boldsymbol{d}\|_2
 \notag\\
&\le C\Psi\|\nabla\boldsymbol{u}_t\|_2\|\nabla\boldsymbol{d}_t\|_2
\le \varepsilon\|\nabla\boldsymbol{u}_t\|_2^2
   +C_\varepsilon\Psi^2\|\nabla\boldsymbol{d}_t\|_2^2
 \label{hh13}
\end{align}
and
\begin{align}
|M_2|
&\le \|\boldsymbol{u}\|_\infty\|\nabla\boldsymbol{d}_t\|_2
                             \|\Delta\boldsymbol{d}_t\|_2
 \notag\\
&\le C\Psi\|\nabla\boldsymbol{d}_t\|_2\|\Delta\boldsymbol{d}_t\|_2
\le \varepsilon\|\Delta\boldsymbol{d}_t\|_2^2
   +C_\varepsilon\Psi^2\|\nabla\boldsymbol{d}_t\|_2^2.
 \label{hh14}
\end{align}
By the Neumann estimate $\|\nabla^2\boldsymbol{d}_t\|_2\le C\|\Delta\boldsymbol{d}_t\|_2$,
\begin{align}
|M_3|
&\le 2\|\boldsymbol{d}\|_\infty\|\nabla\boldsymbol{d}\|_4
       \|\nabla\boldsymbol{d}_t\|_4\|\Delta\boldsymbol{d}_t\|_2
 \notag\\
&\le C\Psi\left(
   \|\nabla\boldsymbol{d}_t\|_2^{1/2}
       \|\Delta\boldsymbol{d}_t\|_2^{3/2}
  +\|\nabla\boldsymbol{d}_t\|_2\|\Delta\boldsymbol{d}_t\|_2\right)
 \notag\\
&\le \varepsilon\|\Delta\boldsymbol{d}_t\|_2^2
   +C_\varepsilon\Psi^4\|\nabla\boldsymbol{d}_t\|_2^2.
 \label{hh15}
\end{align}

The director equation gives
\begin{equation}
\|\boldsymbol{d}_t\|_2
\le \|\Delta\boldsymbol{d}\|_2
 +\|\boldsymbol{d}\|_\infty\|\nabla\boldsymbol{d}\|_4^2
 +\|\boldsymbol{u}\|_\infty\|\nabla\boldsymbol{d}\|_2
\le C\Psi^2.
\label{hh16}
\end{equation}
By \eqref{hh16} and interpolation,
\begin{align}
|M_4|
&\le \|\nabla\boldsymbol{d}\|_8^2
       \|\boldsymbol{d}_t\|_4\|\Delta\boldsymbol{d}_t\|_2
 \notag\\
&\le C\Psi^2\left(
  \|\boldsymbol{d}_t\|_2^{1/2}\|\nabla\boldsymbol{d}_t\|_2^{1/2}
  +\|\boldsymbol{d}_t\|_2\right)\|\Delta\boldsymbol{d}_t\|_2
 \notag\\
&\le C\left(\Psi^3\|\nabla\boldsymbol{d}_t\|_2^{1/2}
             +\Psi^4\right)\|\Delta\boldsymbol{d}_t\|_2
 \notag\\
&\le \varepsilon\|\Delta\boldsymbol{d}_t\|_2^2
   +C_\varepsilon\left(\Psi^6\|\nabla\boldsymbol{d}_t\|_2+\Psi^8\right)
 \notag\\
&\le \varepsilon\|\Delta\boldsymbol{d}_t\|_2^2
   +C_\varepsilon\Psi^8\left(1+\|\nabla\boldsymbol{d}_t\|_2^2\right).
 \label{hh18}
\end{align}

Taking the maximum of the powers above, we set
\[
\alpha=\max\left\{
 \beta+8,\ \beta+2+2\gamma,\ \beta+4+\frac{2q\beta}{q-2}
\right\}.
\]
This choice also dominates the exponent in Lemma~\ref{lem:3.2}.
Substituting the estimates into \eqref{hh3}, choosing
$\varepsilon$ sufficiently small, and using the homogeneous
Neumann estimate, we obtain
\begin{align}
&\frac{d}{dt}\left(\|\sqrt{\rho}\,\boldsymbol{u}_t\|_2^2
+\|\nabla\boldsymbol{d}_t\|_2^2\right)
+c\left(\|\nabla\boldsymbol{u}_t\|_2^2
+\|\nabla^2\boldsymbol{d}_t\|_2^2\right)
 \notag\\
&\quad\le C\Psi^\alpha\left(
  1+\|\sqrt{\rho}\,\boldsymbol{u}_t\|_2^2
   +\|\nabla\boldsymbol{d}_t\|_2^2\right).
 \label{hh19}
\end{align}
Multiplying by $t$ gives
\begin{align}
&\frac{d}{dt}\left[t\left(\|\sqrt{\rho}\,\boldsymbol{u}_t\|_2^2
                          +\|\nabla\boldsymbol{d}_t\|_2^2\right)\right]
 +ct\left(\|\nabla\boldsymbol{u}_t\|_2^2
          +\|\nabla^2\boldsymbol{d}_t\|_2^2\right)
 \notag\\
&\quad\le \|\sqrt{\rho}\,\boldsymbol{u}_t\|_2^2
          +\|\nabla\boldsymbol{d}_t\|_2^2
 +Ct\Psi^\alpha\left(
  1+\|\sqrt{\rho}\,\boldsymbol{u}_t\|_2^2
   +\|\nabla\boldsymbol{d}_t\|_2^2\right).
 \label{hh20}
\end{align}
By Lemma~\ref{lem:3.2}, there exists a sequence $\tau_n\rightarrow0$
such that
\[
\tau_n\left(\|\sqrt{\rho}\,\boldsymbol{u}_t(\tau_n)\|_2^2
            +\|\nabla\boldsymbol{d}_t(\tau_n)\|_2^2\right)
\longrightarrow0.
\]
Integrating \eqref{hh20} from $\tau_n$ to $t$, using
Lemma~\ref{lem:3.2} and $t\le1$, and applying Gronwall's inequality
before letting $n\to\infty$, we obtain
\begin{align}
&\sup_{0<s\le t}s
 \left(\|\sqrt{\rho}\,\boldsymbol{u}_t\|_2^2
       +\|\nabla\boldsymbol{d}_t\|_2^2\right)(s)
 \notag\\
&\qquad+\int_0^t s
 \left(\|\nabla\boldsymbol{u}_t\|_2^2
       +\|\nabla^2\boldsymbol{d}_t\|_2^2\right)\,ds
 \le C\exp\left(C\int_0^t\Psi^\alpha\,ds\right).
 \label{hh22}
\end{align}
\end{proof}

\begin{lemma}\label{lem:3.4}
Let $(\rho,\boldsymbol{u},\boldsymbol{d})$ be as in
Lemma~\ref{lem:3.2}. There exists $\alpha>1$, depending only on
$\beta,\gamma$, and $q$, such that, for every $0<t\le1$ in the
interval of existence,
\begin{equation}
\sup_{0\le s\le t}\|\rho(s)\|_{L^1\cap H^1\cap W^{1,q}}
\le C\exp\left\{
 C\exp\left(C\int_0^t\Psi^\alpha\,ds\right)
\right\}.
\label{ii1}
\end{equation}
Here $\Psi$ is defined in \eqref{p2}, all spatial norms are
taken over $B_R$, and $C$ depends only on $\mu,\beta,\gamma,q$,
and $M_0$.
\end{lemma}

\begin{proof}
Set $r=(q+1)/q$. For $2\le p\le q$, the continuity equation gives
\begin{equation}
\frac{d}{dt}\|\rho\|_{L^p}
\le C\|\nabla\boldsymbol{u}\|_\infty\|\rho\|_{L^p}.
\label{ii2}
\end{equation}
Differentiating the continuity equation in space, we obtain
\begin{align*}
\frac{d}{dt}\|\nabla\rho\|_{L^p}
&\le C\|\nabla\boldsymbol{u}\|_\infty\|\nabla\rho\|_{L^p}
 +C\|\rho\|_\infty\|\nabla^2\boldsymbol{u}\|_{L^p}.
\end{align*}
By the Gagliardo--Nirenberg and Young inequalities,
\begin{align*}
\|\nabla\boldsymbol{u}\|_\infty
&\le C\|\nabla\boldsymbol{u}\|_2
 +C\|\nabla\boldsymbol{u}\|_2^{(q-2)/(2q-2)}
    \|\nabla^2\boldsymbol{u}\|_q^{q/(2q-2)}\\
&\le C\left(\Psi+\|\nabla^2\boldsymbol{u}\|_q\right),\\
\|\rho\|_\infty\|\nabla^2\boldsymbol{u}\|_{L^p}
&\le C\Psi\|\nabla^2\boldsymbol{u}\|_{L^p}
\le C\Psi^{q+1}+C\|\nabla^2\boldsymbol{u}\|_{L^p}^{r}.
\end{align*}
Consequently,
\begin{equation}
\begin{aligned}
\frac{d}{dt}\bigl(1+\|\nabla\rho\|_{L^p}\bigr)
&\le C\bigl(1+\|\nabla\rho\|_{L^p}\bigr)\\
&\quad\times\left(
 \Psi^{q+1}+\|\nabla^2\boldsymbol{u}\|_q
 +\|\nabla^2\boldsymbol{u}\|_{L^p}^{r}\right).
\end{aligned}
\label{ii3}
\end{equation}

We first use the elliptic estimate \eqref{gg15} from
Lemma~\ref{lem:3.2}, which reads
\begin{equation}
\begin{aligned}
\|\nabla^2\boldsymbol{u}\|_2
&\le C\Psi^{1/2}\|\sqrt{\rho}\,\boldsymbol{u}_t\|_2
 +C\|\nabla\boldsymbol{d}_t\|_2\\
&\quad+C\left(\Psi^3+\Psi^\gamma
              +\Psi^{\,1+q\beta/(q-2)}\right).
\end{aligned}
\label{ii5}
\end{equation}
Taking the $3/2$ power and using Young's inequality gives
\begin{align*}
\|\nabla^2\boldsymbol{u}\|_2^{3/2}
&\le C\left(
 \Psi^{3/4}\|\sqrt{\rho}\,\boldsymbol{u}_t\|_2^{3/2}
 +\|\nabla\boldsymbol{d}_t\|_2^{3/2}\right)\\
&\quad+C\left(\Psi^{9/2}+\Psi^{3\gamma/2}
              +\Psi^{\,3/2+3q\beta/[2(q-2)]}\right)\\
&\le C\left(
 \|\sqrt{\rho}\,\boldsymbol{u}_t\|_2^2
 +\|\nabla\boldsymbol{d}_t\|_2^2\right)\\
&\quad+C\left(\Psi^{9/2}+\Psi^{3\gamma/2}
              +\Psi^{\,3/2+3q\beta/[2(q-2)]}\right).
\end{align*}
Squaring \eqref{ii5} and multiplying by $s$ gives
\begin{align*}
s\|\nabla^2\boldsymbol{u}\|_2^2
&\le Cs\Psi\|\sqrt{\rho}\,\boldsymbol{u}_t\|_2^2
 +Cs\|\nabla\boldsymbol{d}_t\|_2^2\\
&\quad+Cs\left(\Psi^6+\Psi^{2\gamma}
               +\Psi^{\,2+2q\beta/(q-2)}\right).
\end{align*}
The first term on the right is controlled in time by
$\sup_{0<s\le t}s\|\sqrt{\rho}\,\boldsymbol{u}_t\|_2^2$
and $\int_0^t\Psi\,ds$. Thus Lemmas~\ref{lem:3.2} and
\ref{lem:3.3} control the integrals of
$\|\nabla^2\boldsymbol{u}\|_2^{3/2}$ and
$s\|\nabla^2\boldsymbol{u}\|_2^2$.

Similarly, \eqref{gg13} and \eqref{ii5} yield
\begin{align}
\|\nabla^3\boldsymbol{d}\|_2^2
&\le C\|\nabla\boldsymbol{d}_t\|_2^2
 +C\Psi^3\|\nabla^2\boldsymbol{u}\|_2+C\Psi^6
 \notag\\
&\le C\|\nabla\boldsymbol{d}_t\|_2^2
 +C\Psi^{-1}\|\nabla^2\boldsymbol{u}\|_2^2+C\Psi^7
 \notag\\
&\le C\left(
 \|\sqrt{\rho}\,\boldsymbol{u}_t\|_2^2
 +\|\nabla\boldsymbol{d}_t\|_2^2\right)
 \notag\\
&\quad+C\left(\Psi^7+\Psi^{2\gamma-1}
              +\Psi^{\,1+2q\beta/(q-2)}\right).
 \label{ii8}
\end{align}
This controls both $\int_0^t\|\nabla^3\boldsymbol{d}\|_2^2\,ds$
and its time-weighted counterpart.

Since $\boldsymbol{u}$ is curl-free, the momentum equation gives
\[
\nabla\bigl((2\mu+\lambda)\operatorname{div}\boldsymbol{u}\bigr)
=\rho\dot{\boldsymbol{u}}+\nabla P
 +\operatorname{div}D(\boldsymbol{d}),
\qquad
\dot{\boldsymbol{u}}
=\boldsymbol{u}_t+\boldsymbol{u}\cdot\nabla\boldsymbol{u}.
\]
The Dirichlet elliptic estimate therefore yields
\begin{align*}
\|\nabla^2\boldsymbol{u}\|_q
&\le C\bigl(
 \|\rho\dot{\boldsymbol{u}}\|_q+\|\nabla P\|_q
 +\|\nabla\lambda\|_q\|\nabla\boldsymbol{u}\|_\infty
 +\|\operatorname{div}D(\boldsymbol{d})\|_q\bigr).
\end{align*}
For the variable-viscosity term, we have
\begin{align*}
C\|\nabla\lambda\|_q\|\nabla\boldsymbol{u}\|_\infty
&\le C\Psi^{\beta+1}
 +C\Psi^{\beta+1-q/(2q-2)}
       \|\nabla^2\boldsymbol{u}\|_q^{q/(2q-2)}\\
&\le \tfrac12\|\nabla^2\boldsymbol{u}\|_q
 +C\Psi^{\,1+2\beta(q-1)/(q-2)}.
\end{align*}
By \eqref{radial-d}, we have
\begin{align*}
\|\operatorname{div}D(\boldsymbol{d})\|_q
&\le C\|\nabla\boldsymbol{d}\|_\infty
        \|\nabla^2\boldsymbol{d}\|_q\\
&\le C\Psi^2
 +C\Psi^{1+2/q}\|\nabla^3\boldsymbol{d}\|_2^{1-2/q}.
\end{align*}
Using $\|\nabla P\|_q\le C\Psi^\gamma$, we obtain
\begin{align}
\|\nabla^2\boldsymbol{u}\|_q
&\le C\|\rho\dot{\boldsymbol{u}}\|_q
 +C\left(\Psi^\gamma+\Psi^{\,1+2\beta(q-1)/(q-2)}\right)
 \notag\\
&\quad+C\Psi^{1+2/q}\|\nabla^3\boldsymbol{d}\|_2^{1-2/q}.
 \label{ii14}
\end{align}

To estimate $\rho\dot{\boldsymbol{u}}$, we interpolate between
$L^2$ and $L^{q^2}$ with $a=2(q-1)/(q^2-2)$, and apply
H\"older's inequality and \eqref{cc1} to the radial field
$\boldsymbol{u}_t$. This gives
\begin{align*}
\|\rho\boldsymbol{u}_t\|_q
&\le \|\rho\boldsymbol{u}_t\|_2^a
       \|\rho\boldsymbol{u}_t\|_{q^2}^{1-a}\\
&\le C\|\rho\|_\infty^{a/2}\|\rho\|_{q^2}^{1-a}
       \|\sqrt{\rho}\,\boldsymbol{u}_t\|_2^a
       \|\nabla\boldsymbol{u}_t\|_2^{1-a}\\
&\le C\Psi^{1-a/2}\|\sqrt{\rho}\,\boldsymbol{u}_t\|_2^a
                   \|\nabla\boldsymbol{u}_t\|_2^{1-a}.
\end{align*}
The convection term satisfies
\begin{align*}
\|\rho\boldsymbol{u}\cdot\nabla\boldsymbol{u}\|_q
&\le \|\rho\|_\infty\|\boldsymbol{u}\|_\infty
        \|\nabla\boldsymbol{u}\|_q\\
&\le C\Psi^3
 +C\Psi^{2+2/q}\|\nabla^2\boldsymbol{u}\|_2^{1-2/q}.
\end{align*}

For the unweighted $L^r$ estimate in time, we write
\begin{align*}
\|\rho\boldsymbol{u}_t\|_q^r
&\le C\Psi^{r(1-a/2)}s^{-r/2}
 \bigl(s\|\sqrt{\rho}\,\boldsymbol{u}_t\|_2^2\bigr)^{ar/2}
 \bigl(s\|\nabla\boldsymbol{u}_t\|_2^2\bigr)^{(1-a)r/2}.
\end{align*}
Set $b=(1-a)r/2$ and $\delta=1/[2q(q^2-2)]$. Since
\[
1-b-\frac r2=1-r+\frac{ar}{2}=2\delta>0,
\]
the reciprocal exponents $\delta$, $1-b-\delta$, and $b$
are positive and sum to one. Young's inequality yields
\begin{align*}
\int_0^t\|\rho\boldsymbol{u}_t\|_q^r\,ds
&\le C\left(\sup_{0<s\le t}
 s\|\sqrt{\rho}\,\boldsymbol{u}_t\|_2^2\right)^{ar/2}\\
&\quad\times\int_0^t\left(
 \Psi^{r(1-a/2)/\delta}
 +s^{-r/[2(1-b-\delta)]}
 +s\|\nabla\boldsymbol{u}_t\|_2^2\right)\,ds.
\end{align*}
The time factor is integrable since $1-b-\delta=r/2+\delta$.

For the weighted $L^2$ estimate in time, we similarly have
\begin{align*}
s\|\rho\boldsymbol{u}_t\|_q^2
&\le C\bigl(s\|\sqrt{\rho}\,\boldsymbol{u}_t\|_2^2\bigr)^a
 \Psi^{2-a}\bigl(s\|\nabla\boldsymbol{u}_t\|_2^2\bigr)^{1-a}\\
&\le C\left(\sup_{0<\sigma\le t}
 \sigma\|\sqrt{\rho}\,\boldsymbol{u}_t(\sigma)\|_2^2\right)^a
 \left(\Psi^{(2-a)/a}+s\|\nabla\boldsymbol{u}_t\|_2^2\right),
\end{align*}
where $(2-a)/a=q-1/(q-1)$. Lemma~\ref{lem:3.3} controls the
weighted norms in these two estimates.

For the director field, the homogeneous Neumann estimate and
the director equation give
\begin{align}
\|\nabla^3\boldsymbol{d}\|_q
&\le C\|\nabla\boldsymbol{d}_t\|_q
 +C\|\nabla(\boldsymbol{u}\cdot\nabla\boldsymbol{d})\|_q
 +C\|\nabla(|\nabla\boldsymbol{d}|^2\boldsymbol{d})\|_q
 \notag\\
&\le C\left(
 \|\nabla\boldsymbol{d}_t\|_2^{2/q}
 \|\nabla^2\boldsymbol{d}_t\|_2^{1-2/q}
 +\|\nabla\boldsymbol{d}_t\|_2\right)+C\Psi^3
 \notag\\
&\quad+C\Psi^{1+2/q}\left(
 \|\nabla^2\boldsymbol{u}\|_2^{1-2/q}
 +\|\nabla^3\boldsymbol{d}\|_2^{1-2/q}\right).
 \label{ii28}
\end{align}
For the first product, H\"older's inequality in time yields
\begin{align}
&\int_0^t\left(
 \|\nabla\boldsymbol{d}_t\|_2^{2/q}
 \|\nabla^2\boldsymbol{d}_t\|_2^{1-2/q}\right)^r\,ds
 \notag\\
&\quad\le C\left(\sup_{0<s\le t}
   s\|\nabla\boldsymbol{d}_t\|_2^2\right)^{(q+1)/q^2}
 \left(\int_0^t s\|\nabla^2\boldsymbol{d}_t\|_2^2\,ds
 \right)^{(q-2)(q+1)/(2q^2)}
 \notag\\
&\qquad\quad\times
 \left(\int_0^t s^{-\frac{q(q+1)}{q^2+q+2}}\,ds
 \right)^{(q^2+q+2)/(2q^2)}.
 \label{ii30}
\end{align}
The last integral is finite because $q(q+1)/(q^2+q+2)<1$.
The lower-order term satisfies
\begin{equation}
\int_0^t\|\nabla\boldsymbol{d}_t\|_2^r\,ds
\le C+C\int_0^t\|\nabla\boldsymbol{d}_t\|_2^2\,ds.
\label{ii31}
\end{equation}
For the weighted square in \eqref{ii28},
\begin{align*}
s\|\nabla\boldsymbol{d}_t\|_2^{4/q}
 \|\nabla^2\boldsymbol{d}_t\|_2^{2-4/q}
&=\bigl(s\|\nabla\boldsymbol{d}_t\|_2^2\bigr)^{2/q}
  \bigl(s\|\nabla^2\boldsymbol{d}_t\|_2^2\bigr)^{1-2/q}\\
&\le \frac2q\,s\|\nabla\boldsymbol{d}_t\|_2^2
 +\left(1-\frac2q\right)s\|\nabla^2\boldsymbol{d}_t\|_2^2.
\end{align*}

The remaining products in the velocity and director estimates
have the form $\Psi^\kappa z^{1-2/q}$, where $0<\kappa\le2+2/q$
and $z$ is either $\|\nabla^2\boldsymbol{u}\|_2$ or
$\|\nabla^3\boldsymbol{d}\|_2$. Young's inequality gives
\begin{align*}
\left(\Psi^\kappa z^{1-2/q}\right)^r
&\le Cz^{3/2}
 +C\Psi^{\,\kappa r/[1-\frac23r(1-2/q)]}
 \le Cz^{3/2}+C\Psi^{2q+2},\\
s\left(\Psi^\kappa z^{1-2/q}\right)^2
&\le Cs z^2+Cs\Psi^{q\kappa}
 \le Cs z^2+Cs\Psi^{2q+2}.
\end{align*}
Here $r/[1-\frac23r(1-2/q)]\le q$ for $q>2$.

Taking the maximum of the powers above and the exponent in
Lemma~\ref{lem:3.3}, we set
\[
\alpha=\max\left\{
 \beta+8,\ \beta+2+2\gamma,\ \beta+4+\frac{2q\beta}{q-2},\
 2+\frac{4\beta(q-1)}{q-2},\ 2q+2,\
 2(q+1)(q^2-q-1)
\right\}.
\]
Combining the velocity estimates, and using $1<r<3/2$ and
H\"older's inequality in time for the linear term, we obtain
\begin{equation}
\begin{aligned}
&\int_0^t\left(
 \|\nabla^2\boldsymbol{u}\|_{L^2\cap L^q}
 +\|\nabla^2\boldsymbol{u}\|_{L^2\cap L^q}^{r}
 +s\|\nabla^2\boldsymbol{u}\|_{L^2\cap L^q}^2\right)\,ds\\
&\qquad\le C\exp\left(C\int_0^t\Psi^\alpha\,ds\right).
\end{aligned}
\label{ii4}
\end{equation}
The estimates for the director field give
\begin{equation}
\int_0^t\left(
 \|\nabla^3\boldsymbol{d}\|_q^r
 +s\|\nabla^3\boldsymbol{d}\|_q^2\right)\,ds
\le C\exp\left(C\int_0^t\Psi^\alpha\,ds\right).
\label{ii35}
\end{equation}

Finally, we apply Gronwall's inequality to \eqref{ii2} and
\eqref{ii3} with $p=2$ and $p=q$, using \eqref{ii4} and
$\alpha\ge q+1$. Conservation of mass gives
$\|\rho(t)\|_1=\|\rho_0\|_1$. Therefore,
\begin{equation}
\sup_{0\le s\le t}\|\rho(s)\|_{L^1\cap H^1\cap W^{1,q}}
\le C\exp\left\{
 C\exp\left(C\int_0^t\Psi^\alpha\,ds\right)
\right\}.
\label{ii38}
\end{equation}
\end{proof}

\begin{lemma}\label{lem:3.5}
Let $T_R$ be the maximal existence time of the radially symmetric
strong solution on $B_R$. Fix $R$ and $0<\tau<T<T_R$ with $T\le1$, and write
$m_R=\inf_{B_R}\rho_0>0$.
If $\sup_{0\le s<T}\Psi(s)\le M$, then
\begin{equation}
\sup_{\tau\le s<T}\|\rho(s)\|_{H^2(B_R)}
\le C\left(1+\|\rho(\tau)\|_{H^2(B_R)}\right),
\label{jj1}
\end{equation}
where $C$ may depend on $R,m_R,\tau,M$, the fixed
parameters, and an upper bound for $T$.
\end{lemma}

\begin{proof}
By \eqref{ii4} and the Gagliardo--Nirenberg inequality,
\[
\int_0^T\|\nabla\boldsymbol{u}\|_\infty\,ds
\le C\int_0^T
 \left(\|\nabla\boldsymbol{u}\|_2
       +\|\nabla^2\boldsymbol{u}\|_q\right)\,ds
\le C.
\]
Integrating the continuity equation along the flow of
$\boldsymbol{u}$ gives, for $0\le s<T$,
\[
\rho(x,s)\ge m_R
\exp\left(
 -\int_0^s\|\operatorname{div}\boldsymbol{u}(\sigma)\|_\infty
 \,d\sigma
\right)\ge\kappa_R>0.
\]
Using the time-weighted estimate \eqref{hh1}, the elliptic
estimates \eqref{ii5} and \eqref{ii8}, and the lower bound for
$\rho$, we obtain
\begin{align}
&\sup_{\tau\le s<T}
 \left(\|\boldsymbol{u}(s)\|_{H^2}
       +\|\boldsymbol{d}(s)\|_{H^3}
       +\|\boldsymbol{u}_t(s)\|_2\right)
 +\int_\tau^T\|\nabla\boldsymbol{u}_t\|_2^2\,ds
\le C.
\label{jj2}
\end{align}
Here the bound for $\|\boldsymbol{u}_t\|_2$ follows from
$\|\boldsymbol{u}_t\|_2
\le\kappa_R^{-1/2}\|\sqrt{\rho}\,\boldsymbol{u}_t\|_2$.

Recall that
\[
F=(2\mu+\lambda(\rho))\operatorname{div}\boldsymbol{u}
  -P(\rho)-\tfrac12|\nabla\boldsymbol{d}|^2.
\]
Since $\boldsymbol{u}$ is curl-free, the momentum equation gives
\[
\nabla F
=\rho\boldsymbol{u}_t
 +\rho\boldsymbol{u}\cdot\nabla\boldsymbol{u}
 +\Delta\boldsymbol{d}\cdot\nabla\boldsymbol{d}
 -\tfrac12\nabla|\nabla\boldsymbol{d}|^2.
\]
By H\"older's inequality, \eqref{jj2}, and the embedding
$H^1(B_R)\hookrightarrow L^{2q/(q-2)}(B_R)$,
\begin{align*}
\|\nabla(\rho\boldsymbol{u}_t)\|_2
&\le \|\rho\|_\infty\|\nabla\boldsymbol{u}_t\|_2
 +\|\nabla\rho\|_q\|\boldsymbol{u}_t\|_{2q/(q-2)}\\
&\le C\left(1+\|\nabla\boldsymbol{u}_t\|_2\right).
\end{align*}
For the convection term, we have
\begin{align*}
\|\nabla(\rho\boldsymbol{u}\cdot\nabla\boldsymbol{u})\|_2
&\le C\|\nabla\rho\|_q\|\boldsymbol{u}\|_\infty
       \|\nabla\boldsymbol{u}\|_{2q/(q-2)}\\
&\quad+C\|\rho\|_\infty
 \left(\|\nabla\boldsymbol{u}\|_4^2
       +\|\boldsymbol{u}\|_\infty\|\nabla^2\boldsymbol{u}\|_2\right)
\le C.
\end{align*}
The director terms satisfy
\[
\|\nabla(\Delta\boldsymbol{d}\cdot\nabla\boldsymbol{d})\|_2
+\bigl\||\nabla\boldsymbol{d}|^2\bigr\|_{H^2}
\le C\|\boldsymbol{d}\|_{H^3}^2
\le C.
\]
Together with the $L^2$ bounds for $F$ and $\nabla F$, these
estimates give
\begin{equation}
\|F\|_{H^2}\le C\left(1+\|\nabla\boldsymbol{u}_t\|_2\right).
\label{jj3}
\end{equation}

On compact subintervals of the existing solution interval, the local
regularity and the identity for $\nabla F$ imply $F\in L^2_tH^2_x$. Since $H^2(B_R)$
is an algebra and $\rho$ has a positive lower bound, the identity
\[
\operatorname{div}\boldsymbol{u}
=\frac{F+P+\tfrac12|\nabla\boldsymbol{d}|^2}{2\mu+\lambda}
\]
implies $\operatorname{div}\boldsymbol{u}\in L^2_tH^2_x$.
The curl-free identity and Dirichlet regularity give
$\boldsymbol{u}\in L^2_tH^3_x$, justifying the differentiated continuity
equation by spatial regularization. The zero velocity trace removes
the boundary term. These are local regularity statements, not yet
uniform bounds up to $T_R$.

The lower and upper bounds on $\rho$ ensure that the first two
derivatives of $\lambda(\rho)=\rho^\beta$ and $P(\rho)=\rho^\gamma$
are bounded on the range of $\rho$. The chain rule gives
\[
\|\nabla^2\lambda(\rho)\|_2+\|\nabla^2 P(\rho)\|_2
\le C\left(\|\nabla^2\rho\|_2+\|\nabla\rho\|_4^2\right).
\]
Differentiating
\[
(2\mu+\lambda)\operatorname{div}\boldsymbol{u}
=F+P+\tfrac12|\nabla\boldsymbol{d}|^2
\]
twice and using
$\Delta\boldsymbol{u}=\nabla\operatorname{div}\boldsymbol{u}$
and the Dirichlet elliptic estimate, we obtain
\begin{align}
\|\boldsymbol{u}\|_{H^3}
&\le C\left[
 1+\|F\|_{H^2}
 +(1+\|\nabla\boldsymbol{u}\|_\infty)
  \left(\|\nabla^2\rho\|_2+\|\nabla\rho\|_4^2\right)\right]
 \notag\\
&\quad+C\|\nabla\rho\|_q
       \|\nabla^2\boldsymbol{u}\|_{2q/(q-2)}.
\label{jj4}
\end{align}
By interpolation and the bounds for $\|\nabla\rho\|_2$ and
$\|\boldsymbol{u}\|_{H^2}$, we have
\begin{align*}
\|\nabla\rho\|_4^2
&\le C\|\nabla\rho\|_2
 \left(\|\nabla^2\rho\|_2+\|\nabla\rho\|_2\right)
\le C\left(1+\|\nabla^2\rho\|_2\right),\\
\|\nabla^2\boldsymbol{u}\|_{2q/(q-2)}
&\le C\left(1+\|\boldsymbol{u}\|_{H^3}^{2/q}\right).
\end{align*}
Since $2/q<1$, Young's inequality absorbs the term containing
$\|\boldsymbol{u}\|_{H^3}^{2/q}$ in \eqref{jj4}. Using
\eqref{jj3}, we obtain
\begin{equation}
\|\boldsymbol{u}\|_{H^3}
\le C\left[
 \|\nabla\boldsymbol{u}_t\|_2
 +(1+\|\nabla\boldsymbol{u}\|_\infty)
  (1+\|\nabla^2\rho\|_2)\right].
\label{jj5}
\end{equation}

Applying two spatial derivatives to the continuity equation,
testing with $\nabla^2\rho$, and using
$\boldsymbol{u}=0$ on $\partial B_R$, we obtain
\begin{align}
\frac{d}{dt}\|\nabla^2\rho\|_2
&\le C\|\nabla\boldsymbol{u}\|_\infty\|\nabla^2\rho\|_2
 +C\|\nabla\rho\|_q\|\nabla^2\boldsymbol{u}\|_{2q/(q-2)}
 +C\|\rho\|_\infty\|\boldsymbol{u}\|_{H^3}
 \notag\\
&\le C(1+\|\nabla\boldsymbol{u}\|_\infty)
       (1+\|\nabla^2\rho\|_2)
 +C\|\nabla\boldsymbol{u}_t\|_2,
\label{jj6}
\end{align}
where the last line follows from \eqref{jj5} and the preceding
interpolation estimate. The norm inequality is understood by
regularization when $\|\nabla^2\rho\|_2=0$.

Since
\[
\int_\tau^T\left(
 \|\nabla\boldsymbol{u}\|_\infty
 +\|\nabla\boldsymbol{u}_t\|_2\right)\,ds\le C,
\]
Gronwall's inequality and the $H^1$ bound for $\rho$ give
\begin{equation}
\sup_{\tau\le s<T}\|\rho(s)\|_{H^2(B_R)}
\le C\left(1+\|\rho(\tau)\|_{H^2(B_R)}\right).
\label{jj7}
\end{equation}
which completed the proof of Lemma \ref{lem:3.5}
\end{proof}

\begin{proof}[The proof of Proposition~\ref{prop}]
Let $T_R$ be the maximal existence time of the radially symmetric
strong solution on $B_R$. By Lemmas~\ref{lem:3.1}--\ref{lem:3.4},
there exist $C>0$ and $\alpha>1$, depending only on
$\mu,\beta,\gamma,q$, and $M_0$, such that
\begin{equation}
\Psi(t)\le
\Phi\left(\int_0^t\Psi^\alpha(s)\,ds\right)
\label{jj8}
\end{equation}
for every $0<t<T_R$ with $t\le1$, where
\begin{equation}
\Phi(y)=C\exp\bigl\{C\exp(Cy)\bigr\}.
\label{jj9}
\end{equation}

Since $\Psi(0)=1+E_0\le1+M_0$, choose
$M>2\max\{\Phi(0),1+M_0\}$ and then choose $T_0\in(0,1]$
such that $\Phi(T_0M^\alpha)<M/2$. Both $M$ and $T_0$ depend
only on $\mu,\beta,\gamma,q$, and $M_0$. Set
\begin{equation}
T_*=\sup\left\{
t\in(0,\min\{T_R,T_0\}) :
\sup_{0\le s\le t}\Psi(s)\le M
\right\}.
\label{jj10}
\end{equation}
Continuity gives $T_*>0$. For $0<t<T_*$, \eqref{jj8} yields
\begin{equation}
\Psi(t)
\le \Phi\left(\int_0^t\Psi^\alpha(s)\,ds\right)
\le \Phi(tM^\alpha)
\le \Phi(T_0M^\alpha)<\frac{M}{2}.
\label{jj11}
\end{equation}
If $T_*<\min\{T_R,T_0\}$, continuity would extend the bound
$\Psi\le M$ to an interval beyond $T_*$. Hence
$T_*=\min\{T_R,T_0\}$, and
\[
\sup_{0\le t<\min\{T_R,T_0\}}\Psi(t)\le M.
\]

Suppose that $T_R\le T_0$. Fix $\tau=T_R/2$ and apply
Lemma~\ref{lem:3.5} on $[\tau,T)$ for $\tau<T<T_R$.
By \eqref{jj2} and Lemma~\ref{lem:3.5}, uniformly as $T\uparrow T_R$,
\begin{align*}
&\sup_{\tau\le s<T_R}\left(
 \|\rho(s)\|_{H^2(B_R)}
 +\|\boldsymbol{u}(s)\|_{H^2(B_R)}
 +\|\boldsymbol{d}(s)\|_{H^3(B_R)}
\right)<\infty,\quad \inf_{B_R\times[\tau,T_R)}\rho>0.
\end{align*}
For fixed $R$, let $M_R$ and $m_R>0$ be the preceding norm bound
and density lower bound, respectively. Lemma~\ref{lem:2.1} gives a common
positive restart lifespan $T_{\mathrm{loc}}(R,\mu,\beta,\gamma,M_R,m_R)$
for almost every $s\in[\tau,T_R)$, with the inherited constraints.
Choosing $T_R-s<T_{\mathrm{loc}}$ and using uniqueness contradicts
maximality. Hence $T_R>T_0$ and, by continuity,
\begin{equation}
\sup_{0\le t\le T_0}\Psi(t)\le M.
\label{jj12}
\end{equation}

By \eqref{ii4}, \eqref{ii35}, and \eqref{jj12}, we have
\begin{align*}
\int_0^{T_0}\Bigl(
 &\|\nabla^2\boldsymbol{u}\|_q^{(q+1)/q}
 +\|\nabla^3\boldsymbol{d}\|_q^{(q+1)/q}+t\|\nabla^2\boldsymbol{u}\|_q^2
 +t\|\nabla^3\boldsymbol{d}\|_q^2
\Bigr)\,dt\le C.
\end{align*}
Using \eqref{jj12} in the $L^2$ elliptic estimates
\eqref{ii5} and \eqref{ii8}, we obtain
\[
\|\nabla^2\boldsymbol{u}\|_2^2
+\|\nabla^3\boldsymbol{d}\|_2^2
\le C\left(
 1+\|\sqrt{\rho}\,\boldsymbol{u}_t\|_2^2
 +\|\nabla\boldsymbol{d}_t\|_2^2
\right).
\]
Integrating this inequality and applying Lemma~\ref{lem:3.2}
gives
\begin{equation}
\int_0^{T_0}\left(
 \|\nabla^2\boldsymbol{u}\|_2^2
 +\|\nabla^3\boldsymbol{d}\|_2^2
\right)\,dt\le C.
\label{jj13}
\end{equation}
The constants in these estimates depend only on
$\mu,\beta,\gamma,q$, and $M_0$. Combining the integral estimates
with \eqref{jj12} proves proposition \ref{prop}.
\end{proof}

\begin{proposition}[Local solution of the Cauchy problem]\label{prop:2}
Under the initial-data assumptions of Theorem~\ref{thm:1.1},
there exists $T_0>0$, depending only on $\mu,\beta,\gamma,q$, and
$E_0$, such that the Cauchy problem admits a radially symmetric
strong solution $(\rho,\boldsymbol{u},\boldsymbol{d})$ on
$\mathbb{R}^2\times(0,T_0]$. The solution satisfies \eqref{th1_2} and the whole-space versions
of the estimates in Proposition~\ref{prop} and
Lemmas~\ref{lem:3.2} and~\ref{lem:3.3}.
Its initial traces are
\[
\rho(0)=\rho_0,\qquad
\boldsymbol{d}(0)=\boldsymbol{d}_0,\qquad
(\rho\boldsymbol{u})(0)=\rho_0\boldsymbol{u}_0.
\]
The density trace is strong in $L^1\cap H^1\cap W^{1,q}$, the
director trace is strong in $H^1_{\mathrm{loc}}$ with
$\nabla\boldsymbol{d}(t)\to\nabla\boldsymbol{d}_0$ in $L^2$,
and the momentum trace is strong in $L^2$.

If, in addition, $\nabla\boldsymbol{d}_0\in H^2$ and there exists
$\boldsymbol{g}_0\in L^2$ such that
\begin{align}
&\mu\Delta\boldsymbol{u}_0
+\nabla\bigl((\mu+\lambda(\rho_0))
             \operatorname{div}\boldsymbol{u}_0\bigr)
-\nabla P(\rho_0)
 \notag\\
&\qquad-\operatorname{div}D(\boldsymbol{d}_0)
=\sqrt{\rho_0}\,\boldsymbol{g}_0,
\label{pr2_1}
\end{align}
then the solution may be chosen to satisfy
\begin{align}
&\sup_{0<t\le T_0}
 \left(
 \|\sqrt{\rho}\,\boldsymbol{u}_t\|_2^2
 +\|\nabla\boldsymbol{d}_t\|_2^2
 +\|\nabla^2\boldsymbol{u}\|_2^2
 +\|\nabla^3\boldsymbol{d}\|_2^2
 \right)
 \notag\\
&\quad+\int_0^{T_0}
 \left(
 \|\nabla\boldsymbol{u}_t\|_2^2
 +\|\nabla^2\boldsymbol{d}_t\|_2^2
 +\|\nabla^2\boldsymbol{u}\|_q^2
 +\|\nabla^3\boldsymbol{d}\|_q^2
 \right)\,dt\le C,
\label{pr2_2}
\end{align}
where $C$ may also depend on $\|\boldsymbol{g}_0\|_2$ and
$\|\nabla\boldsymbol{d}_0\|_{H^2}$. In this case,
\[
\nabla\boldsymbol{u}\in C([0,T_0];L^2),\qquad
\nabla\boldsymbol{d}\in C([0,T_0];H^1),
\]
with initial values $\nabla\boldsymbol{u}_0$ and
$\nabla\boldsymbol{d}_0$, respectively.
\end{proposition}

\begin{proof}
Let $\chi_R(x)=\chi(x/R)$ be a smooth radial cutoff with
$0\le\chi_R\le1$, equal to $1$ on $B_{R/2}$ and to $0$
outside $B_{3R/4}$. Let $\eta_\delta$ be a smooth nonnegative
radial mollifier supported in $B_\delta$. Choose
$\varepsilon_R\rightarrow0$ such that $\varepsilon_RR^2\to0$,
and choose $0<\delta_R<R/8$ sufficiently small for each $R$.
Set
\begin{align*}
\rho_0^R
&=\eta_{\delta_R}*(\chi_R\rho_0)+\varepsilon_R\chi_{2R},\\
\boldsymbol{v}_0^R
&=\eta_{\delta_R}*(\chi_R\boldsymbol{u}_0),\\
\widetilde{\boldsymbol{d}}_0^R
&=\boldsymbol{d}_\infty
+\eta_{\delta_R}*
 \bigl[\chi_R(\boldsymbol{d}_0-\boldsymbol{d}_\infty)\bigr],
\qquad
\boldsymbol{d}_0^R
=\frac{\widetilde{\boldsymbol{d}}_0^R}
       {|\widetilde{\boldsymbol{d}}_0^R|}.
\end{align*}
For the initial construction, take
$\boldsymbol{u}_0^R=\boldsymbol{v}_0^R$.
Since $\chi_{2R}(x)=\chi(x/(2R))=1$ on $B_R$, we have
$\rho_0^R\ge\varepsilon_R$ there. The support conditions give
$\boldsymbol{u}_0^R=0$ and $\partial_\nu\boldsymbol{d}_0^R=0$
on $\partial B_R$.

The density cutoff converges in $L^1\cap H^1\cap W^{1,q}$,
and the positive correction tends to zero in the same space
by $\varepsilon_RR^2\to0$: indeed,
$\|\varepsilon_R\chi_{2R}\|_p\le C_p\varepsilon_R R^{2/p}$
and $\|\varepsilon_R\nabla\chi_{2R}\|_p\le C_p\varepsilon_R R^{2/p-1}$
for $1\le p<\infty$. Choosing $\delta_R$ sufficiently
small gives
\begin{equation}
\rho_0^R\longrightarrow\rho_0
\quad\text{in }L^1\cap H^1\cap W^{1,q}.
\label{pr2_3}
\end{equation}
For the velocity cutoff, the radial estimate gives
\[
\|\boldsymbol{u}_0\nabla\chi_R\|_2^2
\le C\int_{|x|\ge R/2}
       \frac{|\boldsymbol{u}_0|^2}{|x|^2}\,dx
\longrightarrow0.
\]
Thus $\nabla\boldsymbol{v}_0^R\to\nabla\boldsymbol{u}_0$ in
$L^2$. The velocities are uniformly bounded in $L^\infty$
and converge locally to $\boldsymbol{u}_0$. Using
$\|\sqrt{\rho_0^R}-\sqrt{\rho_0}\|_2^2
\le\|\rho_0^R-\rho_0\|_1$, we obtain
\begin{equation}
\nabla\boldsymbol{v}_0^R\longrightarrow\nabla\boldsymbol{u}_0,
\qquad
\sqrt{\rho_0^R}\,\boldsymbol{v}_0^R
\longrightarrow\sqrt{\rho_0}\,\boldsymbol{u}_0
\quad\text{in }L^2.
\label{pr2_4}
\end{equation}

For the director, the far-field condition gives uniform
convergence of the truncated profiles to $\boldsymbol{d}_0$.
When derivatives fall on the cutoff, we use
\[
\|(\nabla^j\chi_R)(\boldsymbol{d}_0-\boldsymbol{d}_\infty)\|_2
\le C R^{1-j}\sup_{|x|\ge R/2}
          |\boldsymbol{d}_0-\boldsymbol{d}_\infty|,
\qquad j\ge1.
\]
The other cutoff errors are controlled by the tails of the
derivative norms of $\boldsymbol{d}_0$. Since
$\boldsymbol{d}_0$ is uniformly continuous by the Sobolev
embedding for $\nabla\boldsymbol{d}_0\in L^p$ with $p>2$,
we can choose $\delta_R$ sufficiently small so that
$\widetilde{\boldsymbol{d}}_0^R\to\boldsymbol{d}_0$ uniformly
and $\nabla\widetilde{\boldsymbol{d}}_0^R
\to\nabla\boldsymbol{d}_0$ in $H^1$. In particular,
$|\widetilde{\boldsymbol{d}}_0^R|\ge1/2$ for large $R$.
The chain rule for the sphere projection and strong $L^4$
convergence of the first derivatives give
\begin{equation}
\nabla\boldsymbol{d}_0^R\longrightarrow\nabla\boldsymbol{d}_0
\quad\text{in }H^1.
\label{pr2_5}
\end{equation}
If $\nabla\boldsymbol{d}_0\in H^2$, the same argument with one
more derivative gives convergence in $H^2$.

By \eqref{pr2_3}--\eqref{pr2_5}, choose $M_0$ depending only on $E_0$.
The smooth data satisfy Lemma~\ref{lem:2.1} for each $R$. Proposition~\ref{prop}
gives strong solutions $(\rho^R,\boldsymbol{u}^R,\boldsymbol{d}^R)$
on $[0,T_0]$, with $T_0$ and the estimates of Proposition~\ref{prop}
and Lemmas~\ref{lem:3.2}--\ref{lem:3.3} independent of $R,\varepsilon_R$.

Fix $N>0$ and $0<\tau<T_0$. The continuity equation and the
uniform estimates give
\begin{equation}
\|\rho_t^R\|_{L^\infty(0,T_0;L^2(B_R))}
\le C.
\label{pr2_7}
\end{equation}
The director equation gives a uniform bound for
$\boldsymbol{d}_t^R$ in $L^2(0,T_0;H^1(B_N))$.
Since $\boldsymbol{u}_t^R$ is radial and has zero boundary
trace, the radial estimate and Lemma~\ref{lem:3.3} give
\begin{equation}
\int_\tau^{T_0}\|\boldsymbol{u}_t^R\|_{L^2(B_N)}^2\,dt
\le C_N\int_\tau^{T_0}
 \|\nabla\boldsymbol{u}_t^R\|_{L^2(B_R)}^2\,dt
\le C_{N,\tau}.
\label{pr2_8}
\end{equation}
By Lemma~\ref{lem:2.4} and diagonal extraction,
\begin{align}
\rho^R&\longrightarrow\rho
&&\text{in }C([0,T_0];C(\overline{B_N})),
\label{pr2_9}\\
\boldsymbol{d}^R&\longrightarrow\boldsymbol{d}
&&\text{in }L^2(0,T_0;H^2(B_N))
       \cap C([0,T_0];H^1(B_N)),
\label{pr2_10}\\
\boldsymbol{u}^R&\longrightarrow\boldsymbol{u}
&&\text{in }L^2(\tau,T_0;H^1(B_N)).
\notag
\end{align}
The relevant compact embeddings are $W^{1,q}(B_N)\Subset
C(\overline{B_N})$ and $H^{j+1}(B_N)\Subset H^j(B_N)$, $j=1,2$.
The uniform bounds give
\[
\int_0^\tau\|\boldsymbol{u}^R-\boldsymbol{u}\|_{H^1(B_N)}^2\,dt
\le C_N\tau.
\]
Letting $\tau\rightarrow0$, we obtain
\begin{equation}
\boldsymbol{u}^R\longrightarrow\boldsymbol{u}
\quad\text{in }L^2(0,T_0;H^1(B_N)).
\label{pr2_11}
\end{equation}

Write $Q_N=B_N\times(0,T_0)$.
The uniform bounds of $\rho^R$ and $\boldsymbol{u}^R$, together
with \eqref{pr2_9} and \eqref{pr2_11}, give
\[
\begin{aligned}
\rho^R\boldsymbol{u}^R\otimes\boldsymbol{u}^R
&\to\rho\boldsymbol{u}\otimes\boldsymbol{u} &&\text{in }L^1(Q_N),\\
\lambda(\rho^R)\operatorname{div}\boldsymbol{u}^R
&\to\lambda(\rho)\operatorname{div}\boldsymbol{u} &&\text{in }L^2(Q_N),\\
P(\rho^R)&\to P(\rho) &&\text{uniformly on }\overline{Q_N}.
\end{aligned}
\]
For the director stress, the difference is bounded pointwise by
$C(|\nabla\boldsymbol{d}^R|+|\nabla\boldsymbol{d}|)
|\nabla\boldsymbol{d}^R-\nabla\boldsymbol{d}|$; hence
$D(\boldsymbol{d}^R)\to D(\boldsymbol{d})$ in $L^1(Q_N)$.
Similarly,
\[
|\nabla\boldsymbol{d}^R|^2\boldsymbol{d}^R
\to |\nabla\boldsymbol{d}|^2\boldsymbol{d}
\quad\text{in }L^1(Q_N).
\]
The term $|\nabla\boldsymbol{d}|^2(\boldsymbol{d}^R-\boldsymbol{d})$
vanishes by dominated convergence. The transport term converges
in $L^1(Q_N)$ by strong $L^2$ convergence. Thus the limit satisfies
the equations, the initial momentum condition, $|\boldsymbol{d}|=1$,
and $\boldsymbol{d}(0)=\boldsymbol{d}_0$.

On $B_N\times(\tau,T_0)$, weak $L^2$ convergence of $\boldsymbol{u}_t^R$
and uniform convergence of $\sqrt{\rho^R}$ identify the weak limit of
$\sqrt{\rho^R}\,\boldsymbol{u}_t^R$ as $\sqrt{\rho}\,\boldsymbol{u}_t$.
Lower semicontinuity as $N\to\infty$ and $\tau\rightarrow0$ gives
the whole-space derivative estimates. In particular, \eqref{ii5},
\eqref{ii8}, and Lemma~\ref{lem:3.3} bound
$\sqrt t\,\nabla^2\boldsymbol{u}$ and $\sqrt t\,\nabla^3\boldsymbol{d}$
in $L^\infty_tL^2_x$. The lower-order norms follow by interpolation.

The continuity equation gives
$\rho_t\in L^\infty(0,T_0;L^2)$. Hence
\[
\partial_t(\rho\boldsymbol{u})
=\rho\boldsymbol{u}_t+\rho_t\boldsymbol{u}
\in L^2(0,T_0;L^2),
\]
so the momentum is strongly continuous in $L^2$ with the prescribed
initial value. In particular,
\[
\|(\rho\boldsymbol{u})(t)-\rho_0\boldsymbol{u}_0\|_2
\le \sqrt t\,\|\partial_t(\rho\boldsymbol{u})\|_{L^2(0,T_0;L^2)}.
\]
Without compatibility, only the initial momentum, not the velocity
on vacuum or a strong trace of $\nabla\boldsymbol{u}$, is prescribed.

For the density, $\boldsymbol{u}\in L^1(0,T_0;W^{1,\infty})$,
and the differentiated continuity equation has source terms
\[
-(\nabla\boldsymbol{u})^{\mathsf T}\nabla\rho
-(\operatorname{div}\boldsymbol{u})\nabla\rho
-\rho\nabla\operatorname{div}\boldsymbol{u}
\in L^1(0,T_0;L^2\cap L^q).
\]
The transport formulas for $\rho$ and $\nabla\rho$ yield
strong continuity in $L^1\cap H^1\cap W^{1,q}$ with initial
value $\rho_0$. The estimate for $\nabla\boldsymbol{d}_t$
in $L^2(0,T_0;L^2)$ gives strong continuity of
$\nabla\boldsymbol{d}$ in $L^2$. Together with
\eqref{pr2_10}, this identifies its initial value as
$\nabla\boldsymbol{d}_0$.

For the far-field conditions, the density tends to zero
by its $W^{1,q}$ regularity. For the radial velocity profile,
the tail estimate
\[
|u(r,t)|^2
\le 2\left(\int_r^\infty\frac{|u(s,t)|^2}{s}\,ds\right)^{1/2}
      \left(\int_r^\infty|\partial_su(s,t)|^2s\,ds\right)^{1/2}
\]
gives $u(r,t)\to0$ as $r\to\infty$. For the director, set
\[
w=1-\boldsymbol{d}\cdot\boldsymbol{d}_\infty
 =\tfrac12|\boldsymbol{d}-\boldsymbol{d}_\infty|^2.
\]
The radial estimate for $\nabla\boldsymbol{d}$ and the
director equation give
\[
w_t+\boldsymbol{u}\cdot\nabla w-\Delta w
=|\nabla\boldsymbol{d}|^2(w-1)\le Cw.
\]
For any $\epsilon>0$, the initial far-field condition gives
\[
w(x,0)\le\epsilon+C_\epsilon(1+|x|^2)^{-1/2}.
\]
Write $U=\|\boldsymbol{u}\|_{L^\infty_{t,x}}$ and
$C_0=\|\nabla\boldsymbol{d}\|_{L^\infty_{t,x}}^2$ on the local
interval, and let $\phi=(1+|x|^2)^{-1/2}$. Direct calculation gives
\[
|\nabla\phi|\le\tfrac12\phi,\qquad
\Delta\phi=(|x|^2-2)(1+|x|^2)^{-5/2},\qquad
|\Delta\phi|\le2\phi.
\]
Thus $W=e^{Kt}(\epsilon+C_\epsilon\phi)$ is a supersolution
of $\mathcal P=\partial_t+\boldsymbol{u}\cdot\nabla-\Delta-C_0$
for $K=C_0+U/2+2$. Moreover,
\[
\mathcal P\bigl(e^{Lt}(1+|x|^2)\bigr)
\ge e^{Lt}\bigl[(L-C_0-U)(1+|x|^2)-4\bigr]\ge0
\]
if $L\ge C_0+U+4$. Since $0\le w\le2$, $W+\delta e^{Lt}(1+|x|^2)$ dominates $w$
on the parabolic boundary of sufficiently large balls. Comparison,
exhaustion, and $\delta\rightarrow0$ give $w\le W$.
It follows that
\[
\limsup_{|x|\to\infty}\sup_{0\le t\le T_0}w(x,t)
\le e^{KT_0}\epsilon.
\]
Letting $\epsilon\rightarrow0$ gives
$\boldsymbol{d}(x,t)\to\boldsymbol{d}_\infty$ uniformly
for $0\le t\le T_0$.

Suppose now that the compatibility condition \eqref{pr2_1}
holds. The left-hand side of \eqref{pr2_1} is a radial vector
field in the distributional sense. Since it equals
$\sqrt{\rho_0}\,\boldsymbol{g}_0$, it follows that
$\boldsymbol{g}_0$ is radial almost everywhere on $\{\rho_0>0\}$.
Replacing it by $\boldsymbol{g}_0\mathbf{1}_{\{\rho_0>0\}}$
leaves \eqref{pr2_1} unchanged and does not increase its $L^2$
norm. We therefore assume from now on that $\boldsymbol{g}_0$
is radial on the whole plane. Retain the density and director approximations above,
with $\nabla\boldsymbol{d}_0^R\to\nabla\boldsymbol{d}_0$ in
$H^2$, and set
$\boldsymbol{h}_0^R=\eta_{\delta_R}*(\chi_R\boldsymbol{g}_0)$.
Replace the initial velocity by the solution of the
Dirichlet problem
\begin{align}
&\mu\Delta\boldsymbol{u}_0^R
 +\nabla\bigl((\mu+\lambda(\rho_0^R))
                    \operatorname{div}\boldsymbol{u}_0^R\bigr)
 -\rho_0^R\boldsymbol{u}_0^R
 \notag\\
&\qquad=\nabla P(\rho_0^R)+\operatorname{div}D(\boldsymbol{d}_0^R)
 +\sqrt{\rho_0^R}\,\boldsymbol{h}_0^R-\rho_0^R\boldsymbol{v}_0^R,
 \notag\\
&\boldsymbol{u}_0^R|_{\partial B_R}=0.
\label{pr2_13}
\end{align}
Coercivity and elliptic regularity give a unique solution
in $H^2(B_R)\cap H^1_0(B_R)$. Invariance under rotations
and reflections gives radial symmetry.

Let $\boldsymbol{w}_R=\boldsymbol{u}_0^R-\boldsymbol{v}_0^R$.
Subtracting the compatibility relation and testing with
$\boldsymbol{w}_R$, extended by zero outside $B_R$, gives
\begin{align*}
&\mu\|\nabla\boldsymbol{w}_R\|_2^2
 +\|\sqrt{\rho_0^R}\,\boldsymbol{w}_R\|_2^2\\
&\quad\le C\|\nabla\boldsymbol{w}_R\|_2
 \Bigl(
 \|\nabla(\boldsymbol{v}_0^R-\boldsymbol{u}_0)\|_2
 +\|(\lambda(\rho_0^R)-\lambda(\rho_0))
               \operatorname{div}\boldsymbol{u}_0\|_2\\
&\hspace{8em}
 +\|P(\rho_0^R)-P(\rho_0)\|_2
 +\|D(\boldsymbol{d}_0^R)-D(\boldsymbol{d}_0)\|_2\\
&\hspace{8em}
 +\|\sqrt{\rho_0^R}\,\boldsymbol{h}_0^R
       -\sqrt{\rho_0}\,\boldsymbol{g}_0\|_1
 \Bigr).
\end{align*}
For the last term we used
$\|\boldsymbol{w}_R\|_\infty\le C\|\nabla\boldsymbol{w}_R\|_2$,
with $C$ independent of $R$. This term tends to zero because
\begin{align*}
&\|\sqrt{\rho_0^R}\,\boldsymbol{h}_0^R
       -\sqrt{\rho_0}\,\boldsymbol{g}_0\|_1\\
&\qquad\le \|\sqrt{\rho_0^R}\|_2
       \|\boldsymbol{h}_0^R-\boldsymbol{g}_0\|_2
 +\|\sqrt{\rho_0^R}-\sqrt{\rho_0}\|_2
       \|\boldsymbol{g}_0\|_2
 \longrightarrow0.
\end{align*}
The other terms tend to zero by the initial approximations,
including the uniform convergence of $\rho_0^R$ and the
strong $L^4$ convergence of $\nabla\boldsymbol{d}_0^R$.
Thus
\begin{align}
&\|\nabla\boldsymbol{w}_R\|_2
 +\|\sqrt{\rho_0^R}\,\boldsymbol{w}_R\|_2\longrightarrow0,
 \notag\\
&\boldsymbol{g}_0^R
 :=\boldsymbol{h}_0^R+\sqrt{\rho_0^R}\,\boldsymbol{w}_R
 \longrightarrow\boldsymbol{g}_0
 \quad\text{in }L^2.
\label{pr2_14}
\end{align}
It follows that the corrected velocity still satisfies
\eqref{pr2_4} with $\boldsymbol{v}_0^R$ replaced by
$\boldsymbol{u}_0^R$. The same $M_0$ and $T_0$ can
therefore be used for sufficiently large $R$.

At $t=0$, the momentum equation gives
\[
\sqrt{\rho_0^R}\,\boldsymbol{u}_t^R(0)
=\boldsymbol{g}_0^R
 -\sqrt{\rho_0^R}\,\boldsymbol{u}_0^R\cdot
                           \nabla\boldsymbol{u}_0^R,
\]
whose $L^2$ norm is uniformly bounded. Differentiating the
director equation in space at $t=0$, we obtain
\begin{align*}
\|\nabla\boldsymbol{d}_t^R(0)\|_2
\le C\bigl(
 &\|\nabla^3\boldsymbol{d}_0^R\|_2
 +\|\nabla\boldsymbol{u}_0^R\|_2
  \|\nabla\boldsymbol{d}_0^R\|_\infty\\
 &+\|\boldsymbol{u}_0^R\|_\infty
   \|\nabla^2\boldsymbol{d}_0^R\|_2
 +\|\nabla\boldsymbol{d}_0^R\|_\infty
   \|\nabla^2\boldsymbol{d}_0^R\|_2
 +\|\nabla\boldsymbol{d}_0^R\|_6^3
 \bigr)\le C.
\end{align*}
Consequently,
\begin{equation}
\|\sqrt{\rho_0^R}\,\boldsymbol{u}_t^R(0)\|_2
+\|\nabla\boldsymbol{d}_t^R(0)\|_2\le C.
\label{pr2_15}
\end{equation}

For each fixed $R$, the approximating data are smooth and
have positive density. The cutoff construction makes
$\boldsymbol{d}_0^R$ constant and
$\boldsymbol{v}_0^R,\boldsymbol{h}_0^R$ zero near the
boundary. The elliptic equation then gives
$\boldsymbol{u}_t^R(0)=0$ on $\partial B_R$, and the
director equation gives
$\partial_\nu\boldsymbol{d}_t^R(0)=0$ there.
We may therefore integrate the differential inequality
\eqref{hh19} from $t=0$. By Proposition~\ref{prop},
\eqref{pr2_15}, and Gronwall's inequality,
\begin{align}
&\sup_{0\le t\le T_0}
 \left(
 \|\sqrt{\rho^R}\,\boldsymbol{u}_t^R\|_2^2
 +\|\nabla\boldsymbol{d}_t^R\|_2^2
 \right)
 \notag\\
&\quad+\int_0^{T_0}
 \left(
 \|\nabla\boldsymbol{u}_t^R\|_2^2
 +\|\nabla^2\boldsymbol{d}_t^R\|_2^2
 \right)\,dt\le C.
\label{pr2_16}
\end{align}
The $L^2$ elliptic estimates \eqref{ii5} and \eqref{ii8}
then give the uniform $L^\infty(0,T_0;L^2)$ bounds for
$\nabla^2\boldsymbol{u}^R$ and $\nabla^3\boldsymbol{d}^R$.
Moreover,
\[
\|\rho^R\boldsymbol{u}_t^R\|_q
\le C\|\rho^R\|_q\|\nabla\boldsymbol{u}_t^R\|_2.
\]
Using this bound and \eqref{pr2_16} in the $L^q$ elliptic
inequalities \eqref{ii14} and \eqref{ii28}, we obtain the
two $L^2(0,T_0;L^q)$ bounds in \eqref{pr2_2}. The compactness
argument above and lower semicontinuity pass all these estimates
to the limit.

Finally, \eqref{pr2_16} gives
\begin{align*}
&\|\nabla\boldsymbol{u}^R(t)-\nabla\boldsymbol{u}_0^R\|_{L^2(B_R)}
 +\|\nabla\boldsymbol{d}^R(t)-\nabla\boldsymbol{d}_0^R\|_{H^1(B_R)}
 \le C\sqrt{t}.
\end{align*}
Passing to the limit on fixed balls and then exhausting
$\mathbb{R}^2$ identifies the initial gradients. The bounds
$\nabla\boldsymbol{u}_t\in L^2(0,T_0;L^2)$ and
$\nabla\boldsymbol{d}_t\in L^2(0,T_0;H^1)$ give the
asserted strong continuity.
\end{proof}

\section{A priori estimates and global continuation}\label{sec:global-continuation}

Let $(\rho,\boldsymbol{u},\boldsymbol{d})$ be the strong solution
obtained in Proposition~\ref{prop:2}, and let $[0,T]$ be any
finite interval on which it exists. Under radial symmetry, we write
\[
\rho(x,t)=\rho(r,t),\qquad
\boldsymbol{u}(x,t)=u(r,t)\frac{x}{r},\qquad
\boldsymbol{d}(x,t)=\boldsymbol{d}(r,t),
\qquad r=|x|.
\]
We define the effective viscous flux by
\begin{equation}
F=(2\mu+\lambda(\rho))\operatorname{div}\boldsymbol{u}
  -P-\frac12|\boldsymbol{d}_r|^2.
\label{s4_1}
\end{equation}
For $\rho>0$, set
\begin{equation}
\theta(\rho)=2\mu\log\rho+\frac{\rho^\beta}{\beta}.
\label{s4_2}
\end{equation}
The radial momentum equation gives
\begin{equation}
F_r=(\rho u)_t+(\rho u^2)_r
    +\frac{\rho u^2+|\boldsymbol{d}_r|^2}{r}.
\label{s4_3}
\end{equation}
For a.e. $t$, $\nabla\boldsymbol{u}(t)\in W^{1,q}$ and the radial
$H^1$ bound for $\nabla\boldsymbol{d}$ (see below), together with
$\rho(t)\in W^{1,q}$, imply
\begin{equation}
F(r,t)\longrightarrow0
\qquad\text{as }r\to\infty.
\label{s4_4}
\end{equation}

Define the radial momentum potential by
\begin{equation}
\xi(r,t)=-\int_r^\infty\rho(s,t)u(s,t)\,ds.
\label{s4_5}
\end{equation}
By the radial velocity estimate,
\begin{align*}
\|\xi(t)\|_\infty
&\le
 \left(\int_0^\infty\rho^2r\,dr\right)^{1/2}
 \left(\int_0^\infty\frac{u^2}{r}\,dr\right)^{1/2}\\
&\le C\|\rho(t)\|_2\|\nabla\boldsymbol{u}(t)\|_2.
\end{align*}
Integrating \eqref{s4_3} from a finite upper endpoint to $r$
and then passing to infinity in the sense of distributions
in time, we obtain
\[
(\partial_t+u\partial_r)\xi
=F+\int_r^\infty
   \frac{\rho u^2+|\boldsymbol{d}_s|^2}{s}\,ds.
\]
On positive-density trajectories, the continuity equation
and $\rho\theta'(\rho)=2\mu+\lambda(\rho)$ give
\[
(\partial_t+u\partial_r)\theta(\rho)
=-(2\mu+\lambda(\rho))\operatorname{div}\boldsymbol{u}.
\]
Adding these identities yields
\begin{equation}
(\partial_t+u\partial_r)(\theta+\xi)
=\int_r^\infty\frac{\rho u^2+|\boldsymbol{d}_s|^2}{s}\,ds
 -P-\frac12|\boldsymbol{d}_r|^2.
\label{s4_6}
\end{equation}

The basic energy inequality on the whole space is
\begin{align}
&\int_{\mathbb{R}^2}
 \left(\frac12\rho|\boldsymbol{u}|^2
       +\frac{\rho^\gamma}{\gamma-1}
       +\frac12|\nabla\boldsymbol{d}|^2\right)(x,t)\,dx
 \notag\\
&\quad+\int_0^t\int_{\mathbb{R}^2}
 \left[\mu|\nabla\boldsymbol{u}|^2
       +(\mu+\lambda(\rho))(\operatorname{div}\boldsymbol{u})^2
 \right]\,dx\,ds
 \notag\\
&\quad+\int_0^t
 \big\|\Delta\boldsymbol{d}
       +|\nabla\boldsymbol{d}|^2\boldsymbol{d}\big\|_2^2\,ds
 \notag\\
&\qquad\le
 \int_{\mathbb{R}^2}
 \left(\frac12\rho_0|\boldsymbol{u}_0|^2
       +\frac{\rho_0^\gamma}{\gamma-1}
       +\frac12|\nabla\boldsymbol{d}_0|^2\right)\,dx.
\label{s4_7}
\end{align}
On the initial existence interval, this follows from the ball
approximations and lower semicontinuity. On later strong-solution
intervals, the same energy calculation applies with spatial
cutoffs. In particular, the viscous cutoff terms vanish by
$\nabla\boldsymbol{u}\in L^2$ and $\boldsymbol{u}/r\in L^2$.

\begin{lemma}\label{lem:4.1}
Let $(\rho,\boldsymbol{u},\boldsymbol{d})$ be a radially
symmetric strong solution with initial data as in
Theorem~\ref{thm:1.1}. Then, for every $k\ge2$ and every
finite $T$ in its interval of existence,
\begin{equation}
\sup_{0\le t\le T}\int_{\mathbb{R}^2}
\left(\rho+\rho^{k\beta\gamma+1}\right)\,dx\le C,
\label{kk1}
\end{equation}
where $C$ depends only on $\mu,\beta,\gamma,k$, and the initial data.
\end{lemma}

\begin{proof}
Since $|\boldsymbol{d}|=1$, we have
$\boldsymbol{d}\cdot\boldsymbol{d}_r=0$ and
$\boldsymbol{d}\cdot\boldsymbol{d}_{rr}=-|\boldsymbol{d}_r|^2$.
In particular,
\begin{equation}
\bigl|\partial_r|\boldsymbol{d}_r|\bigr|
\le
\left|\boldsymbol{d}_{rr}
      +|\boldsymbol{d}_r|^2\boldsymbol{d}\right|
\quad\text{a.e.}
\label{kk2}
\end{equation}
The radial Hessian formula and
$\nabla^2\boldsymbol{d}\in L^2$ give
\[
\int_0^\infty
\left(|\boldsymbol{d}_{rr}|^2r
      +\frac{|\boldsymbol{d}_r|^2}{r}\right)\,dr<\infty.
\]
By Cauchy--Schwarz,
\[
\int_0^\infty\bigl|\partial_r|\boldsymbol{d}_r|^2\bigr|\,dr
\le 2\left(\int_0^\infty\frac{|\boldsymbol{d}_r|^2}{r}\,dr
     \right)^{1/2}
     \left(\int_0^\infty|\boldsymbol{d}_{rr}|^2r\,dr
     \right)^{1/2}<\infty.
\]
Thus $|\boldsymbol{d}_r|^2$ has limits at zero and infinity.
Both limits are zero by the integrability of
$|\boldsymbol{d}_r|^2/r$.

Expanding the director dissipation, we have
\begin{align}
\big|\Delta\boldsymbol{d}
       +|\nabla\boldsymbol{d}|^2\boldsymbol{d}\big|^2
&=
 \left|\boldsymbol{d}_{rr}
       +|\boldsymbol{d}_r|^2\boldsymbol{d}\right|^2
 +\frac{|\boldsymbol{d}_r|^2}{r^2}
 +\frac{2\boldsymbol{d}_{rr}\cdot\boldsymbol{d}_r}{r}.
\label{kk3}
\end{align}
The cross term vanishes after integration, since
\begin{equation}
\int_{\mathbb{R}^2}
 \frac{2\boldsymbol{d}_{rr}\cdot\boldsymbol{d}_r}{r}\,dx
=2\pi\bigl[|\boldsymbol{d}_r|^2\bigr]_0^\infty=0.
\label{kk5}
\end{equation}
Consequently,
\begin{align}
\big\|\Delta\boldsymbol{d}
       +|\nabla\boldsymbol{d}|^2\boldsymbol{d}\big\|_2^2
&=2\pi\int_0^\infty
 \left|\boldsymbol{d}_{rr}
       +|\boldsymbol{d}_r|^2\boldsymbol{d}\right|^2r\,dr
 \notag\\
&\quad+2\pi\int_0^\infty\frac{|\boldsymbol{d}_r|^2}{r}\,dr.
\label{kk4}
\end{align}
Using \eqref{s4_7}, we obtain
\begin{equation}
\int_0^T\int_{\mathbb{R}^2}
\frac{|\boldsymbol{d}_r|^2}{r^2}\,dx\,dt\le C.
\label{kk6}
\end{equation}
Furthermore, by \eqref{kk2} and \eqref{kk4},
\begin{align}
\|\nabla\boldsymbol{d}\|_\infty^2
&\le 2
 \left(\int_0^\infty\frac{|\boldsymbol{d}_r|^2}{r}\,dr\right)^{1/2}
 \left(\int_0^\infty
       \bigl|\partial_r|\boldsymbol{d}_r|\bigr|^2r\,dr
 \right)^{1/2}
 \notag\\
&\le C\big\|\Delta\boldsymbol{d}
             +|\nabla\boldsymbol{d}|^2\boldsymbol{d}\big\|_2^2.
\label{kk7}
\end{align}
Thus the basic energy inequality also gives
\begin{equation}
\int_0^T\|\nabla\boldsymbol{d}\|_\infty^2\,dt\le C.
\label{kk8}
\end{equation}

For $m>2$, define
\begin{equation}
f=
\begin{cases}
(\theta(\rho)+\xi)_+, & \rho>0,\\
0, & \rho=0.
\end{cases}
\label{kk12}
\end{equation}
Since $\xi$ is bounded on each existence interval and
$\theta(\rho)\to-\infty$ as $\rho\rightarrow0$, the logarithm
may be truncated near vacuum. The positive-part chain rule in
\eqref{s4_6} gives
\begin{equation}
(\partial_t+u\partial_r)f
\le \int_r^\infty\frac{\rho u^2}{s}\,ds
   +\int_r^\infty\frac{|\boldsymbol{d}_s|^2}{s}\,ds
\quad\text{a.e. on }\{f>0\}.
\label{kk15}
\end{equation}
Multiplying by $m\rho f^{m-1}$ and using the continuity
equation, we obtain
\begin{align}
\frac{d}{dt}\int_{\mathbb{R}^2}\rho f^m\,dx
&\le m\int_{\mathbb{R}^2}\rho f^{m-1}
      \left(\int_r^\infty\frac{\rho u^2}{s}\,ds\right)dx
 \notag\\
&\quad+m\int_{\mathbb{R}^2}\rho f^{m-1}
      \left(\int_r^\infty\frac{|\boldsymbol{d}_s|^2}{s}\,ds\right)dx.
\label{kk16}
\end{align}
Spatial cutoffs justify integration by parts since $f$ is bounded
and $\rho f^m\in L^1$.

Set $p=(\beta m+1)/\beta>2$. H\"older's inequality gives
\begin{align}
&\int_{\mathbb{R}^2}\rho f^{m-1}
      \left(\int_r^\infty\frac{\rho u^2}{s}\,ds\right)dx
 \notag\\
&\quad\le
 \left(\int_{\mathbb{R}^2}\rho f^m\,dx\right)^{(m-1)/m}
 \left(\int_{\mathbb{R}^2}\rho^{\beta m+1}\,dx
 \right)^{1/[m(\beta m+1)]}
 \left\|\int_r^\infty\frac{\rho u^2}{s}\,ds\right\|_p.
\label{kk17}
\end{align}
The velocity tail is bounded by $\|\rho\|_\infty\int_0^\infty u^2/s\,ds$
and decays as $O(r^{-2})$ by the energy bound, hence belongs to $L^p$.
By \eqref{bb2} and Lemma~\ref{lem:2.3},
\begin{align}
\left\|\int_r^\infty\frac{\rho u^2}{s}\,ds\right\|_p
&\le C\left\|\frac{\rho u^2}{r}\right\|_{2p/(p+2)}
 \le C\|\rho u\|_p\|u/r\|_2
 \notag\\
&\le C\|\rho\|_p\|\nabla\boldsymbol{u}\|_2^2
 \le C\left(1+\|\rho\|_{\beta m+1}\right)
          \|\nabla\boldsymbol{u}\|_2^2.
\label{kk18}
\end{align}
The last inequality uses mass conservation and
$p\le\beta m+1$. Substituting \eqref{kk18} into \eqref{kk17},
the largest power of $\int\rho^{\beta m+1}\,dx$ is
$(m+1)/[m(\beta m+1)]\le1/m$, since $\beta\ge1$.
Young's inequality therefore yields
\begin{align}
&\int_{\mathbb{R}^2}\rho f^{m-1}
 \left(\int_r^\infty\frac{\rho u^2}{s}\,ds\right)dx
 \notag\\
&\quad\le C\left(
 1+\int_{\mathbb{R}^2}\rho f^m\,dx
  +\int_{\mathbb{R}^2}\rho^{\beta m+1}\,dx\right)
 \|\nabla\boldsymbol{u}\|_2^2.
\label{kk19}
\end{align}

For the director term, H\"older's inequality with respect
to $\rho\,dx$ gives
\begin{align}
&\int_{\mathbb{R}^2}\rho f^{m-1}
 \left(\int_r^\infty\frac{|\boldsymbol{d}_s|^2}{s}\,ds\right)dx
 \notag\\
&\quad\le \frac1{2\pi}
 \left(\int_{\mathbb{R}^2}\frac{|\boldsymbol{d}_r|^2}{r^2}\,dx\right)
 \left(\int_{\mathbb{R}^2}\rho f^m\,dx\right)^{(m-1)/m}
 \left(\int_{\mathbb{R}^2}\rho\,dx\right)^{1/m}
 \notag\\
&\quad\le C\left(
 \int_{\mathbb{R}^2}\frac{|\boldsymbol{d}_r|^2}{r^2}\,dx\right)
 \left(1+\int_{\mathbb{R}^2}\rho f^m\,dx\right).
\label{kk20}
\end{align}

On $\{\rho\ge2\}$, we have $\rho^\beta\le C\theta(\rho)$
and $\theta(\rho)\le f+|\xi|$. On $\{\rho<2\}$, we use
$\rho^{\beta m+1}\le 2^{\beta m}\rho$. Therefore,
\begin{equation}
\int_{\mathbb{R}^2}\rho^{\beta m+1}\,dx
\le C+C\int_{\mathbb{R}^2}\rho f^m\,dx
     +C\int_{\mathbb{R}^2}\rho|\xi|^m\,dx.
\label{kk23}
\end{equation}
The potential $\xi$ is bounded and decays as $O(r^{-1})$ by mass
conservation and boundedness of $u$, so $\xi\in L^p$.
Using $\nabla\xi=\rho\boldsymbol{u}$, \eqref{bb2}, and the energy bound,
\begin{align}
\int_{\mathbb{R}^2}\rho|\xi|^m\,dx
&\le \|\rho\|_{\beta m+1}\|\xi\|_p^m
 \le C\|\rho\|_{\beta m+1}
          \|\rho\boldsymbol{u}\|_{2p/(p+2)}^m
 \notag\\
&\le C\|\rho\|_{\beta m+1}
       \|\sqrt{\rho}\,\boldsymbol{u}\|_2^m
       \|\rho\|_{p/2}^{m/2}
 \notag\\
&\le C\|\rho\|_{\beta m+1}^{(\beta m+1)/(2\beta)}
 =C\left(\int_{\mathbb{R}^2}\rho^{\beta m+1}\,dx
   \right)^{1/(2\beta)}.
\label{kk24}
\end{align}
In the last step, interpolation between $L^1$ and
$L^{\beta m+1}$ gives the exponent
$(\beta m-2\beta+1)/(2\beta)$ from $\|\rho\|_{p/2}^{m/2}$.
Since $1/(2\beta)<1$, Young's inequality in
\eqref{kk23}--\eqref{kk24} gives
\begin{equation}
\int_{\mathbb{R}^2}\rho^{\beta m+1}\,dx
\le C\left(1+\int_{\mathbb{R}^2}\rho f^m\,dx\right).
\label{kk22}
\end{equation}
Combining \eqref{kk16}, \eqref{kk19}, \eqref{kk20}, and
\eqref{kk22}, we obtain
\begin{align}
\frac{d}{dt}\left(1+\int_{\mathbb{R}^2}\rho f^m\,dx\right)
&\le C\left(\|\nabla\boldsymbol{u}\|_2^2
      +\int_{\mathbb{R}^2}\frac{|\boldsymbol{d}_r|^2}{r^2}\,dx
      \right)
 \notag\\
&\quad\times\left(1+\int_{\mathbb{R}^2}\rho f^m\,dx\right).
\label{kk25}
\end{align}

The initial moment is finite because
$\rho_0\in L^1\cap L^\infty$ and $\xi_0$ is bounded.
To identify this moment as $t\rightarrow0$, split the radial
integral defining $\xi$ into a neighborhood of the origin,
a fixed annulus, and a far-field region. The first contribution
is uniformly small by the bounds for $\rho$ and $u$, the
annular contribution converges by the strong $L^2$ trace of
$\rho\boldsymbol{u}$, and the tail is uniformly small by the
mass bound and boundedness of $u$. Hence $\xi(t)\to\xi_0$
uniformly. Together with the strong density trace and the
cutoff of the positive part near vacuum, this gives
\[
\int_{\mathbb{R}^2}\rho(t)f(t)^m\,dx
\longrightarrow
\int_{\mathbb{R}^2}\rho_0 f_0^m\,dx.
\]

By \eqref{s4_7} and \eqref{kk6}, the coefficient in
\eqref{kk25} is integrable in time with a bound independent
of $T$. Gronwall's inequality therefore yields
\begin{equation}
\sup_{0\le t\le T}\int_{\mathbb{R}^2}\rho f^m\,dx\le C.
\label{kk26}
\end{equation}
Taking $m=k\gamma>2$ in \eqref{kk22} and \eqref{kk26} and
using conservation of mass, we obtain \eqref{kk1}.
\end{proof}

\begin{lemma}[Higher integrability of the velocity]\label{lem:4.2}
Let $(\rho,\boldsymbol{u},\boldsymbol{d})$ be a radially
symmetric strong solution with initial data as in
Theorem~\ref{thm:1.1}. For a finite time $T$ in its interval
of existence, set
\begin{equation}
R_T=1+\sup_{0\le t\le T}\|\rho(t)\|_\infty,
\qquad
\delta=\frac{\sqrt{\mu}}{2(\mu+1)}R_T^{-\beta/2}.
\label{ll1}
\end{equation}
Then
\begin{equation}
\sup_{0\le t\le T}
\int_{\mathbb{R}^2}\rho|\boldsymbol{u}|^{2+\delta}\,dx
\le C(1+T),
\label{ll2}
\end{equation}
where $C$ depends only on the fixed parameters and the
initial data, and is independent of $R_T$ and $\delta$.
\end{lemma}

\begin{proof}
Since $R_T\ge1$ and $2\sqrt{\mu}\le\mu+1$, we have
$0<\delta\le1/4$.

Differentiating the director equation and testing with
$4|\nabla\boldsymbol{d}|^2\nabla\boldsymbol{d}$, we integrate
the transport term by parts. The identity
$\boldsymbol{d}\cdot\partial_i\boldsymbol{d}=0$ reduces the
contribution from the director nonlinearity to
$4\int_{\mathbb{R}^2}|\nabla\boldsymbol{d}|^6\,dx$.
The term involving $\nabla\boldsymbol{u}$ is controlled by
\begin{align*}
\int_{\mathbb{R}^2}
 |\nabla\boldsymbol{u}|\,|\nabla\boldsymbol{d}|^4\,dx
&\le \|\nabla\boldsymbol{u}\|_2
       \big\||\nabla\boldsymbol{d}|^2\big\|_4^2\\
&\le C\|\nabla\boldsymbol{u}\|_2\|\nabla\boldsymbol{d}\|_4^2
       \big\|\nabla|\nabla\boldsymbol{d}|^2\big\|_2\\
&\le \varepsilon
       \big\|\nabla|\nabla\boldsymbol{d}|^2\big\|_2^2
 +C_\varepsilon\|\nabla\boldsymbol{u}\|_2^2
                  \|\nabla\boldsymbol{d}\|_4^4.
\end{align*}
Absorbing the first term into the director dissipation and bounding
$\int_{\mathbb{R}^2}|\nabla\boldsymbol{d}|^6\,dx$ by
$\|\nabla\boldsymbol{d}\|_\infty^2\|\nabla\boldsymbol{d}\|_4^4$, we obtain
\begin{equation}\label{eq:director-L4-differential}
\begin{aligned}
&\frac{d}{dt}\|\nabla\boldsymbol{d}\|_4^4
 +\bigl\||\nabla\boldsymbol{d}|\,|\nabla^2\boldsymbol{d}|\bigr\|_2^2
 +\bigl\|\nabla(|\nabla\boldsymbol{d}|^2)\bigr\|_2^2\\
&\qquad\le C\left(
 \|\nabla\boldsymbol{u}\|_2^2+\|\nabla\boldsymbol{d}\|_\infty^2
 \right)\|\nabla\boldsymbol{d}\|_4^4.
\end{aligned}
\end{equation}
By \eqref{s4_7}, \eqref{kk8}, and the radial velocity estimate
\eqref{cc1},
\begin{equation}\label{rm4_4}
\int_0^T\left(
 \|\nabla\boldsymbol{u}\|_2^2
 +\|\boldsymbol{u}\|_\infty^2
 +\|\nabla\boldsymbol{d}\|_\infty^2
\right)\,dt\le C,
\end{equation}
where $C$ is independent of $T$.
The strong $L^2$ trace of $\nabla\boldsymbol{d}$ and its
uniform $H^1$ bound give the strong $L^4$ trace by interpolation.
Gronwall's inequality applied to \eqref{eq:director-L4-differential}
therefore gives
\begin{equation}\label{rm4_5}
\sup_{0\le t\le T}\|\nabla\boldsymbol{d}(t)\|_4^4\le C.
\end{equation}
Integrating \eqref{eq:director-L4-differential} and using
\eqref{rm4_4} and \eqref{rm4_5}, we obtain
\begin{equation}\label{rm4_6}
\int_0^T\left(
 \bigl\||\nabla\boldsymbol{d}|\,|\nabla^2\boldsymbol{d}|\bigr\|_2^2
 +\bigl\|\nabla(|\nabla\boldsymbol{d}|^2)\bigr\|_2^2
\right)\,dt\le C.
\end{equation}

Testing the momentum equation with
$(2+\delta)|\boldsymbol{u}|^\delta\boldsymbol{u}$
and using the continuity equation, we obtain
\begin{align}
&\frac{d}{dt}\int_{\mathbb{R}^2}
     \rho|\boldsymbol{u}|^{2+\delta}\,dx
 +\mu(2+\delta)\int_{\mathbb{R}^2}
     |\boldsymbol{u}|^\delta|\nabla\boldsymbol{u}|^2\,dx
 \notag\\
&\quad+\mu\delta(2+\delta)\int_{\mathbb{R}^2}
     |\boldsymbol{u}|^\delta
     \big|\nabla|\boldsymbol{u}|\big|^2\,dx
 \notag\\
&\quad+(2+\delta)\int_{\mathbb{R}^2}
     (\mu+\lambda)|\boldsymbol{u}|^\delta
     |\operatorname{div}\boldsymbol{u}|^2\,dx
 \notag\\
&\le \delta(2+\delta)\int_{\mathbb{R}^2}
     (\mu+\lambda)|\boldsymbol{u}|^\delta
     |\nabla\boldsymbol{u}|\,|\operatorname{div}\boldsymbol{u}|\,dx
 \notag\\
&\quad+C(2+\delta)\int_{\mathbb{R}^2}
     \bigl(P+|\nabla\boldsymbol{d}|^2\bigr)
     |\boldsymbol{u}|^\delta|\nabla\boldsymbol{u}|\,dx.
\label{ll3}
\end{align}
Here we used
\[
\big|\nabla(|\boldsymbol{u}|^\delta\boldsymbol{u})\big|
\le(1+\delta)|\boldsymbol{u}|^\delta|\nabla\boldsymbol{u}|.
\]
The integrations by parts can be justified with spatial
cutoffs at positive times. In particular, the viscous cutoff
errors are controlled by $\nabla\boldsymbol{u}\in L^2$ and
$\boldsymbol{u}/r\in L^2$.

For the bulk-viscosity cross term, Young's inequality gives
\begin{align}
&\delta(2+\delta)\int_{\mathbb{R}^2}
  (\mu+\lambda)|\boldsymbol{u}|^\delta
  |\nabla\boldsymbol{u}|\,|\operatorname{div}\boldsymbol{u}|\,dx
 \notag\\
&\quad\le \frac{2+\delta}{2}\int_{\mathbb{R}^2}
  (\mu+\lambda)|\boldsymbol{u}|^\delta
  |\operatorname{div}\boldsymbol{u}|^2\,dx
 \notag\\
&\qquad+\frac{\delta^2(2+\delta)}{2}\int_{\mathbb{R}^2}
  (\mu+\lambda)|\boldsymbol{u}|^\delta
  |\nabla\boldsymbol{u}|^2\,dx.
\label{ll5}
\end{align}
The first term is absorbed by the bulk-viscosity dissipation.
Since $\mu+\lambda(\rho)\le(\mu+1)R_T^\beta$, we have
\begin{equation}
\frac{\delta^2}{2}(\mu+\lambda(\rho))
\le \frac{\mu}{8(\mu+1)^2}R_T^{-\beta}(\mu+1)R_T^\beta
=\frac{\mu}{8(\mu+1)}
\le\frac{\mu}{8}.
\label{ll6}
\end{equation}
The second term is therefore absorbed by the shear-viscosity
dissipation.

For the pressure and director stress terms, weighted Young's
inequality gives
\begin{align*}
&C(2+\delta)\int_{\mathbb{R}^2}
 (P+|\nabla\boldsymbol{d}|^2)
 |\boldsymbol{u}|^\delta|\nabla\boldsymbol{u}|\,dx\\
&\quad\le \varepsilon\int_{\mathbb{R}^2}
 |\boldsymbol{u}|^\delta|\nabla\boldsymbol{u}|^2\,dx\\
&\qquad+C_\varepsilon\|\boldsymbol{u}\|_\infty^\delta
 \left(\|\rho\|_{2\gamma}^{2\gamma}
      +\|\nabla\boldsymbol{d}\|_4^4\right).
\end{align*}
By Lemma~\ref{lem:4.1} with $k=3$ and interpolation with the
conserved mass, $\|\rho\|_{2\gamma}^{2\gamma}\le C$.
Combining this bound with the director estimate above, the
radial velocity estimate, and $z^\delta\le1+z^2$ for $z\ge0$,
we obtain
\begin{equation}
\frac{d}{dt}\int_{\mathbb{R}^2}\rho|\boldsymbol{u}|^{2+\delta}\,dx
+c_\mu\int_{\mathbb{R}^2}
 |\boldsymbol{u}|^\delta|\nabla\boldsymbol{u}|^2\,dx
\le C\left(1+\|\nabla\boldsymbol{u}\|_2^2\right).
\label{ll7}
\end{equation}
Here $c_\mu>0$ and $C$ are independent of $R_T$ and $\delta$.

We integrate \eqref{ll7} from $\tau>0$ to $t$. To pass to
$\tau=0$, Proposition~\ref{prop:2} gives
$\rho(\tau)\to\rho_0$ in $L^1$ and
$(\rho\boldsymbol{u})(\tau)\to\rho_0\boldsymbol{u}_0$ in
$L^2$. Along a subsequence of any sequence $\tau\rightarrow0$,
these convergences imply
$\boldsymbol{u}(\tau)\to\boldsymbol{u}_0$ almost everywhere
on $\{\rho_0>0\}$. Thus
\begin{align*}
&\quad \left|
\int_{\mathbb{R}^2}\rho(\tau)
|\boldsymbol{u}(\tau)|^{2+\delta}\,dx
-\int_{\mathbb{R}^2}\rho_0|\boldsymbol{u}_0|^{2+\delta}\,dx
\right|\\
&\le\|\boldsymbol{u}(\tau)\|_\infty^{2+\delta}\|\rho(\tau)-\rho_0\|_1+\int_{\mathbb{R}^2}\rho_0\left||\boldsymbol{u}(\tau)|^{2+\delta}-|\boldsymbol{u}_0|^{2+\delta}\right|\,dx
\longrightarrow0
\end{align*}
by the velocity bound on the fixed existence interval and
dominated convergence. The initial moment is bounded uniformly
in $\delta$, since
\[
\int_{\mathbb{R}^2}\rho_0|\boldsymbol{u}_0|^{2+\delta}\,dx
\le \bigl(1+\|\boldsymbol{u}_0\|_\infty^2\bigr)
      \|\sqrt{\rho_0}\,\boldsymbol{u}_0\|_2^2.
\]
Letting $\tau\rightarrow0$ and using the basic energy
inequality \eqref{s4_7}, we obtain
\begin{equation}
\sup_{0\le t\le T}\int_{\mathbb{R}^2}
\rho|\boldsymbol{u}|^{2+\delta}\,dx\le C(1+T).
\label{ll8}
\end{equation}
\end{proof}

\begin{lemma}[Upper bound of the density]\label{lem:4.3}
Let $(\rho,\boldsymbol{u},\boldsymbol{d})$ be a radially symmetric
strong solution with initial data as in Theorem~\ref{thm:1.1}.
For every finite $T$ in the interval of existence,
\begin{equation}
\sup_{0\le t\le T}\|\rho(t)\|_{L^\infty(\mathbb{R}^2)}
\le C(T),
\label{mm2}
\end{equation}
where $C(T)$ depends only on $T$, the fixed parameters, and the
initial data.
\end{lemma}

\begin{proof}
Let $R_T$ and $\delta$ be as in \eqref{ll1}. The constants below
are independent of $R_T$ and $\delta$.

If $\rho(r,t)>0$, the backward characteristic from $(r,t)$
stays in the positive-density region. The initial value of
$\theta+\xi$ is bounded above by the monotonicity of $\theta$
and the estimate
$\|\xi_0\|_\infty\le C\|\rho_0\|_2\|\nabla\boldsymbol{u}_0\|_2$.
Integrating \eqref{s4_6} along the characteristic and using the
radial velocity estimate and \eqref{kk6}, we obtain
\begin{align}
(\theta+\xi)(r,t)
&\le C+\int_0^t\|\rho(\tau)\|_\infty\int_0^\infty\frac{|u(s,\tau)|^2}{s}\,ds\,d\tau
+\int_0^t\int_0^\infty
\frac{|\boldsymbol{d}_s(s,\tau)|^2}{s}\,ds\,d\tau
 \notag\\
&\le C+C\int_0^t\|\rho(\tau)\|_\infty
                   \|\nabla\boldsymbol{u}(\tau)\|_2^2\,d\tau.
\label{mm7}
\end{align}

By H\"older's inequality with exponents $2+\delta$ and
$(2+\delta)/(1+\delta)$,
\begin{align}
|\xi(r,t)|
&\le
 \left(\int_0^\infty\rho|u|^{2+\delta}s\,ds\right)^{1/(2+\delta)}
 \left(\int_0^\infty
   \rho\,s^{-1/(1+\delta)}\,ds\right)^{(1+\delta)/(2+\delta)}
 \notag\\
&\le C(T)\left(
 R_T\int_0^1 s^{-1/(1+\delta)}\,ds
 +\int_1^\infty\rho s\,ds
 \right)^{(1+\delta)/(2+\delta)}
 \notag\\
&\le C(T)\left(1+\frac{R_T}{\delta}\right)^{(1+\delta)/(2+\delta)}
 \notag\\
&\le C(T)R_T^{(1+\beta/2)(1+\delta)/(2+\delta)}
 \le C(T)R_T^{5/8+5\beta/16},
\label{mm11}
\end{align}
where we used \eqref{ll2}, conservation of mass, and
$0<\delta\le1/4$.

On $\{\rho\ge2\}$, we have
$\rho^\beta\le\beta\theta(\rho)
\le\beta[(\theta+\xi)+|\xi|]$.
On $\{\rho<2\}$, we use $\rho^\beta\le2^\beta$.
Thus \eqref{mm7} and \eqref{mm11} give
\begin{align*}
\|\rho(t)\|_\infty^\beta
&\le C(T)\bigl(1+R_T^{5/8+5\beta/16}\bigr)+C\int_0^t\|\rho(\tau)\|_\infty
\|\nabla\boldsymbol{u}(\tau)\|_2^2\,d\tau.
\end{align*}

If $\beta>1$, the basic energy inequality \eqref{s4_7} gives
\begin{equation}
R_T^\beta
\le C(T)\bigl(1+R_T+R_T^{5/8+5\beta/16}\bigr).
\label{mm16}
\end{equation}
Since $1<\beta$ and $5/8+5\beta/16<\beta$, Young's inequality
yields $R_T\le C(T)$.

If $\beta=1$, then $5/8+5\beta/16=15/16$. Keeping the time
integral, we obtain
\begin{equation}
\|\rho(t)\|_\infty
\le C(T)(1+R_T^{15/16})
+C\int_0^t\|\nabla\boldsymbol{u}(\tau)\|_2^2
                 \|\rho(\tau)\|_\infty\,d\tau.
\label{mm21}
\end{equation}
By \eqref{s4_7} and Gronwall's inequality,
\[
\|\rho(t)\|_\infty\le C(T)(1+R_T^{15/16}).
\]
Taking the supremum in time gives
\begin{equation}
R_T\le C(T)(1+R_T^{15/16}).
\label{mm24}
\end{equation}
Since $15/16<1$, Young's inequality again yields $R_T\le C(T)$.
\end{proof}

\begin{lemma}\label{lem:4.4}
Let $(\rho,\boldsymbol{u},\boldsymbol{d})$ be the radially symmetric strong
solution considered in Lemma~\ref{lem:4.3}. Set
\begin{equation}\label{nn2}
F=(2\mu+\lambda(\rho))\operatorname{div}\boldsymbol{u}
  -P-\frac12|\nabla\boldsymbol{d}|^2,
\qquad
\dot{\boldsymbol{u}}=\boldsymbol{u}_t+\boldsymbol{u}\cdot\nabla\boldsymbol{u}.
\end{equation}
Then there exists a constant $C$, depending only on $\mu$, $\beta$, $\gamma$,
$q$, $T$, and the initial data, such that
\begin{equation}\label{nn1}
\begin{aligned}
&\sup_{0<t\le T}
\left(
  \int_{\mathbb{R}^2}\frac{F^2}{2\mu+\lambda(\rho)}\,dx
  +\|\nabla\boldsymbol{u}\|_2^2+\|\nabla^2\boldsymbol{d}\|_2^2
\right)\\
&\quad+\int_0^T
\left(
  \|\sqrt{\rho}\,\dot{\boldsymbol{u}}\|_2^2
  +\|\nabla\boldsymbol{d}_t\|_2^2+\|\nabla^3\boldsymbol{d}\|_2^2
\right)\,dt
\le C.
\end{aligned}
\end{equation}
\end{lemma}

\begin{proof}
All spatial integrals and norms below are over $\mathbb{R}^2$.
By Lemma~\ref{lem:4.3},
\begin{equation}\label{nn16}
2\mu\le 2\mu+\lambda(\rho)\le C.
\end{equation}
Since $\boldsymbol{u}$ is curl-free,
\begin{equation}\label{nn6}
\Delta\boldsymbol{u}=\nabla\operatorname{div}\boldsymbol{u}.
\end{equation}
Thus the momentum equation gives
\[
\rho\dot{\boldsymbol{u}}
=\nabla F+\nabla|\nabla\boldsymbol{d}|^2
-\operatorname{div}(\nabla\boldsymbol{d}\odot\nabla\boldsymbol{d}),
\]
and hence
\begin{equation}\label{nn18}
\|\nabla F\|_2
\le C\|\sqrt{\rho}\,\dot{\boldsymbol{u}}\|_2
+C\bigl\||\nabla\boldsymbol{d}|\,|\nabla^2\boldsymbol{d}|\bigr\|_2.
\end{equation}

Write $D_t=\partial_t+\boldsymbol{u}\cdot\nabla$ and
$\boldsymbol{u}=u(r,t)x/r$. Then
\[
\operatorname{div}\dot{\boldsymbol{u}}
=D_t\operatorname{div}\boldsymbol{u}
 +(\operatorname{div}\boldsymbol{u})^2-2\frac{uu_r}{r}.
\]
By the definition of $F$,
\begin{equation}\label{nn11}
\operatorname{div}\boldsymbol{u}
=\frac{F+P+\frac12|\nabla\boldsymbol{d}|^2}{2\mu+\lambda}.
\end{equation}
Differentiating this identity gives
\[
\begin{aligned}
F D_t\operatorname{div}\boldsymbol{u}
={}&\frac12 D_t\left(\frac{F^2}{2\mu+\lambda}\right)
-\frac{F D_t\lambda}{(2\mu+\lambda)^2}
 \left(\frac12F+P+\frac12|\nabla\boldsymbol{d}|^2\right)\\
&+\frac{F}{2\mu+\lambda}
  \left(D_tP+\nabla\boldsymbol{d}:D_t\nabla\boldsymbol{d}\right).
\end{aligned}
\]
The continuity equation gives
\begin{equation}\label{nn12}
D_t\rho=-\rho\operatorname{div}\boldsymbol{u}.
\end{equation}
Testing the momentum equation with $\dot{\boldsymbol{u}}$ and using
$D_t\lambda=-\beta\lambda\operatorname{div}\boldsymbol{u}$,
$D_tP=-\gamma P\operatorname{div}\boldsymbol{u}$, and \eqref{nn11},
we obtain
\begin{align}
&\frac12\frac{d}{dt}\int_{\mathbb R^2}
  \frac{F^2}{2\mu+\lambda}\,dx
  +\int_{\mathbb R^2}\rho|\dot{\boldsymbol{u}}|^2\,dx
\notag\\
&\le C\int_{\mathbb R^2}
  F^2|\operatorname{div}\boldsymbol{u}|\,dx
  +C\int_{\mathbb R^2}
  |F|P|\operatorname{div}\boldsymbol{u}|\,dx
\notag\\
&\quad+\left|\int_{\mathbb R^2}
  2F\frac{u u_r}{r}\,dx\right|
  +C\int_{\mathbb R^2}
  |F||\nabla\boldsymbol{d}|^2
  |\operatorname{div}\boldsymbol{u}|\,dx
\notag\\
&\quad+\left|\int_{\mathbb R^2}
  \frac{F}{2\mu+\lambda}
  \nabla\boldsymbol{d}:D_t\nabla\boldsymbol{d}\,dx\right|
\notag\\
&\quad+\int_{\mathbb R^2}
  (\nabla\boldsymbol{d}\otimes\nabla\boldsymbol{d})
  :\nabla\dot{\boldsymbol{u}}\,dx
  -\int_{\mathbb R^2}
  |\nabla\boldsymbol{d}|^2
  \operatorname{div}\dot{\boldsymbol{u}}\,dx
\notag\\
&=\sum_{i=1}^7J_i.
\label{nn15}
\end{align}

By interpolation and \eqref{nn18},
\[
\begin{aligned}
J_1
&\le C\|F\|_4^2\|\operatorname{div}\boldsymbol{u}\|_2
 \le C\|F\|_2\|\nabla F\|_2\|\nabla\boldsymbol{u}\|_2\\
&\le \varepsilon\|\sqrt{\rho}\,\dot{\boldsymbol{u}}\|_2^2
 +C_\varepsilon\|F\|_2^2\|\nabla\boldsymbol{u}\|_2^2
 +C_\varepsilon\bigl\||\nabla\boldsymbol{d}|\,|\nabla^2\boldsymbol{d}|\bigr\|_2^2.
\end{aligned}
\]
Moreover,
\[
\begin{aligned}
J_2
&\le C\|P\|_\infty\|F\|_2\|\nabla\boldsymbol{u}\|_2
 \le C\bigl(\|F\|_2^2+\|\nabla\boldsymbol{u}\|_2^2\bigr),\\
J_3
&=\left|-\int F_r\frac{u^2}{r}\,dx\right|
 \le \|\nabla F\|_2\|u\|_\infty\|u/r\|_2\\
&\le \varepsilon\|\sqrt{\rho}\,\dot{\boldsymbol{u}}\|_2^2
 +C_\varepsilon\|\nabla\boldsymbol{u}\|_2^4
 +C_\varepsilon\bigl\||\nabla\boldsymbol{d}|\,|\nabla^2\boldsymbol{d}|\bigr\|_2^2,\\
J_4
&\le C\|\nabla\boldsymbol{d}\|_\infty^2
 \|F\|_2\|\nabla\boldsymbol{u}\|_2
 \le C\|\nabla\boldsymbol{d}\|_\infty^2
 \bigl(\|F\|_2^2+\|\nabla\boldsymbol{u}\|_2^2\bigr).
\end{aligned}
\]
Here $J_3$ uses radial integration by parts and Lemma~\ref{lem:2.3}.

\[
\begin{aligned}
J_5\le{}&
 C\|F\|_2\|\nabla\boldsymbol{d}\|_\infty^2\|\nabla\boldsymbol{u}\|_2
 +C\|F\|_4\|\nabla\boldsymbol{d}\|_4\|\nabla^3\boldsymbol{d}\|_2\\
&+C\|F\|_2\|\nabla\boldsymbol{d}\|_\infty^2\|\nabla\boldsymbol{d}\|_4^2.
\end{aligned}
\]
For the middle term, \eqref{rm4_5}, interpolation, and Young's inequality yield
\[
\begin{aligned}
&C\|F\|_4\|\nabla\boldsymbol{d}\|_4\|\nabla^3\boldsymbol{d}\|_2\\
&\quad\le C\|F\|_2^{1/2}\|\nabla F\|_2^{1/2}\|\nabla^3\boldsymbol{d}\|_2\\
&\quad\le \delta\|\nabla^3\boldsymbol{d}\|_2^2
   +C_\delta\|F\|_2\|\nabla F\|_2\\
&\quad\le \delta\|\nabla^3\boldsymbol{d}\|_2^2
   +\varepsilon\|\sqrt{\rho}\,\dot{\boldsymbol{u}}\|_2^2
   +C_{\varepsilon,\delta}
    \left(\|F\|_2^2
          +\bigl\||\nabla\boldsymbol{d}|\,|\nabla^2\boldsymbol{d}|\bigr\|_2^2
    \right).
\end{aligned}
\]
The first and last terms in the bound for $J_5$ are controlled by
$C\|\nabla\boldsymbol{d}\|_\infty^2
(1+\|F\|_2^2+\|\nabla\boldsymbol{u}\|_2^2)$.

Splitting $\dot{\boldsymbol{u}}=\boldsymbol{u}_t+
\boldsymbol{u}\cdot\nabla\boldsymbol{u}$ and integrating the terms containing
$\boldsymbol{u}_t$ by parts, we find
\[
\begin{aligned}
J_6+J_7\le{}&
\frac{d}{dt}\int
\left[
(\nabla\boldsymbol{d}\odot\nabla\boldsymbol{d}):\nabla\boldsymbol{u}
-|\nabla\boldsymbol{d}|^2\operatorname{div}\boldsymbol{u}
\right]\,dx\\
&+C\|\nabla\boldsymbol{d}\|_\infty
  \|\nabla\boldsymbol{d}_t\|_2\|\nabla\boldsymbol{u}\|_2\\
&+C\bigl\||\nabla\boldsymbol{d}|\,|\nabla^2\boldsymbol{d}|\bigr\|_2
  \|\boldsymbol{u}\|_\infty\|\nabla\boldsymbol{u}\|_2.
\end{aligned}
\]
By Young's inequality, the last two terms are bounded by
\[
\begin{aligned}
&\varepsilon\|\nabla\boldsymbol{d}_t\|_2^2
+C_\varepsilon
 \bigl(\|\nabla\boldsymbol{d}\|_\infty^2+\|\boldsymbol{u}\|_\infty^2\bigr)
 \|\nabla\boldsymbol{u}\|_2^2
+C\bigl\||\nabla\boldsymbol{d}|\,|\nabla^2\boldsymbol{d}|\bigr\|_2^2.
\end{aligned}
\]

Testing \eqref{s1_1} with $-\Delta\boldsymbol{d}_t$, we obtain
\begin{equation}\label{nn39}
\begin{aligned}
\frac12\frac{d}{dt}\|\Delta\boldsymbol{d}\|_2^2+\|\nabla\boldsymbol{d}_t\|_2^2
={}&-\int\nabla(\boldsymbol{u}\cdot\nabla\boldsymbol{d}):
               \nabla\boldsymbol{d}_t\,dx\\
&+\int\nabla(|\nabla\boldsymbol{d}|^2\boldsymbol{d}):
               \nabla\boldsymbol{d}_t\,dx.
\end{aligned}
\end{equation}
By the product rule,
\[
\begin{aligned}
&\|\nabla(\boldsymbol{u}\cdot\nabla\boldsymbol{d})\|_2
 +\|\nabla(|\nabla\boldsymbol{d}|^2\boldsymbol{d})\|_2\\
&\quad\le C\|\nabla\boldsymbol{d}\|_\infty\|\nabla\boldsymbol{u}\|_2
+C\bigl(\|\boldsymbol{u}\|_\infty+\|\nabla\boldsymbol{d}\|_\infty\bigr)
 \|\nabla^2\boldsymbol{d}\|_2
+C\|\nabla\boldsymbol{d}\|_\infty\|\nabla\boldsymbol{d}\|_4^2.
\end{aligned}
\]
Set $A=1+\|\nabla\boldsymbol{u}\|_2^2+\|\boldsymbol{u}\|_\infty^2
+\|\nabla\boldsymbol{d}\|_\infty^2$.
Young's inequality, \eqref{rm4_5}, and
$\|\nabla^2\boldsymbol{d}\|_2=\|\Delta\boldsymbol{d}\|_2$ give
\[
\begin{aligned}
\frac12\frac{d}{dt}\|\Delta\boldsymbol{d}\|_2^2
+\frac12\|\nabla\boldsymbol{d}_t\|_2^2
\le CA\bigl(1+\|\nabla\boldsymbol{u}\|_2^2+\|\Delta\boldsymbol{d}\|_2^2\bigr).
\end{aligned}
\]
Using the same product bound in \eqref{s1_1} and the elliptic estimate gives
\begin{equation}\label{nn46}
\|\nabla^3\boldsymbol{d}\|_2^2
\le C_*\|\nabla\boldsymbol{d}_t\|_2^2
+CA\bigl(1+\|\nabla\boldsymbol{u}\|_2^2+\|\Delta\boldsymbol{d}\|_2^2\bigr).
\end{equation}

By the basic energy estimate \eqref{s4_7} and the density upper bound,
$\|P\|_2^2\le\|P\|_\infty\int P\,dx\le C$. Moreover,
\begin{equation}\label{nn50}
(2\mu+\lambda)\operatorname{div}\boldsymbol{u}
=F+P+\tfrac12|\nabla\boldsymbol{d}|^2.
\end{equation}
Since $\|\nabla\boldsymbol{u}\|_2=\|\operatorname{div}\boldsymbol{u}\|_2$,
\eqref{nn16}, \eqref{nn50}, and \eqref{rm4_5} imply
\begin{equation}\label{nn52}
\|\nabla\boldsymbol{u}\|_2^2
\le C\left(1+\int\frac{F^2}{2\mu+\lambda}\,dx\right).
\end{equation}
Define
\begin{equation}\label{nn53}
\begin{aligned}
Y={}&\frac12\int\frac{F^2}{2\mu+\lambda}\,dx
+\frac12\|\Delta\boldsymbol{d}\|_2^2+C_0\\
&-\int\left[
(\nabla\boldsymbol{d}\odot\nabla\boldsymbol{d}):\nabla\boldsymbol{u}
-|\nabla\boldsymbol{d}|^2\operatorname{div}\boldsymbol{u}
\right]\,dx.
\end{aligned}
\end{equation}
The absolute value of the last integral is bounded by
$C\|\nabla\boldsymbol{d}\|_4^2\|\nabla\boldsymbol{u}\|_2
\le\varepsilon\|\nabla\boldsymbol{u}\|_2^2+C_\varepsilon$.
Taking $\varepsilon$ sufficiently small and $C_0$ sufficiently large, we obtain
\[
Y\simeq 1+\int\frac{F^2}{2\mu+\lambda}\,dx+\|\Delta\boldsymbol{d}\|_2^2.
\]

Combining the preceding estimates, choose $\varepsilon$ small enough that
$1-3\varepsilon>0$ and $\tfrac12-\varepsilon>0$.
Then choose $\delta>0$ so that $2C_*\delta<\tfrac12-\varepsilon$.
Using \eqref{nn46} to absorb the term
$\delta\|\nabla^3\boldsymbol{d}\|_2^2$ from $J_5$ and retain a positive multiple
of this norm on the left, we obtain
\begin{equation}\label{nn55}
\begin{aligned}
\frac{dY}{dt}
+c\left(
 \|\sqrt{\rho}\,\dot{\boldsymbol{u}}\|_2^2
 +\|\nabla\boldsymbol{d}_t\|_2^2+\|\nabla^3\boldsymbol{d}\|_2^2
\right)
\le CAY+C\bigl\||\nabla\boldsymbol{d}|\,|\nabla^2\boldsymbol{d}|\bigr\|_2^2.
\end{aligned}
\end{equation}
By \eqref{rm4_4} and \eqref{rm4_6}, the coefficient $A$ and the last term
on the right are integrable on $(0,T)$. Proposition~\ref{prop:2} gives a bound
for $Y(\tau)$ uniform for sufficiently small $\tau>0$.
Applying Gronwall's inequality on $[\tau,T]$ and letting $\tau\rightarrow0$
proves \eqref{nn1}.
\end{proof}

\begin{lemma}\label{lem:4.5}
Let $(\rho,\boldsymbol{u},\boldsymbol{d})$ be the radially symmetric strong
solution considered in Lemma~\ref{lem:4.4}. Then there exists a constant $C$,
depending only on $\mu$, $\beta$, $\gamma$, $q$, $T$, and the initial data,
such that
\begin{equation}\label{oo1}
\begin{aligned}
&\sup_{0<t\le T}t\left(
  \|\sqrt{\rho}\,\dot{\boldsymbol{u}}\|_2^2
  +\|\nabla\boldsymbol{d}_t\|_2^2
\right)+\int_0^T t\left(
  \|\nabla\dot{\boldsymbol{u}}\|_2^2
  +\|\nabla^2\boldsymbol{d}_t\|_2^2
\right)\,dt
\le C.
\end{aligned}
\end{equation}
Moreover,
\begin{equation}\label{oo2}
\sup_{0<t\le T}t\|\nabla^3\boldsymbol{d}\|_2^2\le C.
\end{equation}
\end{lemma}

\begin{proof}
All spatial integrals and norms are taken over $\mathbb{R}^2$.
By \eqref{s4_7} and Lemmas~\ref{lem:4.3} and~\ref{lem:4.4},
\[
\|P\|_4^4\le \|P\|_\infty^3\|P\|_1\le C,
\qquad \|F\|_2\le C.
\]
Applying Lemma~\ref{lem:2.3} to $\boldsymbol{u}$ and to each radial
vector field $\nabla d^\ell=(\partial_r d^\ell)x/r$, we obtain
\begin{equation}\label{oo9}
\|\boldsymbol{u}\|_\infty+\|\nabla\boldsymbol{d}\|_\infty
\le C\bigl(\|\nabla\boldsymbol{u}\|_2+\|\nabla^2\boldsymbol{d}\|_2\bigr)
\le C.
\end{equation}
Together with \eqref{s4_7}, this gives
$\|\nabla\boldsymbol{d}\|_4+\|\nabla\boldsymbol{d}\|_8\le C$.
Since $\operatorname{curl}\boldsymbol{u}=0$, the $L^4$ elliptic estimate
for $\boldsymbol{u}$, \eqref{nn11}, and the two-dimensional interpolation
inequality yield
\begin{equation}\label{oo11}
\begin{aligned}
\|\nabla\boldsymbol{u}\|_4^4
&\le C\|\operatorname{div}\boldsymbol{u}\|_4^4\\
&\le C\bigl(\|F\|_4^4+\|P\|_4^4+\|\nabla\boldsymbol{d}\|_8^8\bigr)\\
&\le C\bigl(1+\|F\|_2^2\|\nabla F\|_2^2\bigr)
 \le C\bigl(1+\|\sqrt{\rho}\,\dot{\boldsymbol{u}}\|_2^2\bigr),
\end{aligned}
\end{equation}
where the last inequality follows from \eqref{nn18} and \eqref{oo9}.

On positive-time intervals, apply $\partial_t+\operatorname{div}(\boldsymbol{u}\,\cdot)$
to the $j$-th momentum equation and test with $\dot u_j$, summing over
repeated indices. Spatial cutoffs and regularization justify the tests.
The continuity equation gives
\[
\int \dot u_j
\left[\partial_t(\rho\dot u_j)+\partial_k(\rho u_k\dot u_j)\right]\,dx
=\frac12\frac{d}{dt}\|\sqrt{\rho}\,\dot{\boldsymbol{u}}\|_2^2.
\]
Using
\[
\begin{aligned}
(\partial_t+\boldsymbol{u}\cdot\nabla)\lambda
&=-\beta\lambda\operatorname{div}\boldsymbol{u},\\
(\partial_t+\boldsymbol{u}\cdot\nabla)P
&=-\gamma P\operatorname{div}\boldsymbol{u},\\
(\partial_t+\boldsymbol{u}\cdot\nabla)\partial_i u_j
&=\partial_i\dot u_j-\partial_i u_k\,\partial_k u_j,
\end{aligned}
\]
we obtain
\begin{align}
&\frac12\frac{d}{dt}\|\sqrt{\rho}\,\dot{\boldsymbol{u}}\|_2^2
 +\mu\|\nabla\dot{\boldsymbol{u}}\|_2^2
 +\int(\mu+\lambda)|\operatorname{div}\dot{\boldsymbol{u}}|^2\,dx
 \notag\\
&\quad=\mu\int \partial_i\dot u_j
 \bigl(\partial_i u_k\,\partial_k u_j
       -\partial_i u_j\,\operatorname{div}\boldsymbol{u}\bigr)\,dx
 +\mu\int \partial_k\dot u_j\,\partial_i u_k\,\partial_i u_j\,dx
 \notag\\
&\qquad+\int(\mu+\lambda)\operatorname{div}\dot{\boldsymbol{u}}\,
                    \partial_i u_j\,\partial_j u_i\,dx-\int(\mu+\lambda-\beta\lambda)
       \operatorname{div}\dot{\boldsymbol{u}}\,
       (\operatorname{div}\boldsymbol{u})^2\,dx
 \notag\\
&\qquad+\int(\mu+\lambda)\partial_k\dot u_j\,\partial_j u_k\,
                         \operatorname{div}\boldsymbol{u}\,dx
+(1-\gamma)\int P\,\operatorname{div}\boldsymbol{u}\,
                          \operatorname{div}\dot{\boldsymbol{u}}\,dx
 -\int P\,\partial_k\dot u_j\,\partial_j u_k\,dx
 \notag\\
&\qquad+\int \partial_i\dot u_j\,(\partial_t+\boldsymbol{u}\cdot\nabla)
 \left(\partial_i\boldsymbol{d}\cdot\partial_j\boldsymbol{d}
       -\tfrac12|\nabla\boldsymbol{d}|^2\delta_{ij}\right)\,dx
 \notag\\
&\qquad+\int
 \bigl(\partial_i\dot u_j\,\operatorname{div}\boldsymbol{u}
       -\partial_k\dot u_j\,\partial_i u_k\bigr)
 \left(\partial_i\boldsymbol{d}\cdot\partial_j\boldsymbol{d}
       -\tfrac12|\nabla\boldsymbol{d}|^2\delta_{ij}\right)\,dx .
\label{oo12}
\end{align}

By the density upper bound, H\"older's and Young's inequalities, the sum of the viscosity and pressure
terms on the right-hand side of \eqref{oo12} is bounded above by
\[
\begin{aligned}
&C\|\nabla\dot{\boldsymbol{u}}\|_2
 \bigl(\|\nabla\boldsymbol{u}\|_4^2
       +\|P\|_\infty\|\nabla\boldsymbol{u}\|_2\bigr)\le \varepsilon\|\nabla\dot{\boldsymbol{u}}\|_2^2
 +C_\varepsilon\bigl(\|\nabla\boldsymbol{u}\|_4^4
                     +\|\nabla\boldsymbol{u}\|_2^2\bigr).
\end{aligned}
\]
For the last two integrals in \eqref{oo12}, substituting the director
equation and using $\boldsymbol{d}\cdot\partial_i\boldsymbol{d}=0$
cancels the terms containing
$\partial_i(|\nabla\boldsymbol{d}|^2)\boldsymbol{d}$.
The remaining integrands are bounded in absolute value by
\[
C|\nabla\dot{\boldsymbol{u}}|
\left(
 |\nabla\boldsymbol{d}|\,|\nabla^3\boldsymbol{d}|
 +|\nabla\boldsymbol{u}|\,|\nabla\boldsymbol{d}|^2
 +|\nabla\boldsymbol{d}|^4
\right).
\]
Thus the sum of these integrals is bounded above by
\[
\begin{aligned}
&C\|\nabla\dot{\boldsymbol{u}}\|_2
 \left(
 \|\nabla\boldsymbol{d}\|_\infty\|\nabla^3\boldsymbol{d}\|_2
 +\|\nabla\boldsymbol{d}\|_\infty^2\|\nabla\boldsymbol{u}\|_2
 +\|\nabla\boldsymbol{d}\|_8^4
 \right)\\
&\qquad\le \varepsilon\|\nabla\dot{\boldsymbol{u}}\|_2^2
 +C_\varepsilon\bigl(1+\|\nabla^3\boldsymbol{d}\|_2^2\bigr).
\end{aligned}
\]
Taking $2\varepsilon\le\mu/2$ and using \eqref{oo11}, we obtain
\begin{equation}\label{oo25}
\begin{aligned}
\frac{d}{dt}\|\sqrt{\rho}\,\dot{\boldsymbol{u}}\|_2^2
+c\|\nabla\dot{\boldsymbol{u}}\|_2^2
&\le C\bigl(1+\|\sqrt{\rho}\,\dot{\boldsymbol{u}}\|_2^2
             +\|\nabla^3\boldsymbol{d}\|_2^2\bigr).
\end{aligned}
\end{equation}
By Lemma~\ref{lem:4.4}, there exists a sequence $\tau_n\rightarrow0$
such that
\[
\tau_n\left(
 \|\sqrt{\rho}\,\dot{\boldsymbol{u}}(\tau_n)\|_2^2
 +\|\nabla\boldsymbol{d}_t(\tau_n)\|_2^2
\right)\longrightarrow0.
\]
Indeed, the sum of the two squared norms is integrable on $(0,T)$.
Multiplying \eqref{oo25} by $t$, integrating from $\tau_n$ to $t$, and
letting $n\to\infty$, we find
\begin{equation}\label{oo28}
\sup_{0<t\le T}t\|\sqrt{\rho}\,\dot{\boldsymbol{u}}\|_2^2
+\int_0^T t\|\nabla\dot{\boldsymbol{u}}\|_2^2\,dt\le C.
\end{equation}

The director equation gives
\[
\|\boldsymbol{d}_t\|_2
\le \|\Delta\boldsymbol{d}\|_2
+\|\boldsymbol{u}\|_\infty\|\nabla\boldsymbol{d}\|_2
+\|\nabla\boldsymbol{d}\|_4^2
\le C.
\]
Since $\dot{\boldsymbol{u}}=(u_t+uu_r)x/r$ is radial,
Lemma~\ref{lem:2.3} and
$\boldsymbol{u}_t=\dot{\boldsymbol{u}}-\boldsymbol{u}\cdot\nabla\boldsymbol{u}$
give
\[
\begin{aligned}
\|\boldsymbol{u}_t\cdot\nabla\boldsymbol{d}\|_2
&\le \|\dot{\boldsymbol{u}}\|_\infty\|\nabla\boldsymbol{d}\|_2
 +\|\boldsymbol{u}\|_\infty\|\nabla\boldsymbol{u}\|_2
  \|\nabla\boldsymbol{d}\|_\infty\\
&\le C\bigl(1+\|\nabla\dot{\boldsymbol{u}}\|_2\bigr).
\end{aligned}
\]
Differentiating the director equation in time and testing with
$-\Delta\boldsymbol{d}_t$, we obtain
\begin{align}
\frac12\frac{d}{dt}\|\nabla\boldsymbol{d}_t\|_2^2
+\|\Delta\boldsymbol{d}_t\|_2^2&=\int(\boldsymbol{u}_t\cdot\nabla\boldsymbol{d}
          +\boldsymbol{u}\cdot\nabla\boldsymbol{d}_t)
          \cdot\Delta\boldsymbol{d}_t\,dx
 \notag\\
&-\int\left[
 2(\nabla\boldsymbol{d}:\nabla\boldsymbol{d}_t)\boldsymbol{d}
 +|\nabla\boldsymbol{d}|^2\boldsymbol{d}_t
 \right]\cdot\Delta\boldsymbol{d}_t\,dx
 \notag\\
&\quad\le C\bigl(1+\|\nabla\dot{\boldsymbol{u}}\|_2
                    +\|\nabla\boldsymbol{d}_t\|_2\bigr)
       \|\Delta\boldsymbol{d}_t\|_2
 \notag\\
&\quad\le \tfrac12\|\Delta\boldsymbol{d}_t\|_2^2
 +C\bigl(1+\|\nabla\dot{\boldsymbol{u}}\|_2^2
           +\|\nabla\boldsymbol{d}_t\|_2^2\bigr).
\label{oo32}
\end{align}
Multiplying \eqref{oo32} by $t$ and integrating from $\tau_n$ to $t$,
we use Lemma~\ref{lem:4.4} and \eqref{oo28} to bound the right-hand side.
Letting $n\to\infty$ and using
$\|\nabla^2\boldsymbol{d}_t\|_2=\|\Delta\boldsymbol{d}_t\|_2$, we conclude
that
\begin{equation}\label{oo36}
\sup_{0<t\le T}t\|\nabla\boldsymbol{d}_t\|_2^2
+\int_0^T t\|\nabla^2\boldsymbol{d}_t\|_2^2\,dt\le C.
\end{equation}
Combining \eqref{oo28} and \eqref{oo36} gives \eqref{oo1}.

Finally, taking the gradient of the director equation and applying the
elliptic estimate, we have
\begin{equation}\label{oo38}
\begin{aligned}
\|\nabla^3\boldsymbol{d}\|_2
&\le C\bigl(
 \|\nabla\boldsymbol{d}_t\|_2
 +\|\nabla\boldsymbol{u}\|_2\|\nabla\boldsymbol{d}\|_\infty\bigr)\\
&\quad+C\bigl(\|\boldsymbol{u}\|_\infty+\|\nabla\boldsymbol{d}\|_\infty\bigr)
       \|\nabla^2\boldsymbol{d}\|_2
 +C\|\nabla\boldsymbol{d}\|_\infty\|\nabla\boldsymbol{d}\|_4^2\\
&\le C\bigl(1+\|\nabla\boldsymbol{d}_t\|_2\bigr).
\end{aligned}
\end{equation}
Squaring \eqref{oo38}, multiplying by $t$, and using \eqref{oo36} yield
\eqref{oo2}.
\end{proof}

\begin{lemma}\label{lem:4.6}
Let $q>2$, and let $(\rho,\boldsymbol{u},\boldsymbol{d})$ be the radially
symmetric strong solution considered in Lemma~\ref{lem:4.5}. Then there
exists a constant $C$, depending only on $\mu$, $\beta$, $\gamma$, $q$,
$T$, and the initial data, such that
\begin{equation}\label{pp1}
  \begin{aligned}
    &\quad \sup_{0<t\le T}\left(\|\rho(t)\|_{H^1\cap W^{1,q}}+t\|\nabla^2\boldsymbol{u}(t)\|_2^2\right)\\
    &+\int_0^T\left(\|\nabla^2\boldsymbol{u}\|_q^{(q+1)/q}+t\|\nabla^2\boldsymbol{u}\|_q^2+\|\nabla^2\boldsymbol{u}\|_2^2\right)\,dt\\
    &+\int_0^T\left(\|\nabla^3\boldsymbol{d}\|_q^{(q+1)/q}+t\|\nabla^3\boldsymbol{d}\|_q^2\right)\,dt\le C.
  \end{aligned}
\end{equation}
\end{lemma}

\begin{proof}
All spatial integrals and norms are taken over $\mathbb{R}^2$.
By Lemma~\ref{lem:4.3}, $2\mu\le 2\mu+\lambda(\rho)\le C$, and both
$P'(\rho)$ and $\lambda'(\rho)$ are bounded. Lemma~\ref{lem:4.4}
and the radial estimate in Lemma~\ref{lem:2.3} give
\[
\|F\|_2+\|\boldsymbol{u}\|_\infty
+\|\nabla\boldsymbol{d}\|_\infty\le C.
\]
The momentum equation yields, for $s\in\{2,q\}$,
\begin{equation}\label{pp8}
\|\nabla F\|_s
\le C\|\rho\dot{\boldsymbol{u}}\|_s
 +C\bigl\||\nabla\boldsymbol{d}|\,|\nabla^2\boldsymbol{d}|\bigr\|_s.
\end{equation}
In particular, by the density upper bound and Lemma~\ref{lem:4.4},
\[
\|\nabla F\|_2
\le C\bigl(1+\|\sqrt{\rho}\,\dot{\boldsymbol{u}}\|_2\bigr).
\]

Since $\dot{\boldsymbol{u}}$ is radial, interpolation, \eqref{cc1},
mass conservation, and the density upper bound imply, for $k>\max\{2,q-1\}$,
\begin{equation}\label{pp10}
\begin{aligned}
\|\rho\dot{\boldsymbol{u}}\|_q
&\le
\|\rho\dot{\boldsymbol{u}}\|_2^{\frac{2(k-1)}{kq-2}}
\|\rho\dot{\boldsymbol{u}}\|_{kq}^{\frac{k(q-2)}{kq-2}}\\
&\le C
\|\sqrt{\rho}\,\dot{\boldsymbol{u}}\|_2^{\frac{2(k-1)}{kq-2}}
\|\nabla\dot{\boldsymbol{u}}\|_2^{\frac{k(q-2)}{kq-2}}.
\end{aligned}
\end{equation}
For the unweighted time integral of \eqref{pp10}, use
$\sqrt t\,\|\nabla\dot{\boldsymbol{u}}\|_2$ and H\"older exponents
\[
\frac{q(kq-2)}{(k-1)(q+1)},\qquad
\frac{2q(kq-2)}{k(q-2)(q+1)},\qquad
\frac{2q}{q-1}.
\]
The remaining time factor is integrable because
\[
\frac{k(q-2)(q+1)}{(kq-2)(q-1)}<1.
\]
For the weighted square integral, place $\sqrt{t}$ in both factors
before squaring and apply H\"older's inequality with exponents
$(kq-2)/(2(k-1))$ and $(kq-2)/(k(q-2))$.
Thus Lemmas~\ref{lem:4.4} and~\ref{lem:4.5} give
\begin{equation}\label{pp11}
\int_0^T
\left(\|\rho\dot{\boldsymbol{u}}\|_q^{(q+1)/q}
      +t\|\rho\dot{\boldsymbol{u}}\|_q^2\right)\,dt\le C.
\end{equation}
Moreover, the two-dimensional Gagliardo--Nirenberg inequality yields
\begin{equation}\label{pp13}
\begin{aligned}
\|\nabla^2\boldsymbol{d}\|_q
+\bigl\||\nabla\boldsymbol{d}|\,|\nabla^2\boldsymbol{d}|\bigr\|_q
&\le C\|\nabla^2\boldsymbol{d}\|_2^{2/q}
       \|\nabla^3\boldsymbol{d}\|_2^{1-2/q}\\
&\le C\|\nabla^3\boldsymbol{d}\|_2^{1-2/q}.
\end{aligned}
\end{equation}
Since $\nabla^3\boldsymbol{d}\in L^2(0,T;L^2)$, it follows from
\eqref{pp8}, \eqref{pp11}, and \eqref{pp13} that
\begin{equation}\label{pp14}
\begin{aligned}
\int_0^T\Bigl(
 &\|\nabla F\|_q^{(q+1)/q}
 +\bigl\||\nabla\boldsymbol{d}|\,|\nabla^2\boldsymbol{d}|\bigr\|_q^{(q+1)/q}\\
 &+t\|\nabla F\|_q^2
 +t\bigl\||\nabla\boldsymbol{d}|\,|\nabla^2\boldsymbol{d}|\bigr\|_q^2
 \Bigr)\,dt\le C.
\end{aligned}
\end{equation}

For $\boldsymbol{u}=u(r,t)x/r$, the identity
$(ru)_r=r\operatorname{div}\boldsymbol{u}$ and boundedness of $u$
near $r=0$ give
\[
\frac{u(r,t)}{r}
=\frac{1}{r^2}\int_0^r \sigma\,\operatorname{div}
 \boldsymbol{u}(\sigma,t)\,d\sigma,
\qquad
u_r=\operatorname{div}\boldsymbol{u}-\frac{u}{r}.
\]
Consequently,
$\|\nabla\boldsymbol{u}\|_\infty
\le C\|\operatorname{div}\boldsymbol{u}\|_\infty$.
By the two-dimensional Gagliardo--Nirenberg inequality,
\begin{equation}\label{pp15}
\|F\|_\infty
\le C\|F\|_2^{(q-2)/(2q-2)}\|\nabla F\|_q^{q/(2q-2)}
\le C\|\nabla F\|_q^{q/(2q-2)}.
\end{equation}
Combining \eqref{nn11} with \eqref{pp15} gives
\[
\|\nabla\boldsymbol{u}\|_\infty
\le C\bigl(1+\|F\|_\infty\bigr)
\le C\left(1+\|\nabla F\|_q^{q/(2q-2)}\right).
\]
Since $q/(2q-2)<(q+1)/q$, \eqref{pp14} implies
\begin{equation}\label{pp30}
\int_0^T\|\nabla\boldsymbol{u}\|_\infty\,dt\le C.
\end{equation}

Differentiating the continuity equation, using
$(\partial_t+\boldsymbol{u}\cdot\nabla)\lambda
=-\beta\lambda\operatorname{div}\boldsymbol{u}$,
and substituting \eqref{nn50}, we obtain
\begin{equation}\label{pp4}
\begin{aligned}
&(\partial_t+\boldsymbol{u}\cdot\nabla)
 \bigl[(2\mu+\lambda)\nabla\rho\bigr]
+(\nabla\boldsymbol{u})^{\mathsf T}
\bigl[(2\mu+\lambda)\nabla\rho\bigr]\\
 &+(\operatorname{div}\boldsymbol{u})(2\mu+\lambda)\nabla\rho+\rho\nabla\left(F+P+\tfrac12|\nabla\boldsymbol{d}|^2\right)=0.
\end{aligned}
\end{equation}
For $s\in\{2,q\}$, multiply \eqref{pp4} by
$\bigl|(2\mu+\lambda)\nabla\rho\bigr|^{s-2}
 (2\mu+\lambda)\nabla\rho$ and integrate over $\mathbb{R}^2$.
The density upper bound and $\|\nabla P\|_s\le C\|\nabla\rho\|_s$
give
\begin{equation}\label{pp9}
\begin{aligned}
\frac{d}{dt}\|(2\mu+\lambda)\nabla\rho\|_s
&\le C\bigl(1+\|\nabla\boldsymbol{u}\|_\infty\bigr)
          \|(2\mu+\lambda)\nabla\rho\|_s\\
&\quad+C\|\nabla F\|_s
 +C\bigl\||\nabla\boldsymbol{d}|\,|\nabla^2\boldsymbol{d}|\bigr\|_s.
\end{aligned}
\end{equation}
The coefficient and the two forcing terms are integrable in time for
both values of $s$. Using the initial density trace from
Proposition~\ref{prop:2} and Gronwall's inequality, we obtain
\begin{equation}\label{pp25}
\sup_{0\le t\le T}\bigl(\|\nabla\rho\|_2+\|\nabla\rho\|_q\bigr)\le C.
\end{equation}
Mass conservation and the density upper bound also control
$\|\rho\|_2$ and $\|\rho\|_q$. Hence
\begin{equation}\label{pp42}
\sup_{0\le t\le T}\|\rho\|_{H^1\cap W^{1,q}}\le C.
\end{equation}

Since $\operatorname{curl}\boldsymbol{u}=0$, the elliptic estimate
and \eqref{nn11} give
\begin{align}
\|\nabla^2\boldsymbol{u}\|_q
&\le C\|\nabla\operatorname{div}\boldsymbol{u}\|_q
 \notag\\
&\le C\|\nabla F\|_q
 +C\bigl\||\nabla\boldsymbol{d}|\,|\nabla^2\boldsymbol{d}|\bigr\|_q
 \notag\\
&\quad+C\bigl(1+\|F\|_\infty\bigr)\|\nabla\rho\|_q
 \notag\\
&\le C\left(1+\|\nabla F\|_q
 +\bigl\||\nabla\boldsymbol{d}|\,|\nabla^2\boldsymbol{d}|\bigr\|_q\right).
\label{pp26}
\end{align}
In the last step we used \eqref{pp15}, \eqref{pp25}, and
$q/(2q-2)<1$. Therefore, \eqref{pp14} gives
\begin{equation}\label{pp27}
\int_0^T\left(
\|\nabla^2\boldsymbol{u}\|_q^{(q+1)/q}
+t\|\nabla^2\boldsymbol{u}\|_q^2\right)\,dt\le C.
\end{equation}
For the $L^2$ estimate, the term $F\nabla\rho$ is controlled by
H\"older's inequality with exponents $2q/(q-2)$ and $q$. Thus
\begin{align}
\|\nabla^2\boldsymbol{u}\|_2
&\le C\left(
\|\nabla F\|_2+\|\nabla\rho\|_2
+\|F\|_{2q/(q-2)}\|\nabla\rho\|_q\right)
 \notag\\
&\quad+C\bigl\||\nabla\boldsymbol{d}|\,|\nabla^2\boldsymbol{d}|\bigr\|_2
 \notag\\
&\le C\bigl(1+\|\sqrt{\rho}\,\dot{\boldsymbol{u}}\|_2\bigr),
\label{pp31}
\end{align}
where we used $H^1(\mathbb{R}^2)\hookrightarrow
L^{2q/(q-2)}(\mathbb{R}^2)$ for $F$.
Lemmas~\ref{lem:4.4} and~\ref{lem:4.5} now give
\begin{equation}\label{pp34}
\int_0^T\|\nabla^2\boldsymbol{u}\|_2^2\,dt
+\sup_{0<t\le T}t\|\nabla^2\boldsymbol{u}\|_2^2\le C.
\end{equation}

For the director field, interpolation yields
\begin{equation}\label{pp39}
\|\nabla\boldsymbol{d}_t\|_q
\le C\|\nabla\boldsymbol{d}_t\|_2^{2/q}
       \|\nabla^2\boldsymbol{d}_t\|_2^{1-2/q}.
\end{equation}
After raising \eqref{pp39} to the power $(q+1)/q$, apply H\"older's
inequality in time to the powers of $\|\nabla\boldsymbol{d}_t\|_2$,
$\sqrt{t}\,\|\nabla^2\boldsymbol{d}_t\|_2$, and $t$, with exponents
\[
\frac{q^2}{q+1},\qquad
\frac{2q^2}{(q-2)(q+1)},\qquad
\frac{2q}{q-1}.
\]
The power of $t^{-1}$ in the last integral is $1-2/[q(q-1)]<1$.
For the weighted square integral, use H\"older's inequality with
exponents $q/2$ and $q/(q-2)$ after placing $\sqrt{t}$ in both factors.
By Lemmas~\ref{lem:4.4} and~\ref{lem:4.5},
\begin{equation}\label{pp40}
\int_0^T\left(
\|\nabla\boldsymbol{d}_t\|_q^{(q+1)/q}
+t\|\nabla\boldsymbol{d}_t\|_q^2\right)\,dt\le C.
\end{equation}

Finally, taking the gradient of the director equation and applying
the elliptic estimate, we find
\begin{align}
\|\nabla^3\boldsymbol{d}\|_q
&\le C\left(
\|\nabla\boldsymbol{d}_t\|_q
+\|\nabla\boldsymbol{u}\|_{2q}\|\nabla\boldsymbol{d}\|_{2q}
\right)
 \notag\\
&\quad+C\bigl(\|\boldsymbol{u}\|_\infty+\|\nabla\boldsymbol{d}\|_\infty\bigr)
          \|\nabla^2\boldsymbol{d}\|_q
 +C\|\nabla\boldsymbol{d}\|_{3q}^3
 \notag\\
&\le C\left(
1+\|\nabla\boldsymbol{d}_t\|_q
+\|\nabla^2\boldsymbol{u}\|_q^{1/2}
+\|\nabla^3\boldsymbol{d}\|_2^{1-2/q}
\right).
\label{pp36}
\end{align}
Here we used \eqref{pp13}, the interpolation inequality
\[
\|\nabla\boldsymbol{u}\|_{2q}
\le C\|\nabla\boldsymbol{u}\|_2^{1/2}
      \|\nabla^2\boldsymbol{u}\|_q^{1/2},
\]
and the uniform $L^2$ and $L^\infty$ bounds for $\nabla\boldsymbol{d}$.
Integrating \eqref{pp36} with the bounds from \eqref{pp27}, \eqref{pp40},
and Lemma~\ref{lem:4.4} gives
\begin{equation}\label{pp41}
\int_0^T\left(
\|\nabla^3\boldsymbol{d}\|_q^{(q+1)/q}
+t\|\nabla^3\boldsymbol{d}\|_q^2\right)\,dt\le C.
\end{equation}
Combining \eqref{pp42}, \eqref{pp27}, \eqref{pp34}, and \eqref{pp41}
proves \eqref{pp1}.
\end{proof}

\begin{proof}[Proof of Theorem~\ref{thm:1.1}]
By Proposition~\ref{prop:2}, there is a local strong solution. Its
continuations, ordered by extension on right-open intervals, admit
chain unions. By Zorn's lemma, let $(\rho,\boldsymbol{u},\boldsymbol{d})$
on $[0,T_*)$ be a maximal continuation.

Suppose that $T_*<\infty$. Applying
Lemmas~\ref{lem:4.1}--\ref{lem:4.6} on $[0,T]$ for $T<T_*$,
we may use $T_*$ as a fixed upper bound in the constants.
In particular, \eqref{pp30} gives
\[
\int_0^{T_*}\|\nabla\boldsymbol{u}\|_\infty\,dt\le C,
\]
and, for each $0<\tau<T_*$,
\[
\sup_{\tau\le t<T_*}
\left(
 \|\rho\|_{L^1\cap H^1\cap W^{1,q}}
 +\|\nabla\boldsymbol{u}\|_{H^1}
 +\|\nabla\boldsymbol{d}\|_{H^2}
 +\|\sqrt{\rho}\,\dot{\boldsymbol{u}}\|_2
\right)
\le C(\tau,T_*).
\]
Since $\boldsymbol{u}_t=\dot{\boldsymbol{u}}-
\boldsymbol{u}\cdot\nabla\boldsymbol{u}$,
\[
\|\nabla\boldsymbol{u}_t\|_2
\le \|\nabla\dot{\boldsymbol{u}}\|_2
 +C\|\nabla\boldsymbol{u}\|_4^2
 +\|\boldsymbol{u}\|_\infty\|\nabla^2\boldsymbol{u}\|_2.
\]
The last two terms belong to $L^2(0,T_*)$ by
Lemmas~\ref{lem:4.4}, \ref{lem:4.6}, the radial estimate, and
\[
\|\nabla\boldsymbol{u}\|_4^4
\le C\|\nabla\boldsymbol{u}\|_2^2\|\nabla^2\boldsymbol{u}\|_2^2.
\]
The director equation also gives
\[
\|\boldsymbol{d}_t\|_2
\le \|\Delta\boldsymbol{d}\|_2
 +\|\boldsymbol{u}\|_\infty\|\nabla\boldsymbol{d}\|_2
 +\|\nabla\boldsymbol{d}\|_4^2
\le C.
\]
Together with Lemma~\ref{lem:4.5}, these bounds imply
\[
\nabla\boldsymbol{u}_t\in L^2(\tau,T_*;L^2),
\qquad
\boldsymbol{d}_t\in L^2(\tau,T_*;H^2).
\]

The source term $-\rho\operatorname{div}\boldsymbol{u}$ in the
continuity equation belongs to $L^1(\tau,T_*;L^1\cap L^2\cap L^q)$.
The source in the differentiated continuity equation satisfies
\[
-(\nabla\boldsymbol{u})^{\mathsf T}\nabla\rho
-(\operatorname{div}\boldsymbol{u})\nabla\rho
-\rho\nabla\operatorname{div}\boldsymbol{u}
\in L^1(\tau,T_*;L^2\cap L^q)
\]
by Lemma~\ref{lem:4.6}. Since $\boldsymbol{u}\in L^1(\tau,T_*;W^{1,\infty})$, the flow and
its inverse converge uniformly with uniform bi-Lipschitz bounds.
The integrable sources give strong limits along the flow, preserved
under inverse composition by density of smooth functions. Hence
\[
\rho(t)\longrightarrow\rho_*
\qquad\text{strongly in }L^1\cap H^1\cap W^{1,q}
\quad\text{as }t\uparrow T_*.
\]

The time-derivative bounds yield
\[
\nabla\boldsymbol{u}(t)\longrightarrow\nabla\boldsymbol{u}_*
 \quad\text{in }L^2,
\qquad
\nabla\boldsymbol{d}(t)\longrightarrow\nabla\boldsymbol{d}_*
 \quad\text{in }H^1.
\]
Applying Lemma~\ref{lem:2.3} to differences of radial velocity fields
gives $\boldsymbol{u}(t)\to\boldsymbol{u}_*$ in $L^\infty$.
For $\tau\le s<t<T_*$,
\[
\|\boldsymbol{d}(t)-\boldsymbol{d}(s)\|_{H^2}
\le \int_s^t\|\boldsymbol{d}_t(\sigma)\|_{H^2}\,d\sigma.
\]
Thus $\boldsymbol{d}(t)\to\boldsymbol{d}_*$ uniformly, by the embedding
$H^2(\mathbb{R}^2)\hookrightarrow L^\infty(\mathbb{R}^2)$ applied
to the differences. The limiting data are radial, satisfy
$\rho_*\ge0$ and $|\boldsymbol{d}_*|=1$, and retain the far-field
conditions. The density and velocity convergences give
\[
\rho(t)\boldsymbol{u}(t)\longrightarrow\rho_*\boldsymbol{u}_*
\quad\text{in }L^2.
\]
They also give
$\sqrt{\rho(t)}\,\boldsymbol{u}(t)
\to\sqrt{\rho_*}\,\boldsymbol{u}_*$ in $L^2$, since
$\|\sqrt{\rho(t)}-\sqrt{\rho_*}\|_2^2\le\|\rho(t)-\rho_*\|_1$.
Weak compactness of the higher spatial derivatives gives
\[
\nabla^2\boldsymbol{u}_*\in L^2,
\qquad
\nabla\boldsymbol{d}_*\in H^2.
\]

Choose a sequence $t_n\uparrow T_*$ at which the momentum equation
holds. Along a subsequence,
\[
\sqrt{\rho(t_n)}\,\dot{\boldsymbol{u}}(t_n)
\rightharpoonup \boldsymbol{g}_*
\qquad\text{in }L^2.
\]
Strong $W^{1,q}$ convergence gives uniform convergence of
$\sqrt{\rho(t_n)}$ and $\lambda(\rho(t_n))$. Hence
$\rho(t_n)\dot{\boldsymbol{u}}(t_n)
\rightharpoonup\sqrt{\rho_*}\,\boldsymbol{g}_*$ in $L^2$.
Moreover, $\nabla\boldsymbol{d}(t_n)\to\nabla\boldsymbol{d}_*$ in
$L^4$, so the director stress converges strongly in $L^2$.
Passing to the limit in the momentum equation in distributions gives
\[
\begin{aligned}
&\mu\Delta\boldsymbol{u}_*
 +\nabla\bigl((\mu+\lambda(\rho_*))
               \operatorname{div}\boldsymbol{u}_*\bigr)
 -\nabla P(\rho_*)\\
&\quad-\operatorname{div}\left(
 \nabla\boldsymbol{d}_*\odot\nabla\boldsymbol{d}_*
 -\tfrac12|\nabla\boldsymbol{d}_*|^2 I_2
\right)
=\sqrt{\rho_*}\,\boldsymbol{g}_* .
\end{aligned}
\]
This identity holds in $L^2$. In particular, the product in the
variable-viscosity term satisfies
\[
\bigl\|\lambda'(\rho_*)\nabla\rho_*
        \operatorname{div}\boldsymbol{u}_*\bigr\|_2
\le C\|\nabla\rho_*\|_q
       \|\operatorname{div}\boldsymbol{u}_*\|_{2q/(q-2)}
<\infty,
\]
where $\operatorname{div}\boldsymbol{u}_*\in H^1(\mathbb{R}^2)$.
The director stress has divergence in $L^2$ by
$\nabla\boldsymbol{d}_*\in H^2$. Thus \eqref{pr2_1} holds.

By the compatible-data part of Proposition~\ref{prop:2}, a strong
solution exists on $[T_*,T_*+\delta]$ for some $\delta>0$. The matching
traces and unweighted estimates \eqref{pr2_2} ensure that the joined
solution satisfies the equations and \eqref{th1_2}, with the original
time weight. This contradicts maximality; hence $T_*=\infty$.

On each finite time interval, Lemma~\ref{lem:4.3} gives
\eqref{th1_3}, and Lemmas~\ref{lem:4.4}--\ref{lem:4.6} give the
higher-order spatial estimates in \eqref{th1_2}. The basic energy
inequality \eqref{s4_7} bounds $\sqrt{\rho}\,\boldsymbol{u}$ in
$L^\infty(0,T;L^2)$, and Lemma~\ref{lem:2.3} gives the uniform
bound for $\boldsymbol{u}$ from that for $\nabla\boldsymbol{u}$.
The lower-order $L^q$ estimates follow from
\[
\begin{aligned}
\|\nabla\boldsymbol{u}\|_q
&\le C\|\nabla\boldsymbol{u}\|_2^{2/q}
       \|\nabla^2\boldsymbol{u}\|_2^{1-2/q},\\
\|\nabla^2\boldsymbol{d}\|_q
&\le C\|\nabla^2\boldsymbol{d}\|_2^{2/q}
       \|\nabla^3\boldsymbol{d}\|_2^{1-2/q}.
\end{aligned}
\]
Both right-hand sides belong to $L^2(0,T)$, and
$\nabla\boldsymbol{d}\in L^\infty(0,T;L^q)$ follows from its
uniform $H^1$ bound. Since $(q+1)/q<2$, these bounds also give
the corresponding unweighted $L^{(q+1)/q}(0,T)$ norms.
The material-derivative estimates and the bounds for
$\boldsymbol{u}\cdot\nabla\boldsymbol{u}$ give
$\sqrt{\rho}\,\boldsymbol{u}_t\in L^2(0,T;L^2)$ and
$\sqrt{t}\,\nabla\boldsymbol{u}_t\in L^2(0,T;L^2)$.
Combining \eqref{nn1} and \eqref{oo1} gives
$\sqrt{t}\,\nabla\boldsymbol{d}_t
\in L^\infty(0,T;L^2)\cap L^2(0,T;H^1)$.
The transport formulas give the strong continuity of the density,
with its initial trace supplied by Proposition~\ref{prop:2}.
Uniqueness in this class is proved in
Proposition~\ref{prop:uniqueness} below.
\end{proof}

\section{Uniqueness}\label{sec:uniqueness}

\begin{proposition}[Uniqueness in the radial strong solution class]
\label{prop:uniqueness}
Let $\beta\ge1$, $\gamma>1$, $q>2$, and $T<\infty$.
Let $(\rho_i,\boldsymbol{u}_i,\boldsymbol{d}_i)$, $i=1,2$,
be two radially symmetric strong solutions of \eqref{s1_1}
satisfying \eqref{th1_2}, with the same initial density, momentum,
and director in the trace sense of Proposition~\ref{prop:2}.
Then
\[
(\rho_1,\boldsymbol{u}_1,\boldsymbol{d}_1)
=(\rho_2,\boldsymbol{u}_2,\boldsymbol{d}_2)
\quad\text{a.e. on }\mathbb{R}^2\times(0,T).
\]
No positive lower density bound, initial momentum compatibility
condition, or additional spatial moment assumption is required.
\end{proposition}

\begin{proof}
All spatial norms and integrals are taken over $\mathbb{R}^2$.
Write $\dot{\boldsymbol{u}}_i=\boldsymbol{u}_{i,t}
+\boldsymbol{u}_i\cdot\nabla\boldsymbol{u}_i$ and
$\boldsymbol{u}_i=u_i(r,t)x/r$. Constants depend on $T$, the parameters,
and solution norms, but not on a density lower bound.

First, \eqref{th1_2}, Sobolev embedding, and Lemma~\ref{lem:2.3}
give, for $i=1,2$,
\begin{equation}\label{uniq:bounds}
\begin{aligned}
&\mathop{\rm ess\,sup}_{0<t<T}
 \bigl(\|\rho_i\|_\infty+\|\nabla\rho_i\|_2
 +\|\boldsymbol{u}_i\|_\infty+\|\nabla\boldsymbol{u}_i\|_2
 +\|\nabla\boldsymbol{d}_i\|_{H^1}
 +\|\nabla\boldsymbol{d}_i\|_\infty\bigr)\le C,\\
&\int_0^T\left[
 \|\nabla\boldsymbol{u}_i\|_\infty
 +t\bigl(\|\nabla\boldsymbol{u}_i\|_\infty^2
         +\|\nabla\dot{\boldsymbol{u}}_i\|_2^2\bigr)
 \right]dt\le C.
\end{aligned}
\end{equation}
For the director bound, apply Lemma~\ref{lem:2.3} to each radial
vector field $\nabla d_i^\ell$, $\ell=1,2,3$.
The bound for the material derivative follows directly from
\[
\|\nabla\dot{\boldsymbol{u}}_i\|_2
\le \|\nabla\boldsymbol{u}_{i,t}\|_2
+C\|\boldsymbol{u}_i\|_\infty\|\nabla^2\boldsymbol{u}_i\|_2
+C\|\nabla\boldsymbol{u}_i\|_\infty
       \|\nabla\boldsymbol{u}_i\|_2.
\]
Since $\beta\ge1$ and $\gamma>1$, the density upper bounds imply
\begin{equation}\label{uniq:powers}
|\rho_1^\beta-\rho_2^\beta|
+|\rho_1^\gamma-\rho_2^\gamma|
\le C|\rho_1-\rho_2|.
\end{equation}

Subtracting the continuity equations gives
\begin{equation}\label{uniq:continuity}
\partial_t(\rho_1-\rho_2)
+\operatorname{div}\bigl(\boldsymbol{u}_2(\rho_1-\rho_2)\bigr)
=-\operatorname{div}\bigl(\rho_1
                  (\boldsymbol{u}_1-\boldsymbol{u}_2)\bigr).
\end{equation}
Testing by $\rho_1-\rho_2$, regularizing its norm at zero,
and using Lemma~\ref{lem:2.3}, we obtain
\begin{align*}
\frac{d}{dt}\|\rho_1-\rho_2\|_2
&\le C\|\nabla\boldsymbol{u}_2\|_\infty\|\rho_1-\rho_2\|_2\\
&\quad+C\|\nabla\rho_1\|_2
             \|\boldsymbol{u}_1-\boldsymbol{u}_2\|_\infty
 +C\|\rho_1\|_\infty
             \|\nabla(\boldsymbol{u}_1-\boldsymbol{u}_2)\|_2\\
&\le C\|\nabla\boldsymbol{u}_2\|_\infty\|\rho_1-\rho_2\|_2
 +C\|\nabla(\boldsymbol{u}_1-\boldsymbol{u}_2)\|_2.
\end{align*}
The common initial density and Gronwall's inequality yield
\begin{equation}\label{uniq:density}
\|\rho_1(t)-\rho_2(t)\|_2^2
\le Ct\int_0^t
 \|\nabla(\boldsymbol{u}_1-\boldsymbol{u}_2)(s)\|_2^2\,ds.
\end{equation}

An additional estimate is needed for the acceleration term on the
whole plane. Integrating \eqref{uniq:continuity} radially gives
\begin{equation}\label{uniq:primitive-equation}
\begin{aligned}
&\left(\partial_t+u_2\partial_r+\frac{u_2}{r}\right)
 \left[\frac1r\int_0^r s(\rho_1-\rho_2)(s,t)\,ds\right]
 =-\rho_1(u_1-u_2),\\
&\operatorname{div}\left[
 \frac{x}{r^2}\int_0^r s(\rho_1-\rho_2)(s,t)\,ds\right]
 =\rho_1-\rho_2.
\end{aligned}
\end{equation}
The radial integral has zero initial value. Its $L^2$ norm below
means the norm of the scalar radial function on $\mathbb{R}^2$.
To justify its square integrability without assuming a spatial
moment, first solve the first equation in
$L^\infty(0,T;L^2)$ with zero initial data. This is possible because
$u_2/r$ and $\partial_r u_2$ belong to $L^1(0,T;L^\infty)$ and
$\rho_1(u_1-u_2)\in L^1(0,T;L^2)$.
The divergence of this solution multiplied by $x/r$ satisfies
\eqref{uniq:continuity}. Uniqueness for this linear continuity
equation in $H^{-1}$ identifies the divergence with
$\rho_1-\rho_2$. This linear uniqueness follows by testing the
equation for the difference with $(1-\Delta)^{-1}$ of that
difference and using $\nabla\boldsymbol{u}_2\in
L^1(0,T;L^\infty)$.
The radial integral formula in \eqref{uniq:primitive-equation}
then follows; a nonzero integration constant divided by $r$
is excluded by local square integrability at the origin.

The $L^2$ energy estimate for the first equation in
\eqref{uniq:primitive-equation}, together with
$|u_2/r|\le C|\nabla\boldsymbol{u}_2|$, gives
\begin{equation*}
\begin{aligned}
\frac{d}{dt}
 \left\|\frac1r\int_0^r s(\rho_1-\rho_2)(s,t)\,ds\right\|_2
&\le C\|\nabla\boldsymbol{u}_2\|_\infty
 \left\|\frac1r\int_0^r s(\rho_1-\rho_2)(s,t)\,ds\right\|_2\\
&\quad+C\|\sqrt{\rho_1}
                   (\boldsymbol{u}_1-\boldsymbol{u}_2)\|_2.
\end{aligned}
\end{equation*}
Consequently,
\begin{equation}\label{uniq:primitive}
\begin{aligned}
&\left\|\frac1r\int_0^r s(\rho_1-\rho_2)(s,t)\,ds\right\|_2^2\\
&\qquad\le Ct\int_0^t
 \|\sqrt{\rho_1}(\boldsymbol{u}_1-\boldsymbol{u}_2)(s)\|_2^2\,ds.
\end{aligned}
\end{equation}

Subtract the momentum equations in material form and test by
$\boldsymbol{u}_1-\boldsymbol{u}_2$.
The continuity equation for $\rho_1$ gives
\begin{equation}\label{uniq:momentum}
\begin{aligned}
&\frac12\frac{d}{dt}
 \|\sqrt{\rho_1}(\boldsymbol{u}_1-\boldsymbol{u}_2)\|_2^2
 +\mu\|\nabla(\boldsymbol{u}_1-\boldsymbol{u}_2)\|_2^2\\
&\quad+\int(\mu+\rho_1^\beta)
       |\operatorname{div}(\boldsymbol{u}_1-\boldsymbol{u}_2)|^2\,dx\\
&=-\int(\rho_1-\rho_2)\dot{\boldsymbol{u}}_2\cdot
                         (\boldsymbol{u}_1-\boldsymbol{u}_2)\,dx\\
&\quad-\int\rho_1
  \bigl((\boldsymbol{u}_1-\boldsymbol{u}_2)\cdot\nabla\bigr)
  \boldsymbol{u}_2\cdot(\boldsymbol{u}_1-\boldsymbol{u}_2)\,dx\\
&\quad-\int(\rho_1^\beta-\rho_2^\beta)
  \operatorname{div}\boldsymbol{u}_2
  \operatorname{div}(\boldsymbol{u}_1-\boldsymbol{u}_2)\,dx\\
&\quad+\int(\rho_1^\gamma-\rho_2^\gamma)
  \operatorname{div}(\boldsymbol{u}_1-\boldsymbol{u}_2)\,dx\\
&\quad+\int\left[
 \nabla\boldsymbol{d}_1\odot\nabla\boldsymbol{d}_1
 -\nabla\boldsymbol{d}_2\odot\nabla\boldsymbol{d}_2
 -\tfrac12\bigl(|\nabla\boldsymbol{d}_1|^2
              -|\nabla\boldsymbol{d}_2|^2\bigr)I_2
 \right]:\nabla(\boldsymbol{u}_1-\boldsymbol{u}_2)\,dx.
\end{aligned}
\end{equation}
The field $\dot{\boldsymbol{u}}_2$ is radial, so
Lemma~\ref{lem:2.3} applies to it as well as to
$\boldsymbol{u}_1-\boldsymbol{u}_2$.
Integration by parts using \eqref{uniq:primitive-equation} yields
\begin{equation}\label{uniq:acceleration}
\begin{aligned}
&\quad \left|\int(\rho_1-\rho_2)\dot{\boldsymbol{u}}_2\cdot
                       (\boldsymbol{u}_1-\boldsymbol{u}_2)\,dx\right|\\
&\le
 \left\|\frac1r\int_0^r s(\rho_1-\rho_2)(s,t)\,ds\right\|_2
 \bigl\|\nabla\bigl[\dot{\boldsymbol{u}}_2\cdot
                (\boldsymbol{u}_1-\boldsymbol{u}_2)\bigr]\bigr\|_2\\
&\le C
 \left\|\frac1r\int_0^r s(\rho_1-\rho_2)(s,t)\,ds\right\|_2
 \|\nabla\dot{\boldsymbol{u}}_2\|_2
 \|\nabla(\boldsymbol{u}_1-\boldsymbol{u}_2)\|_2\\
&\le \varepsilon
 \|\nabla(\boldsymbol{u}_1-\boldsymbol{u}_2)\|_2^2
 +C_\varepsilon t\|\nabla\dot{\boldsymbol{u}}_2\|_2^2
 \int_0^t\|\sqrt{\rho_1}
                (\boldsymbol{u}_1-\boldsymbol{u}_2)(s)\|_2^2\,ds.
\end{aligned}
\end{equation}
Spatial cutoffs justify the integration by parts: the primitive
vector field belongs to $L^2$, the scalar product is bounded, and
its gradient belongs to $L^2$.
The convection term is bounded by
$\|\nabla\boldsymbol{u}_2\|_\infty
 \|\sqrt{\rho_1}(\boldsymbol{u}_1-\boldsymbol{u}_2)\|_2^2$.
By \eqref{uniq:powers}, the sum of the absolute values of the
viscosity and pressure terms is at most
\begin{equation}\label{uniq:viscosity}
\begin{aligned}
&\varepsilon\|\nabla(\boldsymbol{u}_1-\boldsymbol{u}_2)\|_2^2
 +C_\varepsilon
   (1+\|\nabla\boldsymbol{u}_2\|_\infty^2)\|\rho_1-\rho_2\|_2^2\\
&\le\varepsilon
 \|\nabla(\boldsymbol{u}_1-\boldsymbol{u}_2)\|_2^2
 +C_\varepsilon t(1+\|\nabla\boldsymbol{u}_2\|_\infty^2)
 \int_0^t\|\nabla(\boldsymbol{u}_1-\boldsymbol{u}_2)(s)\|_2^2\,ds.
\end{aligned}
\end{equation}
The elastic stress term is bounded by
\[
\varepsilon\|\nabla(\boldsymbol{u}_1-\boldsymbol{u}_2)\|_2^2
+C_\varepsilon\|\nabla(\boldsymbol{d}_1-\boldsymbol{d}_2)\|_2^2.
\]
The director equations give
\begin{equation}\label{uniq:director-equation}
  \begin{aligned}
&\quad \partial_t(\boldsymbol{d}_1-\boldsymbol{d}_2)+\boldsymbol{u}_1\cdot\nabla(\boldsymbol{d}_1-\boldsymbol{d}_2)-\Delta(\boldsymbol{d}_1-\boldsymbol{d}_2)\\
&=-(\boldsymbol{u}_1-\boldsymbol{u}_2)\cdot\nabla\boldsymbol{d}_2+|\nabla\boldsymbol{d}_1|^2(\boldsymbol{d}_1-\boldsymbol{d}_2)\\
&\quad+\bigl[(\nabla\boldsymbol{d}_1+\nabla\boldsymbol{d}_2)
:\nabla(\boldsymbol{d}_1-\boldsymbol{d}_2)\bigr]
\boldsymbol{d}_2.
  \end{aligned}
\end{equation}
Although $\boldsymbol{d}_i-\boldsymbol{d}_\infty$ need not belong
to $L^2$, their difference does. Indeed, the director equation
and \eqref{uniq:bounds} imply
\[
\|\boldsymbol{d}_{i,t}\|_2
\le \|\Delta\boldsymbol{d}_i\|_2
+\|\boldsymbol{u}_i\|_\infty\|\nabla\boldsymbol{d}_i\|_2
+\|\nabla\boldsymbol{d}_i\|_4^2\le C.
\]
The common local initial trace therefore yields
$\|\boldsymbol{d}_i(t)-\boldsymbol{d}_0\|_2\le Ct$.
Testing \eqref{uniq:director-equation} by
$(\boldsymbol{d}_1-\boldsymbol{d}_2)
 -\Delta(\boldsymbol{d}_1-\boldsymbol{d}_2)$, we obtain
\begin{equation}\label{uniq:director}
\begin{aligned}
&\quad \frac{d}{dt}\|\boldsymbol{d}_1-\boldsymbol{d}_2\|_{H^1}^2
+\|\Delta(\boldsymbol{d}_1-\boldsymbol{d}_2)\|_2^2\\
&\le C\|\boldsymbol{d}_1-\boldsymbol{d}_2\|_{H^1}^2
 +C\|\nabla(\boldsymbol{u}_1-\boldsymbol{u}_2)\|_2^2.
\end{aligned}
\end{equation}
Here the transport term uses the uniform bound for
$\boldsymbol{u}_1$, and the velocity difference is estimated by
Lemma~\ref{lem:2.3}.

Choose $\varepsilon$ sufficiently small in the momentum estimates
and then multiply \eqref{uniq:director} by a sufficiently small
constant $c>0$. Reducing $c$ further if necessary, their sum gives
\begin{equation}\label{uniq:combined}
\begin{aligned}
&\frac{d}{dt}\left[
 \|\sqrt{\rho_1}(\boldsymbol{u}_1-\boldsymbol{u}_2)\|_2^2
 +c\|\boldsymbol{d}_1-\boldsymbol{d}_2\|_{H^1}^2\right]\\
&\quad+c\left[
 \|\nabla(\boldsymbol{u}_1-\boldsymbol{u}_2)\|_2^2
 +\|\Delta(\boldsymbol{d}_1-\boldsymbol{d}_2)\|_2^2\right]\\
&\le C(1+\|\nabla\boldsymbol{u}_2\|_\infty)
 \left[\|\sqrt{\rho_1}(\boldsymbol{u}_1-\boldsymbol{u}_2)\|_2^2
 +c\|\boldsymbol{d}_1-\boldsymbol{d}_2\|_{H^1}^2\right]\\
&\quad+Ct(1+\|\nabla\boldsymbol{u}_2\|_\infty^2)
 \int_0^t\|\nabla(\boldsymbol{u}_1-\boldsymbol{u}_2)(s)\|_2^2\,ds\\
&\quad+Ct\|\nabla\dot{\boldsymbol{u}}_2\|_2^2
 \int_0^t\|\sqrt{\rho_1}
                (\boldsymbol{u}_1-\boldsymbol{u}_2)(s)\|_2^2\,ds.
\end{aligned}
\end{equation}
Spatial cutoffs and regularization justify the tests on $[\tau,T]$,
$\tau>0$.

The strong $L^2$ momentum traces, uniform velocity bounds, and
$L^1$ density traces imply
\[
\|\rho_1\boldsymbol{u}_1-\rho_2\boldsymbol{u}_2\|_1\longrightarrow0
\quad\text{as }t\rightarrow0.
\]
Indeed, use local $L^2$ convergence and the uniformly small density tails.
Consequently,
\begin{equation}\label{uniq:initial}
\begin{aligned}
&\|\sqrt{\rho_1}(\boldsymbol{u}_1-\boldsymbol{u}_2)\|_2^2\\
&\quad\le \|\boldsymbol{u}_1-\boldsymbol{u}_2\|_\infty
 \left[\|\rho_1\boldsymbol{u}_1-\rho_2\boldsymbol{u}_2\|_1
       +\|\boldsymbol{u}_2\|_\infty\|\rho_1-\rho_2\|_1\right]
 \longrightarrow0.
\end{aligned}
\end{equation}
Also $\|\boldsymbol{d}_1-\boldsymbol{d}_2\|_{H^1}\to0$ by the
common gradient trace and the $L^2$ estimate above. The dissipations
in \eqref{uniq:combined} are integrable down to zero by
\eqref{th1_2}. We may therefore pass $\tau\rightarrow0$ in the
integrated difference inequalities.

Finally, set
\begin{equation}\label{uniq:gronwall-quantity}
\begin{aligned}
&\|\sqrt{\rho_1}(\boldsymbol{u}_1-\boldsymbol{u}_2)(t)\|_2^2
 +c\|\boldsymbol{d}_1(t)-\boldsymbol{d}_2(t)\|_{H^1}^2\\
&\quad+c\int_0^t\left[
 \|\nabla(\boldsymbol{u}_1-\boldsymbol{u}_2)(s)\|_2^2
 +\|\Delta(\boldsymbol{d}_1-\boldsymbol{d}_2)(s)\|_2^2\right]ds\\
&\quad+\int_0^t\left[
 \|\sqrt{\rho_1}(\boldsymbol{u}_1-\boldsymbol{u}_2)(s)\|_2^2
 +c\|\boldsymbol{d}_1(s)-\boldsymbol{d}_2(s)\|_{H^1}^2\right]ds.
\end{aligned}
\end{equation}
By \eqref{uniq:combined}, its derivative is bounded above by
itself multiplied by
\[
C\left[1+\|\nabla\boldsymbol{u}_2\|_\infty
+t\bigl(1+\|\nabla\boldsymbol{u}_2\|_\infty^2
         +\|\nabla\dot{\boldsymbol{u}}_2\|_2^2\bigr)\right].
\]
By \eqref{uniq:bounds}, the coefficient is integrable and the
quantity in \eqref{uniq:gronwall-quantity} has zero initial value.
Gronwall's inequality gives its vanishing.
Thus $\nabla(\boldsymbol{u}_1-\boldsymbol{u}_2)=0$ and
$\boldsymbol{d}_1=\boldsymbol{d}_2$.
Lemma~\ref{lem:2.3} gives
$\boldsymbol{u}_1=\boldsymbol{u}_2$, and
\eqref{uniq:density} then gives $\rho_1=\rho_2$.
\end{proof}

\section*{Statements and Declarations}

\noindent\textbf{Funding.} No specific funding was received for this work.

\medskip
\noindent\textbf{Competing Interests.} The author declares no competing interests.

\medskip
\noindent\textbf{Data Availability.} No datasets were generated or analyzed
during this theoretical study.

\medskip
\noindent\textbf{Use of AI Tools.} ChatGPT (OpenAI) was used to assist
in drafting and refining the introductory text and improving the English
exposition. The author takes full responsibility for the content of the
manuscript.


\begin{thebibliography}{99}
\label{references}

\bibitem{ref1}
J. L. Ericksen,
Conservation laws for liquid crystals,
\textit{Trans. Soc. Rheol.} \textbf{5} (1961), 23--34.

\bibitem{ref2}
F. M. Leslie,
Some constitutive equations for liquid crystals,
\textit{Arch. Rational Mech. Anal.} \textbf{28} (1968), 265--283.

\bibitem{ref10}
T. Huang, C. Wang and H. Wen,
Strong solutions of the compressible nematic liquid crystal flow,
\textit{J. Differential Equations} \textbf{252} (2012), 2222--2265.

\bibitem{ref12}
Y. Liu, S. Zheng, H. Li, and S. Liu,
Strong solutions to Cauchy problem of 2D compressible nematic liquid
crystal flows,
\textit{Discrete Contin. Dyn. Syst.} \textbf{37} (2017), 3921--3938.

\bibitem{jiang-jiang-wang-2d}
F. Jiang, S. Jiang, and D. Wang,
Global weak solutions to the equations of compressible flow of
nematic liquid crystals in two dimensions,
\textit{Arch. Ration. Mech. Anal.} \textbf{214} (2014), 403--451.

\bibitem{wang-small-energy}
T. Wang,
Global existence and large time behavior of strong solutions to the
2-D compressible nematic liquid crystal flows with vacuum,
\textit{J. Math. Fluid Mech.} \textbf{18} (2016), 539--569.

\bibitem{lei-li-zhang-rigidity}
Z. Lei, D. Li, and X. Zhang,
Remarks of global wellposedness of liquid crystal flows and heat flows
of harmonic maps in two dimensions,
\textit{Proc. Amer. Math. Soc.} \textbf{142} (2014), 3801--3810.

\bibitem{ref13}
X. Zhong and X. Zhou,
Global well-posedness to the Cauchy problem of 2D compressible
nematic liquid crystal flows with large initial data and vacuum,
\textit{Math. Ann.} \textbf{390} (2024), 1541--1581.

\bibitem{ref14}
X. Zhong and X. Zhou,
Global well-posedness to the 2D compressible nematic liquid crystal
flows in bounded domains with large initial data and vacuum,
\textit{J. Math. Pures Appl.} \textbf{212} (2026), 103915.

\bibitem{lei-wang-cauchy}
Q. Lei and L. Wang,
Global well-posedness of strong solutions to the two-dimensional
compressible nematic liquid crystal flows with large initial data and vacuum,
\textit{arXiv:2609.23770}, 2026.

\bibitem{ref5}
V. A. Vaigant and A. V. Kazhikhov,
On existence of global solutions to the two-dimensional Navier--Stokes
equations for a compressible viscous fluid,
\textit{Siberian Math. J.} \textbf{36} (1995), 1108--1141.

\bibitem{jiu-wang-xin-periodic}
Q. Jiu, Y. Wang, and Z. Xin,
Global well-posedness of 2D compressible Navier--Stokes equations with
large data and vacuum,
\textit{J. Math. Fluid Mech.} \textbf{16} (2014), 483--521.

\bibitem{jiu-wang-xin-cauchy}
Q. Jiu, Y. Wang, and Z. Xin,
Global well-posedness of the Cauchy problem of two-dimensional
compressible Navier--Stokes equations in weighted spaces,
\textit{J. Differential Equations} \textbf{255} (2013), 351--404.

\bibitem{huang-li-periodic}
X. Huang and J. Li,
Existence and blowup behavior of global strong solutions to the
two-dimensional barotropic compressible Navier--Stokes system with
vacuum and large initial data,
\textit{J. Math. Pures Appl.} \textbf{106} (2016), 123--154.

\bibitem{huang-li-cauchy}
X. Huang and J. Li,
Global well-posedness of classical solutions to the Cauchy problem of
two-dimensional barotropic compressible Navier--Stokes system with
vacuum and large initial data,
\textit{SIAM J. Math. Anal.} \textbf{54} (2022), 3192--3214.

\bibitem{fan-li-li-slip}
X. Fan, J. Li, and J. Li,
Global existence of strong and weak solutions to 2D compressible
Navier--Stokes system in bounded domains with large data and vacuum,
\textit{Arch. Ration. Mech. Anal.} \textbf{245} (2022), 239--278.

\bibitem{fang-guo}
L. Fang and Z. Guo,
Global well-posedness of strong solutions to the two-dimensional
barotropic compressible Navier--Stokes equations with vacuum,
\textit{Z. Angew. Math. Phys.} \textbf{67} (2016), 22.

\bibitem{ref4}
H. J. Choe and H. Kim,
Global existence of the radially symmetric solutions of the
Navier--Stokes equations for the isentropic compressible fluids,
\textit{Math. Methods Appl. Sci.} \textbf{28} (2005), 1--28.

\bibitem{ref6}
H.-L. Li and X. Zhang,
Global strong solutions to radial symmetric compressible Navier--Stokes
equations with free boundary,
\textit{J. Differential Equations} \textbf{261} (2016), 6341--6367.

\bibitem{ref8}
X. Huang, W. Meng, and A. Ni,
Free boundary value problem for the radial symmetric compressible
isentropic Navier--Stokes equations with density-dependent viscosity,
\textit{J. Math. Anal. Appl.} \textbf{548} (2025), 129377.

\bibitem{ref7}
X. Huang, M. Su, W. Yan and R. Yu,
Global large strong solutions to the radially symmetric compressible
Navier--Stokes equations in 2D solid balls,
\textit{J. Differential Equations} \textbf{396} (2024), 393--429.

\bibitem{huang-meng-swirl}
X. Huang and W. Meng,
Global well-posedness for 2D compressible radially symmetric
Navier--Stokes equations with swirl,
\textit{arXiv:2506.16261}, 2025.

\bibitem{ref9}
Q. Jiu and Q. Zhang,
Global large strong solutions for radially symmetric barotropic
Navier--Stokes equations in $\mathbb{R}^2$,
\textit{J. Math. Anal. Appl.} \textbf{562} (2026), 130710.

\bibitem{ref11}
J. Huang and S. Ding,
Spherically symmetric solutions to compressible hydrodynamic flow of
liquid crystals in $N$ dimensions,
\textit{Chinese Ann. Math. Ser. B} \textbf{33} (2012), 453--478.

\bibitem{wang-huang-center}
Y. Wang and X. Huang,
On center singularity for compressible spherically symmetric nematic
liquid crystal flows,
\textit{J. Differential Equations} \textbf{264} (2018), 5197--5220.

\bibitem{ref15}
Y. Mei and S. Yang,
Global well-posedness of radially symmetric strong solutions to
two-dimensional compressible liquid crystal flows with large data
and vacuum,
\textit{arXiv:2609.00627}, 2026.

\bibitem{ref18}
L. Nirenberg,
On elliptic partial differential equations,
\textit{Ann. Scuola Norm. Sup. Pisa Cl. Sci. (3)}
\textbf{13} (1959), 115--162.

\bibitem{ref20}
G. Talenti,
Best constant in Sobolev inequality,
\textit{Ann. Mat. Pura Appl.} \textbf{110} (1976), 353--372.

\bibitem{ref19}
J. Simon,
Compact sets in the space $L^p(0,T;B)$,
\textit{Ann. Mat. Pura Appl.} \textbf{146} (1987), 65--96.

\end{thebibliography}
\end{document}